\ifdefined\pdfoutput\pdfoutput=1\relax\fi
\documentclass[11pt,a4paper]{article}

\usepackage[OT1]{fontenc}
\usepackage{iftex}
\ifPDFTeX\usepackage[utf8]{inputenc}\fi
\usepackage{amsmath,amssymb,amsthm,mathtools,mathrsfs,microtype}
\usepackage[a4paper,margin=1in,footskip=30pt]{geometry}
\usepackage{enumitem}
\usepackage[colorlinks=true,allcolors=black,hyperfootnotes=false]{hyperref}
\hypersetup{pdftitle={Spinorial comparison and total mean curvature of spherical caps},pdfauthor={Puskar Mondal and Shing-Tung Yau}}
\setlist{itemsep=2pt,topsep=5pt,leftmargin=*,labelsep=.6em}
\hypersetup{bookmarksdepth=3}
\allowdisplaybreaks[2]
\numberwithin{equation}{section}
\newtheoremstyle{authorstyle}
  {6pt plus 2pt minus 1pt}{6pt plus 2pt minus 1pt}
  {\itshape}{}{\bfseries}{}{.5em}
  {\thmname{#1}\thmnumber{ #2}\thmnote{ (#3)}}
\theoremstyle{authorstyle}
\newtheorem{theorem}{Theorem}[section]
\newtheorem{proposition}[theorem]{Proposition}
\newtheorem{lemma}[theorem]{Lemma}
\newtheorem{corollary}[theorem]{Corollary}

\newtheorem*{conjecture}{Conjecture}
\newtheorem*{quotedtheorem}{Theorem}

\makeatletter
\renewcommand\section{\@startsection{section}{1}{\z@}
  {2.5ex plus 1ex minus .2ex}{1.3ex plus .2ex}
  {\normalfont\normalsize\bfseries}}
\renewcommand\subsection{\@startsection{subsection}{2}{\z@}
  {2ex plus .7ex minus .2ex}{.9ex plus .2ex}
  {\normalfont\normalsize\itshape}}
\renewcommand\subsubsection{\@startsection{subsubsection}{3}{\z@}
  {1.5ex plus .5ex minus .2ex}{.7ex plus .2ex}
  {\normalfont\normalsize\itshape}}
\renewcommand\@seccntformat[1]{\csname the#1\endcsname.\quad}
\renewcommand\maketitle{%
  \begingroup\renewcommand{\thefootnote}{\arabic{footnote}}\centering
  {\Large\@title\par}
  \vspace{.95\baselineskip}
  {\normalsize\@author\par}
  \vspace{.5\baselineskip}
  {\small\@date\par}
  \endgroup
  \begingroup\renewcommand{\thefootnote}{\arabic{footnote}}\@thanks\endgroup
  \setcounter{footnote}{0}
  \vspace{1.1\baselineskip}}
\renewenvironment{abstract}{%
  \par\noindent\rule{\textwidth}{.7pt}\par
  \vspace{.2\baselineskip}
  \noindent\textbf{Abstract}\par\smallskip\normalsize
}{%
  \par\smallskip\noindent\rule{\textwidth}{.7pt}\par\medskip}
\makeatother

\newcommand{\cl}{\mathsf c}
\newcommand{\tr}{\operatorname{tr}}
\newcommand{\divg}{\operatorname{div}}
\newcommand{\ip}[2]{\langle #1,#2\rangle}
\newcommand{\A}{\mathcal A}
\newcommand{\B}{\mathcal B}

\newcommand{\R}{\mathbb R}
\newcommand{\Sph}{\mathbb S}

\newcommand{\eps}{\varepsilon}
\newcommand{\wh}{\widehat}

\newcommand{\bd}{\partial_N}

\newcommand{\C}{\mathcal C}

\newcommand{\lead}[1]{\par\smallskip\noindent\textit{#1.}\quad}

\newcommand{\Id}{\operatorname{Id}}

\title{Scalar curvature rigidity of spherical caps and a sharp inequality for total boundary mean curvature}
\author{Puskar Mondal\thanks{
\href{mailto:pushkarmondal@gmail.com}{\texttt{pushkarmondal@gmail.com}}.}
and Shing-Tung Yau
}
\date{December 2026}
\begin{document}
\maketitle

\begin{abstract}
We prove a scalar curvature rigidity theorem for geodesic balls
$D_r$ of radius $r$ in the unit sphere $\mathbb S^n$, $n\geq 3$ using spinor method.
Let $(M^n,g)$ be a compact connected spin manifold with scalar
curvature $R[g]\geq n(n-1)$ and boundary $\Sigma$ isometric to
$\partial D_r$. We show that if $H_g\geq(n-1)\cot r$, then
$(M,g)$ is isometric to $D_r$ provided $n(1-\cos r)\leq 1/220$.
This improves the sufficient radius obtained by Zhang and Zhao
to one of order $n^{-1/2}$ in the spin case. No smallness
assumption on the metric is imposed.

We then ask how large the total mean curvature of $\Sigma$ can
be if we dispense with the pointwise lower bound and merely
assume that $H_g>0$. We prove that for $r\leq 1/\sqrt{200n}$,
\[
\int_\Sigma H_g\,d\sigma_g\leq (n-1)\cot r\,|\Sigma|,
\]
with equality precisely for the round geodesic ball $D_r$.
For all sufficiently large $n$, both results hold for
$r\leq\arccos(1-3/(4n))$.

We introduce a new elliptic boundary
condition for the Dirac operator and construct a substitute for
the squared distance function using spinors. As an independent
application of this construction, we obtain estimates for harmonic
functions, weighted volumes and capacities on spin fillings of
a round sphere with nonnegative scalar curvature and nonnegative
boundary mean curvature. We expect these estimates to be useful
in the study of the stability of the Brown--York mass and Wang-Yau mass.
\end{abstract}


\medskip

\begingroup
\setlength{\parskip}{0pt}
\makeatletter
\renewcommand*\l@section[2]{\addpenalty{\@secpenalty}\addvspace{.30em}%
  \@dottedtocline{1}{0em}{1.7em}{\bfseries #1}{\bfseries #2}}
\makeatother
\tableofcontents
\endgroup

\section{Introduction}

Let $D_r$ be a geodesic ball of radius $r$ in the unit sphere
$\Sph^n$, $n\geq3$. Suppose we keep
the induced metric on $\partial D_r$ fixed and fill it in by a
compact manifold of scalar curvature at least $n(n-1)$. How large
can the total mean curvature of the boundary be? We shall show
that, if $r$ is sufficiently small, the maximum is attained precisely
by $D_r$ among connected spin fillings with positive boundary mean
curvature. We make no assumption that the filling is a ball or
that its metric is close to the round metric.

The proof uses two Dirac equations. The first gives a boundary
integral which measures the failure of the spinors to be parallel.
The second allows us to use this same integral to estimate the
error we make in replacing the squared distance from the center
by a function on the filling. We shall also use these estimates to
study harmonic functions, weighted volumes and capacities when
the scalar curvature is merely nonnegative.

The positive mass theorem is one of the fundamental results in
differential geometry. In the time-symmetric case, the dominant
energy condition reduces to the non-negativity of the scalar
curvature of the initial hypersurface. The theorem asserts that
the total mass, as defined by Arnowitt, Deser and Misner~\cite{ADM},
is non-negative and that the vanishing of the mass characterizes
Euclidean space. It is this last assertion which is of interest to us
in the present article.

Suppose now that the cosmological constant is positive. Take a
geodesic ball in the time-symmetric slice of de Sitter space. Can
one introduce matter in the ball, or deform the vacuum initial data
there, leaving the data near the boundary unchanged? On a maximal
slice satisfying the dominant energy condition the only freedom is
a change of coordinates, provided the ball is sufficiently small.
In fact, if the mean curvature stays positive, it suffices to preserve
the boundary metric and the integral of the mean curvature.

Schoen and Yau~\cite{SY1,SY2} first proved the positive mass theorem
using minimal surfaces. Their minimal hypersurface argument applies
in dimensions $3\leq n\leq7$. In higher dimensions one has to deal
with the singular set of the minimizing hypersurface. We refer to
Schoen and Yau~\cite{SYsing} for their work on minimal slicings and
to Brendle and Wang~\cite{BWPM} for the dimension descent argument
in arbitrary dimension. See also the recent work of Khuri, Wang
and Wang~\cite{KWW}, which allows certain singularities of the
ambient metric. For the asymptotic reduction see Lee and Parker~\cite[Section~10]{LeeParker}. We recall the smooth Riemannian statement.

\begin{quotedtheorem}[Positive mass theorem]
Let $(M^n,g)$, $n\geq3$, be a smooth complete connected oriented
Riemannian manifold without boundary, with finitely many
asymptotically flat ends. Suppose that in the coordinates of each end
\[
 g_{ij}-\delta_{ij}=O_2(|x|^{-q}),\qquad q>\tfrac{n-2}{2},
 \qquad R[g]\in L^1(M).
\]
Here $O_2$ includes the corresponding decay of the first two
derivatives. If $R[g]\geq0$, then the ADM mass of each end is
non-negative. If the mass of one of the ends vanishes, then
$(M,g)$ is isometric to Euclidean space.
\end{quotedtheorem}

Witten~\cite{Witten} gave a different proof of the positive energy
theorem under the assumption that the manifold is spin. The
analytic details of the argument were worked out by Parker and
Taubes~\cite{PT}. Let us recall briefly how the rigidity statement
follows in this case. One solves the Dirac equation with prescribed
constant spinor at one end and zero limiting value at the remaining
ends. The integrated Lichnerowicz formula~\cite{Lichnerowicz}
identifies the integral
\[
             \int_M\left(|\nabla\psi|^2+
                      \frac{R[g]}4|\psi|^2\right)\,dv_g
\]
with a positive dimensional constant times the mass of the chosen
end and the squared length of the prescribed spinor. If the mass
vanishes, $\psi$ is parallel. Taking a basis of constant spinors at
infinity, we obtain a parallel frame of spinors on $M$. In particular,
the curvature of the spin connection vanishes and hence so does the
Riemann curvature tensor.

For a compact manifold the corresponding boundary integral has
a simple geometric interpretation. Consider a metric $g$ on the closed unit ball
in $\mathbb R^n$ which induces the standard metric on the boundary.
Remove the open unit ball from $\mathbb R^n$ and attach the given
ball along the common boundary. The ADM mass of the resulting metric
is zero since the metric is exactly Euclidean outside the ball.
There is, however, a difficulty in applying the positive mass theorem.
The two second fundamental forms need not agree and the metric
across the common boundary is in general only Lipschitz. With the
normal pointing into the exterior, the singular part of the scalar
curvature measure is
$2\big(H_g-(n-1)\big)\,d\mu_\sigma$,
where $\sigma$ is the unit round metric on $\mathbb S^{n-1}$.
Throughout the article we use the trace of the second fundamental
form with respect to the outward unit normal for the mean curvature.
Thus the condition $H_g\geq n-1$ has precisely the sign required
at the boundary. This is the observation underlying the application
of the positive mass theorem with corners to the rigidity of the
Euclidean ball~\cite{Miao}.

In fact, Shi and Tam~\cite{ST} proved a more general result, in which
one does not have to assume that the manifold is a ball.

\begin{quotedtheorem}[Shi--Tam]
Let $(M^n,g)$ be a smooth compact connected spin manifold of
dimension $n\geq3$ with connected boundary $\Sigma$. Assume that
$R[g]\geq0$, $H_g>0$ and that the induced metric on $\Sigma$
admits an isometric embedding as a strictly convex hypersurface
in $\mathbb R^n$. If $H_0$ denotes the mean curvature of this
hypersurface, then
\[
                    \int_\Sigma (H_0-H_g)\,d\sigma\geq0.
\]
Equality holds if and only if $(M,g)$ is isometric to the Euclidean
domain bounded by the embedded hypersurface.
\end{quotedtheorem}

In dimension three the integral, up to a normalization, is the
Brown--York mass~\cite{BY} in the time-symmetric setting. In particular,
if $\Sigma$ is the unit round sphere and $H_g\geq n-1$, the integral
is at the same time non-positive. One obtains the rigidity of the
Euclidean ball. For the corresponding mass and rigidity problems
with scalar curvature bounded below by $-n(n-1)$, we refer to
Andersson and Dahl~\cite{AnderssonDahl} and Chru\'sciel and
Herzlich~\cite{ChruscielHerzlich}. In the spinor proof in the
hyperbolic setting the role of the parallel spinors is played by
imaginary Killing spinors.

It is then natural to ask what happens when the lower bound on
the scalar curvature is positive. Min-Oo~\cite{MinOo} proposed the
following conjecture.

\begin{conjecture}[Min-Oo]
Let $g$ be a smooth metric on the upper hemisphere $\mathbb S^n_+$
such that $R[g]\geq n(n-1)$, the metric induced on the equator is
the standard round metric and the equator is totally geodesic.
Then $(\mathbb S^n_+,g)$ is isometric to the standard hemisphere.
\end{conjecture}

Hang and Wang proved the conjecture for metrics conformal to the
round metric~\cite{HangWang}. They also obtained a rigidity theorem
under the stronger assumption $\operatorname{Ric}[g]\geq(n-1)g$ and
convexity of the boundary~\cite{HangWangRicci}. Brendle, Marques
and Neves~\cite{BMN} disproved the conjecture for $n\geq3$. Their
counterexamples can be chosen to agree with the standard metric in
a neighborhood of the equator.

Let us replace the hemisphere by a closed geodesic ball
$D_r\subset\mathbb S^n$ of radius $0<r<\pi/2$. In geodesic polar
coordinates the round metric is $ds^2+\sin^2s\,\sigma$. Consequently
the induced metric and the mean curvature of the boundary of $D_r$
are $\sin^2r\,\sigma$ and $(n-1)\cot r$, respectively. Brendle and
Marques~\cite{BM} proved rigidity under the assumptions
\begin{equation}\label{intro:data}
 R[g]\geq n(n-1),\qquad
 g^T=\sin^2r\,\sigma,\qquad H_g\geq(n-1)\cot r
\end{equation}
provided $\cos r\geq2/\sqrt{n+3}$ and $g$ is sufficiently close to
the round metric in $C^2$. Cox, Miao and Tam~\cite{CMT} enlarged the
range of radii. Recently Gong and Wei~\cite{GW} proved local rigidity
for every $r<\pi/2$ under $C^{2,\alpha}$ smallness, by proving
positivity of the constrained quadratic form arising in the
Brendle--Marques argument. See also Tan and Zhang~\cite{TanZhang}
for the $C^2$ result and for the deformation problem for
isoparametric tubes.

In our earlier work~\cite[Theorems~1.1 and~1.2]{MYsize}
we estimated the size of the rigidity neighborhood for every
$0<r<\pi/2$. The order $\cos r$ is optimal near the hemisphere.
Indeed, as $r\uparrow\pi/2$, the $W^{1,p}$ distance from
the round metric to the set of nonround metrics satisfying
\eqref{intro:data} is comparable to $\cos r$ for $n<p<\infty$.
Here the distance is taken modulo diffeomorphisms fixing the
boundary pointwise. On small caps we allowed any prescribed
finite bound on the radius-weighted $C^{2,\alpha}$ norm of the
metric and the $C^0$ norm of its inverse. How small the radius
had to be depended on this bound.

In his \emph{Four lectures on scalar curvature},
Gromov~\cite[Section~3.12.2, II]{Gromov} attributes to Brendle
and Marques the conjecture that on sufficiently small balls the
radius can be chosen independently of the size of the deformation.
Zhang and Zhao~\cite{ZZ} proved this for arbitrary compact
connected oriented fillings. We ask first how large a radius one
can take independently of the filling. There is a second question
which arises from the positive mass theorem. If $H_g>0$, is it
enough to assume
\[
       \int_\Sigma H_g\,d\sigma_g\geq (n-1)\cot r\,|\Sigma|\,?
\]
Even if one knew the optimal radius for the pointwise problem, one
would still have to account for the part of the sphere on which
$H_g<(n-1)\cot r$. We shall prove the integral comparison for
the same range of radii as in the following theorem
(see Theorem~\ref{gr:by}).

\begin{theorem}\label{main}
Let $(M^n,g)$ be a smooth compact connected spin manifold of
dimension $n\geq3$ whose boundary $\Sigma$ is identified with
$\mathbb S^{n-1}$. Let $\sigma$ be its unit round metric and
$D_r$ the geodesic ball of radius $r$ in the unit $\Sph^n$.
Suppose that for some $0<r<\pi/2$,
\[
 R[g]\geq n(n-1),\qquad g^T=\sin^2 r\,\sigma,\qquad
 H_g\geq(n-1)\cot r .
\]
The given boundary identification extends to an isometry of $(M,g)$
onto $D_r$ if $r\leq1/\sqrt{200n}$. For all sufficiently large $n$
the conclusion holds for $r\leq\arccos(1-3/(4n))$.
\end{theorem}

Let us compare the radii directly. For oriented fillings the
sufficient bound $n(n-1)\sin^2 r\leq 2^{-128n^2}$ stated by Zhang and
Zhao~\cite[Remark~1.2 and Corollary~1.3]{ZZ} gives the radius
\[
 \arcsin\!\left(\frac{2^{-64n^2}}{\sqrt{n(n-1)}}\right)
                      \sim\frac{2^{-64n^2}}{n}.
\]
The detailed estimates for this constant are omitted
in~\cite[Remark~1.2]{ZZ}. Under the spin assumption,
Theorem~\ref{main} gives
$\arccos(1-3/(4n))\sim\sqrt{3/(2n)}$.
Thus the sufficient scale in our comparison is of order
$n^{-1/2}$. In higher dimensions the spin assumption restricts
the class of fillings relative to~\cite{ZZ}.

In dimension three every oriented manifold is spin. Thus the
two results apply to precisely the same class of fill-ins. The
two sufficient radii in this case, in radians, are
\[
 \arcsin\!\left(\frac{2^{-576}}{\sqrt6}\right)
       \simeq 1.65\times10^{-174}
 \qquad\text{and}\qquad
 \frac1{\sqrt{600}}\simeq 0.0408 .
\]

We stated a single bound for all dimensions. In fact, under the
pointwise hypothesis we obtain rigidity for $n(1-\cos r)\leq1/220$.
Since $1-\cos r\leq r^2/2$, this includes $r\leq1/\sqrt{110n}$.
In dimension three we shall write $r_3=\arccos(1-1/660)$ for
the endpoint of this larger interval.

These are sufficient radii. We do not know the optimal radius
even in dimension three. To make this precise, denote by
$r_*(n)$ the infimum of the radii in $(0,\pi/2)$ for which there is
a nonround spin fill-in satisfying \eqref{intro:data}. This set is
nonempty. Indeed, by Brendle, Marques and
Neves~\cite[Corollary~15]{BMN} there is a metric $\widetilde g$
on the hemisphere with unit round boundary, $R[\widetilde g]>n(n-1)$
and $H_{\widetilde g}>0$. If $r$ is sufficiently close to $\pi/2$,
then $(n-1)\cos r<\min_\Sigma H_{\widetilde g}$. Thus
$g=\sin^2r\,\widetilde g$ satisfies \eqref{intro:data} and has
scalar curvature strictly larger than $n(n-1)$. Combining this example with the preceding bounds gives
\[
 \frac1{\sqrt{110n}}\leq r_*(n)<\frac\pi2,\qquad
 \liminf_{n\to\infty}\sqrt n\,r_*(n)\geq\sqrt{\tfrac32}.
\]
We do not know whether the order $1/\sqrt n$ is sharp. Our proof
does not give an explicit starting dimension for the second bound.

\subsection{Total mean curvature and a spherical reference}

Let us return to the inequality of Shi and Tam. In dimension three,
if the boundary is a round sphere of area $4\pi R^2$, their result
for non-negative scalar curvature reads $\int_\Sigma H_g\leq8\pi R$.
The integral has a simple interpretation. If $A(s)$ denotes the area
of the parallel surface at distance $s$ \emph{inside} the boundary,
then $A'(0)=-\int_\Sigma H_g\,d\sigma_g$. The total mean curvature thus measures
how fast the area decreases as we move into the manifold.

What should we compare this derivative with when the cosmological
constant $\Lambda$ is positive? The time-symmetric slice of de Sitter
space is a round three-sphere of radius $l=\sqrt{3/\Lambda}$.
On the boundary of the smaller ball of area radius $R$ the mean
curvature is $2\sqrt{1-R^2/l^2}/R$. Its Brown--York energy with
Euclidean reference is already
\[
 R\big(1-\sqrt{1-R^2/l^2}\big)
 =\frac{\Lambda}{8\pi}\frac{4\pi R^3}{3}+O(\Lambda^2R^5).
\]
The leading term is just the vacuum energy density times the
Euclidean volume of the ball. We want to subtract the \emph{entire}
expression on the left and still prove positivity. We state the
geometric inequality in arbitrary dimension, writing $\lambda$ for
the sectional curvature of the reference space.

\begin{theorem}[Total mean curvature]\label{gr:by}
Let $(M^n,g)$ be a smooth compact connected spin manifold, $n\geq3$,
with $R[g]\geq n(n-1)\lambda>0$. Suppose that a boundary component
$\Sigma$ has metric $R^2\sigma$, where $\sigma$ is the unit round
metric on $\Sph^{n-1}$, and $H_g>0$ on $\Sigma$. Assume that any
other boundary components have nonnegative outward mean curvature.
Then
\begin{equation}\label{gr:total}
 \frac1{|\Sigma|}\int_\Sigma H_g\,d\sigma_g
              \leq \tfrac{n-1}{R}\sqrt{1-\lambda R^2}
\end{equation}
provided $R\sqrt\lambda\leq1/\sqrt{200n}$.
For $0<R\sqrt\lambda<1$ put $r=\arcsin(R\sqrt\lambda)$. If
$H_g$ is constant on $\Sigma$, or if $RH_g\geq(n-1)/2$ throughout
$\Sigma$, it suffices that $n(1-\cos r)\leq1/220$. For all
sufficiently large $n$ and arbitrary $H_g>0$ the comparison
holds for $r\leq\arccos(1-3/(4n))$.
In all cases equality holds precisely for the small round ball
of sectional curvature $\lambda$ with this boundary. In particular
the inequality is strict if there is another boundary component.
\end{theorem}

The value on the right of~\eqref{gr:total} and its equality case
are sharp throughout the stated range. We do not know the optimal
radius.
In particular, this theorem determines the maximum of a boundary
integral over a class of fillings whose interior topology and
geometry are not prescribed.

For constant $H_g$ and a single boundary component we apply the
pointwise comparison to $\lambda g$. If $H_g$ varies, it may
exceed the model value on part of the sphere. The question is how
much it must fall below that value
on the rest. We attach a collar along which we can measure the
effect of this variation. In the range $R\sqrt\lambda\leq1/\sqrt{200n}$
it suffices to go out to the sphere of radius $3R/\sqrt5$. There
we can compare the total mean curvature directly by a choice of
boundary values for the Dirac equation. Taking $\lambda=1$ and
$R=\sin r$, we see that the same $r\leq1/\sqrt{200n}$ works in
both theorems.

For general boundary metrics, B\"ar~\cite{BarMean} and Frenck,
Hanke and Hirsch~\cite{FHH} obtain upper bounds for the total
mean curvature of spin fillings, allowing a prescribed negative
lower bound on $H_g$. See also Chow~\cite{Chow} for complete spin
fillings and the corresponding spacetime problem. Without a lower
bound on $H_g$, even on a ball with fixed round boundary metric,
the total mean curvature can be arbitrarily large among scalar-flat
metrics~\cite{ZWang}. In the present problem we use the positive
lower bound for the scalar curvature to determine the maximum
in~\eqref{gr:total} and to characterize the filling which attains it.

\subsection{Spinorial comparison on fillings of a round sphere}

Let us indicate where the difficulty with the integral comparison
arises. We first rescale the boundary to have radius one and
make a conformal change to a scalar-flat metric $h$, keeping the
boundary metric fixed. Denote by $\Phi$ the restriction of a Euclidean parallel
spinor frame to the unit sphere. If the trace of a harmonic spinor
matrix is $\Phi+\eta$, the usual spectral condition gives
$\int_\Sigma\ip{\Phi}{\eta}=0$. The boundary formula also contains
the term $-\int_\Sigma H_h\ip{\Phi}{\eta}$. When
$H_h$ varies, the first integral tells us very little about the
second. In Lemma~\ref{trace} we prescribe the positive spectral
part of $\eta$ in terms of its negative part so that
$\ip{\Phi}{\eta}=0$ at every point. The main point is that we can
do this and still have an elliptic problem with the required sign
of the boundary quadratic form.

On the scalar-flat metric we next solve an inhomogeneous Dirac
equation. Pairing its solution with the first spinor gives a
one-form $X$ which plays the role of the position vector on the
Euclidean ball. The error in replacing $X$ by the differential of
half the squared spinor length is linear in the twistor derivative.
Its divergence, on the other hand, is the square of this derivative.
It is this last identity which we use in the scalar curvature
comparison.

For the larger radius in high dimensions we return to the
Atiyah--Patodi--Singer boundary condition. The undetermined part
of the trace then extends to the Euclidean exterior. The Dirichlet
integral on the exterior allows us to change the weight in the
boundary integral by solving a harmonic transmission problem.
Finally we remove the weight by a monotonicity formula on a collar
of prescribed scalar curvature. We give the details of these
constructions below. See Theorem~\ref{maintrial},
Proposition~\ref{trial:position} and Corollaries~\ref{cor:harmonic}
and~\ref{cor:capacity} for the quantitative estimates.

The round boundary enters the spectral sign calculation and the
choice of model boundary spinors. No comparison with a round
metric in the interior is used. The estimates for the spinorial
position and the harmonic functions also apply to fillings with
nonnegative scalar curvature, independently of the positive
curvature comparison for caps.

Let us state the radial estimates separately. Here we use the
usual spectral condition. The quantity on the right hand side
is the integral of the positive part of the mean curvature deficit.

\begin{theorem}[Spinorial radial comparison]\label{intro:radial}
Let $(M^n,h)$ be a smooth compact connected spin manifold, $n\geq3$,
whose entire boundary $\Sigma$ is identified isometrically with the
unit sphere $\Sph^{n-1}$. Suppose that $R_h\geq0$ and that the
outward mean curvature satisfies $H_h\geq0$. Let $\Phi$ be the
restriction of a Euclidean parallel orthonormal spinor frame and
let $\Pi_+$ be the positive spectral projection of the boundary
Dirac operator. There are unique smooth spinor matrices satisfying
\[
 D_h\Psi=0,\qquad \Pi_+(\Psi|_\Sigma)=\Phi,
 \qquad
 D_h\chi=-n\Psi,\qquad \Pi_+(\chi|_\Sigma)=0.
\]
Use the real part of the Hermitian pairing averaged over the columns, normalized
so that $|\Phi|=1$, and set
\[
 \rho=|\Psi|^2,\qquad X(Z)=\ip{\cl(Z)\Psi}{\chi},\qquad
 \delta_\Sigma=\int_\Sigma(n-1-H_h)_+\,d\sigma .
\]
Here $\cl$ denotes Clifford multiplication and $a_+=\max\{a,0\}$.
Then $\divg_h X=n\rho$, and for an absolute constant $C$,
\begin{equation}\label{intro:radial-estimate}
 \int_M|\nabla X-\rho h|^2\,dv_h
       +n\int_\Sigma|X-N^\flat|^2\,d\sigma
       \leq C\delta_\Sigma,
\end{equation}
where $N^\flat$ is the outward unit conormal and divergence uses
the metric dual of $X$. We use $\Delta_h=\divg_h\nabla$.

For $f\in H^{1/2}(\Sigma)$, let $\|f\|_*^2$ be the Dirichlet
energy of its harmonic extension to $\R^n\setminus B_1$ which
tends to zero at infinity, where $B_1$ is the Euclidean unit ball. The functional
\[
 \mathcal R(s)=\int_M\left|\tfrac12ds-X\right|^2\,dv_h
                  +\tfrac14\|s|_\Sigma-1\|_*^2
\]
has a unique minimizer $s\in H^1(M)$, and
\begin{equation}\label{intro:radial-minimum}
             \mathcal R(s)\leq C\delta_\Sigma,
             \qquad \Delta_hs=2n\rho
             \quad\hbox{in the weak sense on }M^\circ.
\end{equation}
The constants are independent of $n$ and of the filling.
\end{theorem}

\begin{proof}
Lemma~\ref{lem:aps} gives the two spinors. In a frame which is
normal at the point of calculation, skew-adjointness of Clifford
multiplication gives
\[
 \divg_h X=\ip{D_h\Psi}{\chi}-\ip{\Psi}{D_h\chi}=n|\Psi|^2 .
\]
Proposition~\ref{trial:position} gives \eqref{intro:radial-estimate}. Under $H_h\geq0$, the parameter
$\varepsilon$ in Theorem~\ref{maintrial} is at most $1+1/n$.
That theorem and \eqref{trial:boundary} therefore bound the infimum
of $\mathcal R$ by $C\delta_\Sigma$. The trace Poincar\'e inequality
and $\|f\|_*^2\geq(n-2)\|f\|_{L^2(\Sigma)}^2$ give coercivity
for each fixed filling. Strict convexity gives a unique minimizer.
Its first variation against compactly supported functions gives
$\Delta_hs=2\divg_hX=2n\rho$, as in \eqref{lim:variation}.
\end{proof}

On the Euclidean ball these fields are $\rho=1$,
$X=d|x|^2/2$ and $s=|x|^2$. Thus the theorem recovers the
differential identities of the Euclidean radial function with an
error measured at the boundary. It assumes no Ricci curvature,
volume or interior metric comparison bound. The existence argument
uses a Poincar\'e constant for the fixed filling. This constant does
not enter the estimates \eqref{intro:radial-estimate}--\eqref{intro:radial-minimum}.

The density $\rho$ may be small on a region whose volume is not
controlled. Moreover $\delta_\Sigma$ differs from the signed
integral $\int_\Sigma(n-1-H_h)$. These distinctions remain relevant
in the harmonic-function, volume and capacity comparisons of
Section~\ref{sec:harmonicmaps}. The signed comparison needed for
Theorem~\ref{gr:by} requires the boundary conditions and changes of
weight described in the proof outline below.

\subsection{Initial data with positive cosmological constant in general relativity}

In dimension three, Theorem~\ref{gr:by} holds for oriented fillings and reads
\begin{equation}\label{gr:byineq}
 \frac1{8\pi}\int_\Sigma
 \left(\tfrac2R\sqrt{1-\lambda R^2}-H_g\right)d\sigma_g\geq0 .
\end{equation}
Let us now return to the question concerning de Sitter space raised
at the beginning of the article. Denote by $K$ the second fundamental form of the initial
hypersurface and by $\mu$ and $J$ the matter energy and momentum
densities. If $\tr_g K=0$ and $\mu\geq |J|_g$, the Hamiltonian
constraint gives
$R[g]-2\Lambda=16\pi\mu+|K|^2\geq0$.
We can therefore take $\lambda=\Lambda/3$ in \eqref{gr:byineq}.
In the range of Theorem~\ref{gr:by}, writing $\overline H_g$ for
the average of $H_g$, we obtain
\[
 E_{\rm dS}(\Sigma)
 :=R\left(\sqrt{1-R^2/l^2}-\frac{R\overline H_g}{2}\right)\geq0 .
\]
If the rate of decrease of area agrees with that in de Sitter
space, the equality statement gives the round metric on the whole
region. The constraint then gives $K=0$ and $\mu=J=0$. In
particular, if $K$ is nonzero somewhere in the interior, the
area must decrease more slowly at the boundary than it does in
the reference ball, even in vacuum.

More generally, since $|K|^2\geq(\tr_g K)^2/3$, the constraint
gives $R[g]\geq 6(l^{-2}-\beta^2)$ if $|\tr_g K|\leq3\beta<3/l$.
Here we compare with a ball in the de Sitter slice with $K=\pm\beta g$,
whose sectional curvature is $l^{-2}-\beta^2$.

In what sense does this give a quasi-local positive energy
principle relative to the de Sitter vacuum in the strong-field
regime? The quantity which we require to be small is
$R\sqrt{l^{-2}-\beta^2}$. On a maximal slice this is just $R/l$.
It gives no upper bound for the curvature in the interior.
To see this, fix $0<R/l\leq\sin r_3$, the range for constant
$H_g$, and consider the time-symmetric Schwarzschild--de Sitter
metric
\[
 g_m=\frac{ds^2}{F(s)}+s^2\sigma,\qquad
 F(s)=1-\tfrac{2m}{s}-\frac{s^2}{l^2}.
\]
On the sphere $s=R$ with $F(R)>0$, take the normal towards
increasing $s$. Then $RH_g/2=\sqrt{F(R)}$.
Consequently
\[
 E_{\rm dS}(\Sigma)=R\big(\sqrt{1-R^2/l^2}-\sqrt{F(R)}\big)
        =\frac{2m}{\sqrt{1-R^2/l^2}+\sqrt{F(R)}} .
\]
Thus the boundary metric and mean curvature for $m<0$ cannot be
realized by \emph{any} smooth compact maximal filling as above,
irrespective of symmetry. The direction of the normal matters here.
In the negative mass examples of Aranguren and Vera~\cite{AV} the
area radius decreases towards the exterior at the matching sphere.
The outward mean curvature there is negative.

For $m>0$ let $r_h<R$ be the black hole horizon radius.
The region $r_h\leq s\leq R$ has a minimal inner boundary
and satisfies the hypotheses of Theorem~\ref{gr:by}. Since
$2m=r_h(1-r_h^2/l^2)$, we may let $r_h$ increase to $R$.
Then $2m/R$ approaches $1-R^2/l^2$ and $RH_g/2$ tends to zero.
Thus even for small $R/l$ the sphere can lie arbitrarily close
to a black hole horizon.

How much can we estimate in the interior from this boundary
measurement? Return to a maximal slice and suppose in addition
that $\partial M=\Sigma$, $RH_g\geq1$ and
$R\overline H_g/2\geq\cos r_3$. Keeping the scalar curvature term
in the spinor argument gives
\[
 \begin{aligned}
 E_{\rm dS}(\Sigma)\sqrt{1-R^2/l^2}-\frac{E_{\rm dS}(\Sigma)^2}{2R}
  &=\tfrac R2\left(1-\frac{R^2}{l^2}-\frac{R^2\overline H_g^{\,2}}{4}\right)\\
  &\geq\frac{R^3}{12}
 \frac{\displaystyle\int_M(16\pi\mu+|K|^2)w\,dv_g}
      {\displaystyle\int_M w\,dv_g},
 \end{aligned}
\]
where $w$ is a positive function on the filling. To get the Hawking
mass with the cosmological term subtracted one must add
\[
 \frac{R^3}{8}\left(\overline{(\tr_\Sigma K)^2}
                  -\overline{(H_g-\overline H_g)^2}\right)
\]
to the left hand side. For constant mean curvature the variance
vanishes, whereas the term involving $\tr_\Sigma K$ remains. Thus even in vacuum with $K$ vanishing near the boundary,
a measurement on $\Sigma$ controls a weighted average of $|K|^2$
throughout the region. The variance term records the distinction
between the total mean curvature comparison and a comparison for
the Hawking mass. The latter requires the additional hypotheses
stated in Theorem~\ref{gr:density}. Let us explain where the weight
comes from.

\subsection{The main ideas of the proof}\label{intro:idea}

Now we describe the main ideas behind the proof briefly. The spinor-based technique used here has further applications. The conformal factor which takes a round cap to the Euclidean
ball is a function of $|x|^2$. On an arbitrary filling we can
still make the scalar curvature zero. But where is the center
from which to measure distance? We shall see that the spinors
which detect flatness also supply a substitute for $|x|^2$ and
its differential.
The integral identities will allow us to carry out
the comparison without having to show that the functions so
constructed form a system of coordinates. The first four steps give both comparisons for a
connected boundary with $RH_g\geq(n-1)/2$ in the common range
$r\leq1/\sqrt{200n}$. Step~5 concerns only the improvement in high
dimensions. In Step~6 we allow arbitrary positive mean curvature
and additional boundary components.

\pdfbookmark[3]{1. The conformal change}{introstep1}
\lead{\hyperref[sec:scalar]{1. The conformal change}}
Put $k=n-1$, $t=1-\cos r$ and $G=(\sin r)^{-2}g$. Thus the
boundary is the unit sphere. Choose $W>0$, with $W|_\Sigma=1$, so
that $h=WG$ has zero scalar curvature. Write $N$ for the common
outward unit normal on $\Sigma$. If $g$ is round, stereographic
projection followed by a dilation gives
\[
 h=g_{\rm Eucl},\qquad W=\left(1+\tfrac t2(|x|^2-1)\right)^2,
 \qquad \partial_NW=2t\quad\text{on }\Sigma .
\]
For Theorem~\ref{gr:by} we take $G=R^{-2}g$ and $\sin r=R\sqrt\lambda$.
In either case $R_G\geq nk(2t-t^2)$. Put $\omega=|\Sph^k|$ and
$V=\sqrt W$. Since $H_h=H_G+k\partial_NV$, we have
\begin{equation}\label{intro:split}
 \int_\Sigma\big(k(1-t)-H_G\big)
   =\underbrace{\int_\Sigma(k-H_h)}_{M_0}
       +k\left(\int_\Sigma\partial_NV-t\omega\right).
\end{equation}
On the model both terms on the right vanish. We will show that
$M_0$ is nonnegative and that the second term is bounded below
by $-7M_0/8$. In particular, equality in the total mean curvature
comparison will force $M_0=0$.

\pdfbookmark[3]{2. An elliptic boundary condition}{introstep2}
\lead{\hyperref[sec:energy]{2. An elliptic boundary condition}}
Let $\Phi_0$ be a parallel orthonormal frame of spinors on
$\R^n$ and $\Phi$ its restriction to the unit sphere. The
spinorial Gauss formula gives $\A\Phi=k\Phi/2$ for the boundary
Dirac operator $\A$. Thus $\Phi$ satisfies the boundary Killing equation
and has no negative spectral part.
Use the real part of the Hermitian product averaged over the
columns, so that $|\Phi|=1$. For a solution of $D_h\Psi=0$ write
$\Psi|_\Sigma=\Phi+\eta$. The integrated Lichnerowicz formula gives
\[
 \int_M|\nabla\Psi|^2=\tfrac12 M_0+
    \int_\Sigma(k-H_h)\ip{\Phi}{\eta}
       +\int_\Sigma\ip{(\A-H_h/2)\eta}{\eta}.
\]
Let $\eta_\pm=\Pi_\pm\eta$ be the positive and negative spectral
parts with respect to $\A$. If we put $\eta_+=0$, the last
integral has the desired sign. However, $\int_\Sigma\ip{\Phi}{\eta}=0$
does not dispose of the middle integral since $H_h$ varies.

The main point here is that can we make $\ip{\Phi}{\eta}$ vanish at every point?
Prescribing this one real component leaves infinitely many
solutions even on the ball. We therefore prescribe the positive
spectral part of $\eta$ in terms of its negative spectral part.
To this end, put
\[
 \mathscr A=\A+\frac{k-2}{2}
\]
and define $Tu=u\Phi$ for a real-valued function $u$ on $\Sigma$,
so that $T^*\eta=\ip{\Phi}{\eta}$. Let
\[
 G_+=T^*\Pi_+|\mathscr A|^{-1}T.
\]
We shall show in Lemma~\ref{trace} that $G_+$ is invertible.
We now define the operator $K$ from the negative to the positive
spectral subspace of $\A$ by
\[
 K=-\Pi_+|\mathscr A|^{-1}T
       \left(T^*\Pi_+|\mathscr A|^{-1}T\right)^{-1}T^*.
\]
The full boundary condition is
\[
                  \eta_+=K\eta_-.
\]
The negative part $\eta_-$ is determined by solving the Dirac
equation subject to this boundary condition. To see why we
choose $K$ in this manner, observe that
\[
 T^*\eta_+=-G_+G_+^{-1}T^*\eta_-=-T^*\eta_-,
\]
and consequently
\[
 \ip{\Phi}{\eta}=\ip{\Phi}{\eta_++\eta_-}=0
 \qquad\text{pointwise on }\Sigma.
\]
Moreover, among all positive spectral components which cancel
the component of $\eta_-$ along $\Phi$ at each point, our choice
minimizes the quadratic form
\[
 \int_\Sigma\ip{\mathscr A\eta_+}{\eta_+}.
\]
Making use of the Killing equation satisfied by $\Phi$ on the
unit sphere, we show that
\[
 \int_\Sigma\ip{\A\eta}{\eta}
 \leq-\frac{k-2}{2}\int_\Sigma|\eta|^2.
\]
Prescribing this one real component leaves infinitely many
solutions even on the ball. The full boundary condition is
\[
                  \eta_+=K\eta_- ,
\]
where $K$ is defined the later section 
The negative part is determined by solving the equation. We choose
$K\eta_-$ to cancel the component of $\eta_-$ along $\Phi$ at
each point, minimizing the positive contribution to the quadratic
form of $\A+(k-2)/2$. The Killing equation on the sphere gives
\[
 \ip{\Phi}{\eta}=0,\qquad
 \int_\Sigma\ip{\A\eta}{\eta}
      \leq-\tfrac{k-2}{2}\int_\Sigma|\eta|^2 .
\]
It is the full relation $\eta_+=K\eta_-$ which gives an elliptic
problem. Indeed, on the decaying modes of the principal equation
the symbol of $\Pi_+-K\Pi_-$ is the identity. Since $H_h\geq H_G\geq k/2$,
we obtain
\[
       \int_M|\nabla\Psi|^2+\tfrac{3k-4}{4}\int_\Sigma|\eta|^2
                      \leq\tfrac12 M_0 .
\]
If $M_0=0$, then $\Psi$ is parallel on $M$ and agrees with
$\Phi$ on $\Sigma$. Extend $w\cdot x$ harmonically to $M$ and call the
extension $u_w$. The integrated Lichnerowicz formula applied to
$\cl(\nabla u_w)\Psi-\Psi C_w$, where $C_w$ represents Euclidean
Clifford multiplication by $w$, gives $|\nabla u_w|=|w|$ for
every $w\in\R^n$. Thus the harmonic extensions of the coordinate
functions give the desired isometry onto the Euclidean ball
(Lemma~\ref{zero}). It remains to estimate the normal derivative
in \eqref{intro:split}.

\pdfbookmark[3]{3. The spinorial position and squared distance}{introstep3}
\lead{\hyperref[sec:tuple]{3. The spinorial position and squared distance}}
To see what is needed to estimate this derivative, integrate the inequality
$\Delta_h W\geq n(2t-t^2)+(n+2)|dW|^2/(4W)$ with weight
one. With $|M|_h$ denoting volume, we obtain
\[
 \int_\Sigma(2t-\partial_NW)\leq
 2t\big(|\Sph^k|-n|M|_h\big)+nt^2|M|_h
               -\tfrac{n+2}{4}\int_M\frac{|dW|^2}{W}.
\]
On the ball the first term vanishes by $\divg x=n$. The last
two cancel since $|dW|^2/W=4t^2|x|^2$ and
$(n+2)\int_{B_1}|x|^2=n|B_1|$. Thus even the terms of order
$t^2$ cannot simply be estimated by a small constant. We need
the cancellation on the ball with an error controlled by $M_0$.

Let $C_i$ be the constant matrices given by
$\cl_{\rm E}(\partial_i)\Phi_0=\Phi_0 C_i$, where $\cl$ denotes
Clifford multiplication. On the ball $D_{\rm E}(x_i\Phi_0)=\Phi_0 C_i$.
On $M$ we therefore solve $D_hY_i=\Psi C_i$ and put
\[
 \chi=\sum_iY_i C_i,\qquad
 X_i=\ip{\cl_i\Psi}{\chi},\qquad \widehat s=|\chi|^2,\qquad \rho=|\Psi|^2 .
\]
Here $\cl_i=\cl(e_i)$ in an orthonormal frame. On the ball
$\chi=\cl_{\rm E}(x)\Phi_0$, $X=x$ and $\widehat s=|x|^2$.
Since $C_i^2=-\Id$, we have $D_h\chi=-n\Psi$. Hence
\[
 \divg X=\ip{D_h\Psi}{\chi}-\ip{\Psi}{D_h\chi}=n\rho,\qquad
                     n\int_M\rho=\int_\Sigma X(N).
\]
This takes the place of the Euclidean volume identity.
Let $T_i=\nabla_i\chi-\cl_i\Psi$. Metric compatibility and the real pairing give
$\partial_i\widehat s/2=\ip{\nabla_i\chi}{\chi}=X_i+\ip{T_i}{\chi}$.
On taking the divergence we get
$\divg\big(\tfrac12d\widehat s-X\big)=|T|^2$.
Indeed $D_h^2\chi=-nD_h\Psi=0$, so that
$\Delta|\chi|^2/2=|\nabla\chi|^2$. In this last square the mixed
term vanishes since $\sum_i\cl_iT_i=0$. In particular, integrating
the error against a gradient leaves a quadratic term in the
interior. An estimate of the error by Cauchy--Schwarz alone
would in general give only $\sqrt{M_0}$.

There is one difficulty. The function $\widehat s$ need not be
one on $\Sigma$. To obtain a function with this boundary value
apply Step~2 to $Y=(Y_i)_i$ after a constant linear change $B$,
with reference value $B(x_i\Phi)_i$. By pointwise orthogonality,
\[
 |BY|^2=j+|B(Y-x\Phi)|^2\quad\text{on }\Sigma,\qquad
                 j=|B(x_i\Phi)_i|^2 .
\]
Consequently $s=\min\{|BY|^2/j,1\}$ has the required boundary
value. We use $s$ in the conformal factor and $\widehat s$ in
the divergence calculation. Both are $|x|^2$ on the ball.

\pdfbookmark[3]{4. The scalar comparison and the radius}{introstep4}
\lead{\hyperref[sec:compare]{4. The scalar comparison and the radius}}
How should we integrate the equation for $V$? Write
$D(s)=1+t(s-1)/2$ and put
\[
 F(s)=\frac{D(s)-ts}{(1-t)D(s)^n}.
\]
This function equals one on $\Sigma$. Its choice can be understood
by first doing the calculation on the ball. Vary the scale in the
round conformal factor. The derivative gives the positive solution
of the linearized scalar equation, normalized to be one on the
boundary. On writing the equation in terms of $V$ this gives $F$.
Testing the scalar equation with $F$ brings out the cancellation
$\frac D V-2+\frac V D=\frac{(V-D)^2}{VD}$.
For a term linear in the error of the distance we use Step~3.
For instance, if $P(1)=0$, then
\[
  \int_M dP(s)\cdot\big(\tfrac12d\widehat s-X\big)
              =-\int_M P(s)|T|^2 .
\]
There is no boundary term. This is the reason for keeping the
two squared distances.
Keeping the scalar curvature term in this calculation we obtain,
for $0\leq nt\leq1/220$,
\begin{equation}\label{intro:comparison}
 \int_\Sigma(k(1-t)-H_G)
 \geq\frac18M_0+\frac12\int_M
       \big(R_G-nk(2t-t^2)\big)F(s)V^{n-1}\,dv_G .
\end{equation}
Only $R_G\geq0$ and $H_G\geq k/2$ are needed here. The scalar
curvature lower bound of our theorems makes the last term nonnegative.
Equality in the total mean curvature comparison now forces $M_0=0$.
Step~2 gives the Euclidean ball and the square in the scalar equation
gives $V=D(|x|^2)$.

We can also choose the comparison cap after measuring $H_g$.
In dimension three let $2(1-t)=R\overline H_g$. If $RH_g\geq1$
and $R\overline H_g/2\geq\cos r_3$, then $0\leq3t\leq1/220$,
since $H_G\leq H_h$ and $M_0\geq0$. The boundary integral vanishes,
and with $w=F(s)V^2$ we get
\[
 \frac{\int_M R[g]\,w\,dv_g}{\int_M w\,dv_g}
 \leq\frac6{R^2}\left(1-\frac{R^2\overline H_g^{\,2}}4\right).
\]
Subtracting $2\Lambda$ and using the Hamiltonian constraint gives
the interior estimate stated above.

\pdfbookmark[3]{5. Signed boundary integrals and the larger radius}{introstep5}
\lead{\hyperref[sec:exterior]{5. Signed boundary integrals and the larger radius}}
To reach $n(1-\cos r)=3/4$ we need a better estimate for
$ds/2-X$ than the one obtained by fixing $s=1$ on $\Sigma$.
We let the trace vary, measuring its error by the energy of its
harmonic extension to the exterior. With the same $\Phi$ as in
Step~2 we now solve the Atiyah--Patodi--Singer boundary problem
\[
                  D_h\Psi=0,\qquad \Pi_+(\Psi|_\Sigma)=\Phi .
\]
Write $\Psi|_\Sigma=\Phi+\eta$. Only $\Phi$ was prescribed.
The unknown part $\eta$ has precisely the sign of the spectrum
which allows us to continue it to the Euclidean exterior
$E=\{|x|\geq1\}$. Indeed the exterior equation in the radial
parallel frame is $\partial_R\Psi=R^{-1}(\A-k/2)\Psi$. Thus an
eigencomponent $\eta_\lambda$ with $\lambda<0$ extends as
$R^{\lambda-k/2}\eta_\lambda$, which tends to zero. The positive
part extends as $\Phi_0$.

Put $\rho=|\Psi|^2$ for this solution. The integrated Lichnerowicz
formula on $M$ gives
\[
 \int_M|\nabla\Psi|^2
   =\tfrac12\int_\Sigma(k-H_h)\rho
      +\int_\Sigma\ip{(\A-k/2)\eta}{\eta}.
\]
There is no mixed term since $(\A-k/2)\Phi=0$. The last integral
is exactly $-\int_E|\nabla\Psi|^2$, by the radial equation and
integration by parts on $E$. Consequently
\begin{equation}\label{intro:E}
 E_0:=\int_{M\cup E}|\nabla\Psi|^2=\tfrac12\int_\Sigma(k-H_h)\rho .
\end{equation}
Again, $E_0=0$ gives the parallel frame of Step~2. This time
we have to change the weight $\rho$ in a signed integral.
For this purpose assume $H_h\geq k(1-1/n)$ and put
$\kappa=1+n^{-1/2}$. Minimize
\[
 Q(w)=\int_{M\cup E}|dw|^2-\kappa\int_\Sigma(k-H_h)w^2
\]
over functions with matching traces and limit one at infinity.
For a variation with zero limit, the exterior energy alone is at
least $n-2$ times the squared boundary norm. This absorbs the
loss $\kappa k/n$ for large $n$. The minimizer $v$ is positive,
harmonic on each side, and satisfies
$\partial_Nv_{\rm in}-\partial_Nv_{\rm out}=\kappa(k-H_h)v$.
Putting $e^2=\int_\Sigma(k-H_h)v$, testing with $v-1$ and
comparing with $|\Psi|$ give
\[
 -\kappa e^2=Q(v)\leq Q(|\Psi|)\leq-(2\kappa-1)E_0 .
\]
Since $M_0\geq0$ by Step~2, testing with $1-1/v$ gives
$\int_{M\cup E}|d\log v|^2=\kappa(e^2-M_0)\leq\kappa e^2$.
If $w$ is a change of weight extended to both sides with zero
limit at infinity, the test $w/v$ therefore gives
\[
 \int_\Sigma(k-H_h)w
 =\frac1\kappa\int_{M\cup E}
   \big(d\log v\cdot dw-w|d\log v|^2\big).
\]
Thus for bounded $w$ it suffices to estimate $\|dw\|_2$ by a
multiple of $e$ to obtain an error of order $e^2$. This is the
required estimate for a signed boundary integral with no upper
bound on $H_h$. The spinors supply the gradient estimate when
$w$ is the error in the squared distance.

For these spinors take $\Pi_+(Y_i|_\Sigma)=\Pi_+(x_i\Phi)$
in Step~3. Then $\Pi_+(\chi|_\Sigma)=0$ and $\divg X=n\rho$.
Write $\|\cdot\|_*^2$ for the Dirichlet integral of the decaying
harmonic extension to $E$. We vary $s$ and its trace to minimize
\[
          \int_M\big|\tfrac12ds-X\big|^2+\tfrac14\|s-1\|_*^2 .
\]
Now $\Delta s=2n\rho$ exactly. The boundary condition relates
the two normal derivatives. The minimum is bounded by
$(C_0+o(1))E_0$ with $C_0(3/4)^2\exp(3/8)<1$.

How do we use $\divg X=n\rho$ in the scalar equation? Put
$m=(n-2)/2$, $\varphi=W^{-m/2}$ and $p=1+2/m$. We have
$-\Delta\varphi\geq\lambda_{\rm lin}\varphi^p$ with
$\lambda_{\rm lin}=nm\sin^2r/2$. Take the tangent line to the
right hand side at $\varphi_0=(1+t(s-1)/2)^{-m}$. We would like
to multiply this line by $\rho$, which may exceed one. The jump
conditions give $\rho\leq v^{1/\kappa}\leq b:=1+(v-1)/\kappa$,
and $b<2$ for large $n$. Thus $0\leq\rho(2-b)\leq1-(b-1)^2$.
Multiplying by $\rho(2-b)$ gives a lower bound, and the equation
$-\Delta f=p\lambda_{\rm lin}\varphi_0^{p-1}\rho(2-b)f$ cancels
the term linear in $\varphi$ by Green's formula. We obtain a
positive multiple of $e^2$ as a lower bound for
$\int_\Sigma(k(1-t)-H_G)f$. The pointwise hypothesis forces
$e=0$. For the integral comparison we still have to remove $f$.

\pdfbookmark[3]{6. Removing the boundary weight}{introstep6}
\lead{\hyperref[sec:total]{6. Removing the boundary weight}}
We have yet to account for points where $H_g$ may be arbitrarily
small. Attach a collar of scalar curvature $n(n-1)\lambda$ foliated
by round spheres of radii $R\leq s\leq L$. Write $z$ for the ratio
of the mean curvature to its model value. For data constant on
each sphere, $s^{n-2}(1-\lambda s^2)(z^2-1)$ is conserved. Hence
\[
 z(R)=\left(1+\frac{L^{n-2}(1-\lambda L^2)}
                        {R^{n-2}(1-\lambda R^2)}(z(L)^2-1)\right)^{1/2}.
\]
For variable data the integral of the same square root increases
outwards by an integral of a squared angular derivative.

For $R\sqrt\lambda\leq1/\sqrt{200n}$ we choose $L=3R/\sqrt5$.
The radial comparison gives $LH(L)\geq k/2$, while
$n(1-\sqrt{1-\lambda L^2})\leq1/220$. Thus Step~4 applies
at the outer sphere with no boundary weight. In large dimensions
the cost of removing the weight $f$ of Step~5 contains the factor
$(R/L)^{n-2}$. Even a small fixed increase of radius makes this
error exponentially small. In both cases equality forces the
angular derivative to vanish on every sphere. Hence $H_g$ was
constant and we are back to the pointwise comparison. To deal
with additional boundary components we double across them, cap
the second copy of $\Sigma$ and use the strict scalar curvature
inequality on the cap.

\subsection{Comparison with earlier work}

A point in the proof of Brendle and Marques~\cite{BM} is
particularly relevant here. On the round cap the function
$\cos s$, where $s$ is the geodesic distance from the center,
satisfies $\nabla^2\cos s=-(\cos s)g_{\rm round}$. It lies in
the kernel of the formal adjoint of the linearized scalar curvature
operator. Integrating with this weight cancels the first variation
in the interior. After fixing the gauge, Brendle and Marques
estimate the quadratic terms, including those on the boundary,
and use smallness of the perturbation to absorb the remainder.
The role of the weight in our argument can already be seen on
the Euclidean ball. Differentiating the conformal factor under
dilations produces a solution of the linearized scalar equation.
The point is to obtain the cancellation on an unknown filling,
where we have neither a background radial coordinate nor a small
remainder in a metric expansion.

The argument in~\cite[Section~6]{MYsize} recovered the metric itself from
spinors, using bounds on the metric and its inverse. Here the
identities for $X$ and the squared distance in Step~3 supply the
part of the model geometry needed in the scalar comparison. Their
error bounds are uniform over the allowed fillings. We impose no
comparison of metrics in the interior as in the sphere theorem of
Llarull~\cite{Llarull} or the three-dimensional cap theorem of
Hu, Liu and Shi~\cite{HuLiuShi}.

In the proof of Zhang and Zhao~\cite{ZZ} one attaches a Schwarzschild
exterior and makes a conformal change. The mass of the resulting
asymptotically flat manifold controls the error in a weighted volume
comparison. An important step in their proof is the construction of
coordinates away from a set of small capacity. For this they use
estimates for minimal graphs from the work of Wang and
Zhang~\cite{WZ} on the stability of the positive mass theorem.
See also Dong and Song~\cite{DS} for the stability theorem in
dimension three. The first order terms coming from the metric
and the displacement of the boundary cancel in the volume
comparison in~\cite{ZZ}.

Our argument uses the identity $\divg X=n|\Psi|^2$ on the
entire filling, including the zero set of $\Psi$. It does not
require the functions $\ip{Y_j}{\Psi}$ to give coordinates.
Integrating the identity over sublevel sets of the squared
distance gives the volume and capacity estimates below. The
boundary normalization and the quadratic defect identity provide
the additional control required by the scalar comparison.

Min-Oo~\cite[Section~3.4]{MinOoAPS} asked whether the
Atiyah--Patodi--Singer boundary condition for harmonic spinors
could be used to study rigidity in the presence of a lower bound
on scalar curvature and prescribed boundary geometry. We refer to
Hijazi, Montiel and Zhang~\cite{HMZ} and Hijazi, Montiel and
Rold\'an~\cite{HMR} for the boundary identities and elliptic
problems for the Dirac operator. More recently, Cecchini, Hirsch
and Zeidler~\cite{CHZ} used extensions of boundary spinors and
index theory to obtain rigidity results for spin fill-ins of
non-negative scalar curvature. See also Lott~\cite{Lott} for
scalar curvature comparison on manifolds with boundary.
Raulot~\cite{Raulot} estimates the norm of the spacetime mean
curvature vector for spin initial data satisfying the dominant
energy condition in dimensions three through seven. These works
provide the setting for our boundary problem. The additional
requirement here is to impose pointwise orthogonality while
preserving both ellipticity and the sign of the boundary quadratic
form, as in Lemma~\ref{trace}.

In de Sitter space the static Killing field becomes spacelike
beyond the cosmological horizon~\cite{ABK}. For positivity at
infinity see Kastor and Traschen~\cite{KT} for conformal time
translations, Luo, Xie and Zhang~\cite{LXZ} for two classes of
asymptotically de Sitter data, and Szabados and Tod~\cite{SzTod}
for a Bondi-type mass. Liang and Zhang~\cite{LZ} give examples of
negative energy when the mean curvature bounds in~\cite{LXZ} fail.

For compact regions, Avalos, Ling and Piubello~\cite{ALP} and Ling
and Piubello~\cite{LP} study a quasi-local energy for data with
$K$ a constant multiple of $g$, using the expanding flat slicing of
de Sitter space. Agostiniani, Borghini and Mazzieri~\cite{ABM}
characterize de Sitter space by mass invariants for time-symmetric
data. Here the bound on $\tr_g K$ selects a positively curved
reference slice. We impose no size bound on the trace-free part
of $K$ and make no assumption on an exterior spacetime.

An earlier attempt by the first author~\cite{Mondal} using the
real Killing connection contained an error. Here we use the
ordinary Dirac operator of the scalar-flat metric throughout.
The positive lower bound for the original scalar curvature
enters through the conformal factor.

A related pair of spinor equations occurs in Shaw's work on
angular momentum and center of mass, discussed by
Wieland~\cite[(11a)--(11b)]{Wieland}. See also B\"ackdahl and
Valiente Kroon~\cite{BVK} on approximate twistors. Here
$T_i=\nabla_i\chi+\cl_iD_h\chi/n$ is the twistor derivative.
We use the paired equations with boundary values adapted to the
round filling problem. The resulting estimates control the
twistor derivative, the boundary flux, and the error in the squared
distance by the boundary mean curvature deficit. The graph
condition gives the pointwise cancellation needed for the uniform
comparison, while the transmission weight controls the signed
integrals used for the larger radius.

\subsection{Geometric estimates supplied by the spinors}

We recall the radial estimate of Theorem~\ref{intro:radial}
in the form used for the sublevel-set comparisons. On a spin
filling of the unit sphere with $R_h\geq0$ and $H_h\geq0$,
the spinorial one-form satisfies
\[
 \int_M|\nabla X-\rho h|^2\,dv_h+
 n\int_\Sigma |X-N^\flat|^2\,d\sigma
       \leq C\int_\Sigma (k-H_h)_+\,d\sigma ,
\]
where $N^\flat$ is dual to the outward unit normal,
$(k-H_h)_+=\max\{k-H_h,0\}$ and $C$ is independent of $n$.
On the Euclidean ball $X=d|x|^2/2$. In
Section~\ref{sec:harmonicmaps} we use the flux of $X$ to estimate
the $\rho$-weighted volume of sublevel sets of the minimizer in
Step~5. For fixed $0<r_1<r_2<1$ the capacity between the levels
$s=r_1^2$ and $s=r_2^2$ differs from
$|\Sph^{n-1}|/\int_{r_1}^{r_2}u^{1-n}\,du$ by at most
$C(n,r_1,r_2)(\int_\Sigma(k-H_h)_+)^{1/2}$ if this integral
is at most one. For related uses of functions
constructed from Green's functions and capacitary potentials
see Colding and Minicozzi~\cite{CM} and Oronzio~\cite{Oronzio}.

In dimension three the signed integral $\int_\Sigma(2-H_h)$
is $8\pi$ times the Brown--York mass. The compact spinor proof
of its positivity in Section~\ref{sec:weight} gives more. If
$H_h\geq h_0>0$, Corollary~\ref{by:osc} bounds
$\|H_h-\overline H_h\|_{\dot H^{-1}}^2$ by a multiple of this
signed integral, where $\overline H_h$ is the average of $H_h$. This still allows rapid oscillations, so it
leaves open whether the positive part in the capacity estimate
can be replaced by the mass. For the Wang--Yau problem under
additional hypotheses see~\cite{MYmass}.

We also construct $n$ harmonic functions whose differentials
are close in $L^2$ to an orthonormal coframe where $\rho$ is
bounded below. In the almost splitting theorem of Cheeger and
Colding~\cite{CC} one has a lower Ricci curvature bound. Here
we have only the scalar curvature bound, and the volume where
the spinors are small may be large. Consequently we do not obtain a comparison of
the metrics on the entire filling. In both the harmonic function
and the capacity estimates we use $\int_\Sigma(k-H_h)_+$, which
can be much larger than $\int_\Sigma(k-H_h)$.

\subsection{Further questions in general relativity}

Let $r_h$ tend to zero in the Schwarzschild--de Sitter example,
keeping $R$ fixed. Then $E_{\rm dS}(\Sigma)\to0$, whereas the
sectional curvature tangent to the totally geodesic inner boundary
is $r_h^{-2}$. What part of the geometry must be close to that of
the de Sitter ball? Even for maximal fillings with a single boundary
component as above, do the weighted volumes and capacities converge
to their Euclidean values after the scalar-flat conformal change and
rescaling as $E_{\rm dS}(\Sigma)\to0$ with $R,\Lambda$ fixed?

When a horizon is present one can ask for a localized Penrose
inequality. Take $K=0$, $R[g]\geq2\Lambda$ and a round outer sphere
of constant positive mean curvature in the range of Theorem~\ref{gr:by}.
Let the inner boundary be a connected outer-minimizing minimal
surface of area $4\pi r_h^2$ homologous to $\Sigma$, with no other
closed minimal surfaces. Does one have
\[
 m_H^\Lambda(\Sigma)=
 \tfrac R2\left(1-\frac{\Lambda R^2}{3}-\frac{R^2H_g^2}{4}\right)
 \ \geq\ \frac{r_h}{2}\left(1-\frac{\Lambda r_h^2}{3}\right)\,?
\]
In Schwarzschild--de Sitter both sides equal $m$. In
Section~\ref{sec:gr} the asymptotically flat comparison gives
$r_h/2-\Lambda R^3/6$. Can one recover the missing
$\Lambda(R^3-r_h^3)/6$ from the scalar curvature between the two surfaces?

One can also ask when a horizon must occur. In the spirit of
Schoen and Yau~\cite{SYblack}, can concentration of
$16\pi\mu+|K|^2$ on the sublevel sets of the spinorial distance
on a maximal slice force a marginally outer trapped surface?
In vacuum one would have to relate the concentration of $|K|^2$
to the outgoing expansion $H_S+\tr_S K$ of a surface $S$.
A formation result would further require an evolution starting
without such a surface and meeting the criterion on a later slice.

Finally, even in Schwarzschild--de Sitter, $E_{\rm dS}(\Sigma)$
varies with the radius while $m$ stays fixed. Consider observers
on a timelike hypersurface foliated by round spheres on successive
maximal slices. After accounting for the work due to the motion of
the boundary, which matter and gravitational fluxes in the
Brown--York balance law~\cite{BY,MEM} can one estimate using the
spinor identities on the slices?

\section{Notation and spinorial boundary identities}\label{sec:notation}

We write $n=\dim M$, $k=n-1=\dim\Sigma$ and
\[
 a=\sin r,\qquad c=\cos r,\qquad t=1-c,\qquad
 a^2=2t-t^2,\qquad q=nt,\qquad \omega=|\Sph^k|.
\]
In Theorem~\ref{main} set $G=a^{-2}g$ and in Theorem~\ref{gr:by}
set $G=R^{-2}g$, with $\sin r=R\sqrt\lambda$ in the latter case.
Both $G$ and its scalar-flat representative $h=V^2G=WG$ induce
the unit round metric $\sigma$ on $\Sigma$. Unless otherwise
indicated we use $h$ on $M$, including the identification of
one-forms with vectors, and $\Delta=\divg\nabla$. For the outward
unit normal $N$ we take $SZ=\nabla_ZN$ and $H=H_h=\tr S$, so
$H=k$ on the Euclidean unit sphere. We suppress the measures
$dv_h,d\sigma,dx$ and denote the $L^2$ norm by $\|\cdot\|_2$,
or by $\|\cdot\|_\Sigma$ on the boundary.

We use the full complex spinor bundle $\mathbb S M$, of rank
$d_{\rm sp}=2^{\lfloor n/2\rfloor}$, associated to the spin lift
of the oriented orthonormal frame bundle. Clifford multiplication
and the spin connection satisfy
\begin{align}
 \cl(U)^*&=-\cl(U),\qquad
 \cl(U)\cl(V)+\cl(V)\cl(U)=-2h(U,V)\Id,\label{eq:clifford}\\
 \nabla_U(\cl(V)\psi)&=\cl(\nabla_UV)\psi+\cl(V)\nabla_U\psi .
 \label{eq:clifford-compat}
\end{align}
In an orthonormal frame set $\cl_i=\cl(e_i)$ and $\nabla_i=\nabla_{e_i}$.
The Schr\"odinger--Lichnerowicz formula~\cite{Lichnerowicz} reads
\begin{equation}\label{eq:schlic}
 D_h=\sum_{i=1}^n\cl_i\nabla_{e_i},\qquad
 D_h^2=\nabla^*\nabla+\tfrac14R_h .
\end{equation}

For matrices of $d_{\rm sp}$ spinor columns use the real pairing
$\ip{\psi}{\zeta}=d_{\rm sp}^{-1}\operatorname{Re}\tr(\psi^*\zeta)$.
An orthonormal frame has norm one. Thus
$e_i(|\psi|^2)=2\ip{\nabla_i\psi}{\psi}$ and
$\ip{\cl_i\psi}{\zeta}=-\ip{\psi}{\cl_i\zeta}$.
We use $H^j=W^{j,2}$ with covariant derivatives and trace in
$H^{j-1/2}(\Sigma)$ for $j\geq1$. We write $f_+=\max(f,0)$.

On $\mathbb S M|_\Sigma$ the spinorial Gauss formula~\cite{HMZ}
and our conventions for a tangential orthonormal frame $(e_\alpha)$ are
\begin{equation}\label{eq:boundaryA}
 \cl_N=\cl(N),\qquad \cl_\Sigma(Z)=\cl_N\cl(Z),\qquad
 \nabla^\Sigma_Z=\nabla_Z-\tfrac12\cl_\Sigma(SZ),\qquad
 \A=\sum_{\alpha=1}^k\cl_\Sigma(e_\alpha)\nabla^\Sigma_{e_\alpha}.
\end{equation}
The self-adjoint operator $\A$ has spectral projections $\Pi_\pm$
onto its positive and negative eigenspaces. It anticommutes with
$\cl_N$, which is parallel for $\nabla^\Sigma$. In a principal frame
$\sum_\alpha\cl_\Sigma(e_\alpha)\cl_\Sigma(Se_\alpha)=-H\Id$,
so multiplication by $\cl_N$ gives
\begin{equation}\label{boundary:normal}
 \nabla_N\psi=(\A-H/2)\psi-\cl_N D_h\psi .
\end{equation}
Upon integrating \eqref{eq:schlic}, the terms
$\ip{\cl_N D_h\psi}{\psi}$ and $\ip{\nabla_N\psi}{\psi}$ thus combine to give
\begin{equation}\label{reilly}
 \int_M\left(|\nabla \psi|^2+\tfrac14R_h|\psi|^2-|D_h\psi|^2\right)
       =\int_\Sigma\ip{(\A-H/2)\psi}{\psi}.
\end{equation}

We orient the model ball so that the given boundary identification
preserves the induced orientations. We match the outward normals
of $M$ and the unit ball.
Since $\Sph^k$ has a unique spin structure, this identifies the
boundary bundles and their intrinsic connections. The restriction
is the intrinsic spinor bundle for odd $n$ and both copies with
opposite Clifford actions for even $n$. The Euclidean parallel
orthonormal frame $\Phi_0$ restricts to a frame $\Phi$ of Killing
spinors on $\Sigma$. Indeed $S=\Id$ on the ball, so
\begin{equation}\label{eq:killingPhi}
 \nabla^\Sigma_Z\Phi=-\tfrac12\cl_\Sigma(Z)\Phi,\qquad
                     \A\Phi=\tfrac k2\Phi .
\end{equation}

We shall use two boundary conditions for different parts of the comparison.
For the uniform radius, the graph condition of Section~\ref{sec:energy}
determines the positive part of the trace error from its negative part
and gives a pointwise cancellation. For the improved radius, the
Atiyah--Patodi--Singer condition prescribes the positive part directly.
The remaining modes then extend to the Euclidean exterior, whose
Dirichlet integral controls changes in the boundary weight.

\section{Conformal reduction to scalar-flat geometry}\label{sec:scalar}

The conformal reduction separates the positive scalar-curvature bound
from the spinor equations. The latter will be solved for a scalar-flat
metric, while the original curvature remains in the equation for the
conformal factor. Assume first $\partial M=\Sigma$. Both problems give a
filling $(M,G)$ of the unit sphere. For the conformal change we need only
$R_G\geq0$, so we can still choose $t$ independently of $G$.
Solve $-\tfrac{4k}{n-2}\Delta_G u+R_Gu=0$ with $u|_\Sigma=1$.
Poincar\'e's inequality gives coercivity and the maximum principle
gives $0<u\leq1$. By conformal covariance~\cite{LeeParker},
$h=V^2G$ is scalar flat for $V=u^{2/(n-2)}=\sqrt W$. Writing
$G=V^{-2}h$ gives
\begin{equation}\label{conf}
 2V\Delta V=R_G/k+n|dV|^2,\qquad
 H=H_G+k\bd V,\qquad V|_\Sigma=1 .
\end{equation}
Since $0<V\leq1$, we have $\bd V\geq0$ and $H\geq H_G$.
Under the pointwise hypotheses in \eqref{intro:data} we will also
use the equivalent conformal variable $\varphi=u^{-1}=V^{-m}$
with $m=(n-2)/2$. For $p=1+2/m$ and $\lambda_{\rm lin}=nma^2/2$,
\begin{equation}\label{hd:conformal}
 -\Delta\varphi=\tfrac{m}{2k}R_G\varphi^p\geq\lambda_{\rm lin}\varphi^p,
 \quad \varphi|_\Sigma=1,\qquad
 -\bd\varphi=\tfrac mk(H-H_G)\leq m(t-(k-H)/k).
\end{equation}
On the round cap put $\tan(\varrho/2)=|x|\tan(r/2)$, where
$\varrho$ is distance from the center. Then $d\varrho^2+\sin^2\varrho\,\sigma
=a^2d^{-2}g_{\rm Eucl}$ with $d=1+t(|x|^2-1)/2$. Thus $W=d^2$
and $\varphi_0=d^{-m}$. Since $2d-t|x|^2=2-t$,
\[
 -\Delta\varphi_0
    =mt d^{-m-2}\big(nd-(m+1)t|x|^2\big)
    =\lambda_{\rm lin}\varphi_0^p,\qquad
 \varphi_0|_\Sigma=1,\qquad -\bd\varphi_0=mt .
\]
Here $\bd W=2t$ and $H=k$, so the two terms on the right in
\begin{equation}\label{boundary:split}
 \int_\Sigma(kc-H_G)=M_0+k\left(\int_\Sigma\bd V-t\omega\right),
 \qquad M_0=\int_\Sigma(k-H),
\end{equation}
vanish separately. We next construct a matrix of harmonic spinors whose
energy and boundary trace error are controlled by the unweighted
deficit $M_0$. Its vanishing will determine the scalar-flat filling.

\section{An elliptic boundary condition for the Dirac equation}\label{sec:energy}\label{sec:dirac}
The objective is to control the spinor energy by the signed,
unweighted boundary deficit $M_0$. A varying mean curvature prevents
spectral orthogonality alone from cancelling the mixed boundary term.
We construct a graph boundary condition which gives pointwise
orthogonality and a nonpositive shifted Dirac form while retaining
elliptic solvability. We begin with the spectral boundary problem.
\begin{lemma}[The Atiyah--Patodi--Singer boundary condition]\label{lem:aps}
Let $(M^n,h)$ be a smooth compact connected spin manifold,
$n\geq3$, with entire boundary the unit round sphere $\Sigma$.
Assume $R_h\geq0$ and outward mean curvature $H\geq0$.
Let $\Pi_+$ be the positive spectral projection of the boundary
Dirac operator $\A$. For smooth spinor matrices $F$ on $M$ and
$\zeta=\Pi_+\zeta$ on $\Sigma$, the problem
\begin{equation}\label{prop:aps}
             D_h\psi=F,\qquad \Pi_+(\psi|_\Sigma)=\zeta
\end{equation}
has a unique smooth solution.
\end{lemma}
\begin{proof}
The boundary Lichnerowicz formula and
$|\A\psi|^2\leq k|\nabla^\Sigma\psi|^2$ give
$(1-1/k)\|\A\psi\|_\Sigma^2\geq k(k-1)\|\psi\|_\Sigma^2/4$.
Thus every eigenvalue satisfies $|\lambda|\geq k/2$.
In Green's pairing $(\cl_N\psi,\xi)_{L^2(\Sigma)}$, $\cl_N$
interchanges the two spectral subspaces, so the adjoint condition
to $\Pi_+\psi=0$ is $\Pi_+\xi=0$.

The self-adjoint elliptic problem is Fredholm~\cite{BB}. For a
kernel element, \eqref{reilly} bounds the nonnegative interior
energy by $-\tfrac12\int_\Sigma(k+H)|\psi|^2$. Hence $\psi$
is parallel with zero trace. The homogeneous boundary problem
is therefore invertible. Subtract any smooth extension of
$\zeta$ and use elliptic regularity to obtain \eqref{prop:aps}.
\end{proof}

\subsection{Pointwise orthogonality and spectral graph boundary data}

The scalar condition $\ip{U}{\Phi}=1$ on $\Sigma$ does not determine
a harmonic spinor. Indeed, for any real harmonic function $u$ on the
Euclidean ball,
\[
 U=\Phi_0+\cl_{\rm E}(\nabla u)\Phi_0,\qquad
 D_{\rm E}U=-(\Delta u)\Phi_0=0,\qquad \ip{U}{\Phi}=1
 \quad\text{on }\Sigma ,
\]
by skew-adjointness. To obtain uniqueness we prescribe the positive
spectral part of the error in terms of its negative part. We choose
the relation so as to retain the pointwise identity and control the
sign of the boundary integral.

We do this at once for the parallel frame and its products by the
coordinate functions. Put $\xi=\cl_N\Phi$. For tuples we sum the
real inner products over their components. The operator $B$ below
allows us to give the Clifford contraction a different weight.

\begin{lemma}[The elliptic boundary condition]\label{trace}
Let $(M^n,h)$ be a smooth compact connected scalar-flat spin
manifold, $n=k+1\geq3$, with unit round boundary $\Sigma$ and
outward mean curvature $H\geq k/2$. Let $\Phi$ be the trace of a
Euclidean parallel orthonormal spinor frame. Take $F_0=\Phi$ or
$F_0=BX_0$, where $x_i$ are the Euclidean coordinates on the unit sphere,
$X_0=(x_i\Phi)_i$ and
\[
 \C U=\sum_i U_i C_i,\qquad B=(\Id-\zeta_0\C^*\C)^{1/2},
 \qquad 0<\zeta_0<1/n .
\]
Here $C_i$ represents Euclidean Clifford multiplication by
$\partial_i$ in that frame. Write $\Pi_\pm$ for the positive and
negative spectral projections of the boundary Dirac operator $\A$.
For each choice of $F_0$ there is a real linear pseudodifferential
operator $K$ of order zero from the negative to the positive
spectral subspace such that, with $\B=\Pi_+-K\Pi_-$, the problem
\begin{equation}\label{trace:graph}
 D_h U=f\quad\text{in }M,\qquad
 \B(U|_\Sigma)=\B F_0\quad\text{on }\Sigma
\end{equation}
is elliptic and has a unique smooth solution for each smooth $f$.
Every $\eta$ satisfying the homogeneous condition
$\B\eta=0$, or equivalently $\eta_+=K\eta_-$ with
$\eta_\pm=\Pi_\pm\eta$, satisfies
\begin{equation}\label{orth}
 \ip{F_0}{\eta}=0\quad\text{pointwise},\qquad
 \int_\Sigma\ip{\A\eta}{\eta}\le
                  -\frac{k-2}{2}\int_\Sigma|\eta|^2 .
\end{equation}
In particular this holds for $\eta=U|_\Sigma-F_0$.
\end{lemma}

\begin{proof}
First observe that $(\C^*\psi)_i=-\psi C_i$ and $\C\C^*=n\Id$.
Thus $r_0\Id\leq B\leq\Id$ with $r_0=\sqrt{1-n\zeta_0}$.
Right multiplication by constant matrices commutes with $D_h$ and
$\A$, and so does $B$. Also $\C X_0=\xi=\cl_N\Phi$, whence
$|BX_0|^2=1-\zeta_0=:j$. In particular neither choice of $F_0$
vanishes anywhere.

Set $a_0=(k-2)/2$ and $\mathscr A=\A+a_0$. Since $|\A|\ge k/2$
on the unit sphere, the shift preserves the two spectral subspaces.
The second assertion in \eqref{orth} amounts to
$\||\mathscr A|^{1/2}\eta_+\|_\Sigma\le
\||\mathscr A|^{1/2}\eta_-\|_\Sigma$. The first requires us to
cancel the component of $\eta_-$ along $F_0$ by adding $\eta_+$.

Let $Tu=uF_0$ for a real function $u$, so $T^*\eta=\ip{F_0}{\eta}$.
The key inequality is
\begin{equation}\label{trace:sign}
 G_+\ge G_-\ge0,\qquad G_\pm=T^*\Pi_\pm|\mathscr A|^{-1}T .
\end{equation}
Indeed $G_+-G_-=T^*\mathscr A^{-1}T$. For $F_0=\Phi$ use
\eqref{eq:killingPhi} to compute
\begin{align*}
 \A(u\Phi)&=\tfrac k2u\Phi+\cl_\Sigma(du)\Phi,\\
 \A(\cl_\Sigma(du)\Phi)&=-(\Delta_\Sigma u)\Phi-a_0\cl_\Sigma(du)\Phi.
\end{align*}
Here the Hessian is symmetric and
$\sum_\alpha\cl_\Sigma(e_\alpha)\cl_\Sigma(du)\cl_\Sigma(e_\alpha)
=(k-2)\cl_\Sigma(du)$. Thus for a normalized spherical harmonic
with $-\Delta_\Sigma u=\nu u$, $\nu>0$, the matrix of $\A$ on
$u\Phi,\nu^{-1/2}\cl_\Sigma(du)\Phi$ is
\[
             \begin{pmatrix} k/2&\sqrt\nu\\ \sqrt\nu&-a_0\end{pmatrix}.
\]
The upper left entries of $(\A+a_0)^{-1}$ and $(\A-a_0)^{-1}$ are
$0$ and $2a_0/(\nu+2a_0)$, respectively. For constants both are
positive. Orthogonal harmonics give orthogonal spaces by integration
by parts and skew-adjointness. Thus both inverses have nonnegative
pairing with $u\Phi$ for every real $u$. For $F_0=BX_0$ use
$B^2=\Id-\zeta_0\C^*\C$ and $\A\cl_N=-\cl_N\A$ to obtain, in the
real $L^2(\Sigma)$ pairing,
\[
 (Tu,\mathscr A^{-1}Tu)=
 \sum_i(x_i u\Phi,\mathscr A^{-1}x_i u\Phi)
     +\zeta_0(u\Phi,(\A-a_0)^{-1}u\Phi)\ge0 .
\]

To invert $G_+$, complexify the underlying real system. At a nonzero
tangential covector $\zeta$ the principal symbols of $\Pi_\pm$ are
$p_\pm=(\Id\pm i\cl_\Sigma(\zeta)/|\zeta|)/2$. Since
$\ip{F_0}{\cl_\Sigma(\zeta)F_0}=0$, the symbol of $G_+$ is
$|F_0|^2/(2|\zeta|)$. Thus $G_+$ is elliptic of order $-1$.
If $G_+u=0$, then \eqref{trace:sign} gives
$0=((G_++G_-)u,u)=\||\mathscr A|^{-1/2}Tu\|_\Sigma^2$,
so $u=0$. Elliptic regularity makes a distribution in the cokernel
smooth. By self-adjointness it too must vanish. Thus
$G_+\colon H^s(\Sigma)\to H^{s+1}(\Sigma)$ is an isomorphism,
and its inverse has order one.

For $\eta_-$ put $v=G_+^{-1}T^*\eta_-$ and take
\[
             \eta_+=K\eta_-=-\Pi_+|\mathscr A|^{-1}Tv .
\]
Then $T^*\eta_+=-G_+v=-T^*\eta_-$. Moreover
\[
 \||\mathscr A|^{1/2}\eta_+\|_\Sigma^2
   =(G_+v,v)=(Tv,\eta_-)
   \le (G_-v,v)^{1/2}\||\mathscr A|^{1/2}\eta_-\|_\Sigma .
\]
By \eqref{trace:sign} the first factor on the right is at most
$\||\mathscr A|^{1/2}\eta_+\|_\Sigma$. Cancelling this norm
when it is nonzero proves \eqref{orth}. Moreover if $\eta_++w$
is another positive trace with the same component along $F_0$,
then $T^*w=0$ and
$(|\mathscr A|\eta_+,w)=-(v,T^*w)=0$. Thus our choice minimizes
the positive contribution to the shifted quadratic form.

Both $K$ and its adjoint have order zero, since the orders of
$|\mathscr A|^{-1}$ and $G_+^{-1}$ cancel. In the inward normal
coordinate $x$, the frozen principal equation at frequency $\zeta$
is $\partial_x U+i\cl_\Sigma(\zeta)U=0$ by \eqref{boundary:normal}.
Its decaying solutions have initial values in the range of $p_+$.
On this space the symbol of $\Pi_+-sK\Pi_-$ is the identity for all
$0\le s\le1$. The graphs are therefore elliptic throughout the
deformation to the Atiyah--Patodi--Singer condition. In the graph
description of~\cite[Theorem~7.11]{BB} we have $W_-=W_+=0$ and
the graph map is $sK$. Both $sK$ and its adjoint preserve every
Sobolev order. The index is constant along this deformation
by~\cite[Theorem~8.14]{BB}. This index
is zero since $\cl_N$ interchanges the spectral subspaces and hence
the problem at $s=0$ is self-adjoint.

For $\B(U|_\Sigma)=0$, \eqref{reilly} and \eqref{orth} give
\[
 \|\nabla U\|_2^2+\frac{3k-4}{4}\|U\|_\Sigma^2\le\|D_hU\|_2^2 .
\]
Hence the kernel vanishes and the index gives surjectivity.
Subtract a smooth extension of $F_0$ in \eqref{trace:graph} and
apply boundary regularity~\cite[Theorem~7.17]{BB}.
\end{proof}

The graph operator is constructed entirely from the boundary Dirac
operator and the model trace $F_0$. Elliptic regularity is applied on
each fixed filling; the energy inequality obtained from \eqref{orth}
has the uniform coefficient $(3k-4)/4$. It is this inequality, together
with pointwise orthogonality, which enters the comparison below.

In dimension three we choose $\Phi_0$ from a Euclidean spin frame
and work in the real quaternionic subbundle spanned in spin frames
by $\Id,C_1,C_2,C_3$. Changes of spin frame, Clifford multiplication
and right multiplication by the $C_i$ preserve this subbundle.
The construction and proof of Lemma~\ref{trace} apply there as well.

\subsection{The unweighted boundary deficit and rigidity}

For the uniform comparison suppose $R_G\geq0$, $H_G\geq k/2$.
Solve \eqref{trace:graph} for $\Psi$ with $F_0=\Phi$, $f=0$. Put
\[
 \eta=\Psi|_\Sigma-\Phi,\qquad e=\|\nabla\Psi\|_2,\qquad
 a_\Sigma=\|\eta\|_\Sigma,\qquad \Lambda_0=(3k-4)/4 .
\]
Since $\A\Phi=k\Phi/2$ and $\ip{\Phi}{\eta}=0$ pointwise,
the expansion in \eqref{reilly} gives
$e^2=\frac{M_0}2+\int_\Sigma\ip{(\A-H/2)\eta}{\eta}$.
By \eqref{orth} and $H\geq k/2$ we have proved
\begin{equation}\label{init}
                    e^2+\Lambda_0 a_\Sigma^2\leq M_0/2 .
\end{equation}
Hence $M_0\geq0$, with $M_0=0$ only if $\Psi$ is parallel with
trace $\Phi$. We show that this determines the filling.

\begin{lemma}[Rigidity from a parallel frame]\label{zero}
Let $(M^n,h)$ be a smooth compact connected spin manifold, $n\geq3$,
with its boundary identified isometrically with the unit sphere.
Suppose $M$ carries a parallel spinor frame whose trace agrees with
the restriction $\Phi$ of the Euclidean parallel frame. Then the
identification extends to an isometry onto the Euclidean unit ball.

If in addition $g=\sin^2r\,\varphi^{4/(n-2)}h$ for $0<r<\pi/2$
and $\varphi>0$ equal to one on the boundary, $R[g]\geq n(n-1)$
and $H_g\geq(n-1)\cot r$, the same map in stereographic coordinates
is an isometry of $(M,g)$ onto the round cap $D_r$.
\end{lemma}
\begin{proof}
Denote the parallel frame by $\Psi$. Its columns are orthonormal.
Since $\nabla\Psi=0$, \eqref{eq:schlic} gives $R_h=0$.
On the boundary, \eqref{boundary:normal} and
$\A\Phi=k\Phi/2$ give $H=k$.
For $w\in\R^n$ extend $\ell_w=w\cdot x$ harmonically to $u_w$
on $M$. Write $\cl_{\rm E}(w)\Phi_0=\Phi_0 C_w$ with $C_w$
constant and put $Z_w=\cl(\nabla u_w)\Psi-\Psi C_w$.
The Hessian is symmetric, so
$D_h Z_w=\sum_{i,j}(\nabla^2u_w)_{ij}\cl_i\cl_j\Psi
=-(\Delta_h u_w)\Psi=0$.
The tangential derivatives agree on $\Sigma$, so
$Z_w|_\Sigma=f\cl_N\Phi$ with $f=\bd u_w-\ell_w$.
Since $\A$ anticommutes with $\cl_N$ and
$\cl_\Sigma(\nabla^\Sigma f)$ is skew-adjoint,
$\ip{\A Z_w}{Z_w}=-\ip{\A(f\Phi)}{f\Phi}=-kf^2/2$ there.
By \eqref{reilly},
$\int_M|\nabla Z_w|^2=-\tfrac12\int_\Sigma(k+H)f^2$.
Thus $f=0$ and $Z_w$ is parallel with zero trace. Taking norms
and differentiating in $\cl(\nabla u_w)\Psi=\Psi C_w$ give
$|\nabla u_w|=|w|$ and $\nabla^2u_w=0$, respectively.

Write $u_w=w\cdot y$ by linearity. The norm identity makes
$y$ a local isometry. The maximum principle for $w\cdot y$,
$|w|=1$, sends $M^\circ$ into $B_1$. Since $y|_\Sigma=x$,
the interior map is proper, hence a covering of $B_1$ and
therefore an isometry. It extends up to $\Sigma$ with $\bd y=x$.

For the last assertion we must show that $\varphi$ equals
$\varphi_0=(1+t(|x|^2-1)/2)^{-m}$, with $m=(n-2)/2$. To cancel
the linear part of $\varphi^p-\varphi_0^p$, observe that
$b^m\varphi_0(bx)$ solves the model equation for $b$ near one
since $mp=m+2$. Differentiating at one and normalizing gives
\[
 F=\frac{m\varphi_0+x\cdot\nabla\varphi_0}{mc}
   =\frac{d-t|x|^2}{c}\,d^{-m-1},\qquad
             -\Delta F=p\lambda_{\rm lin}\varphi_0^{p-1}F .
\]
We have $F|_\Sigma=1$ and $d-t|x|^2\geq c>0$. Apply Green's
formula to $F$ and $\varphi-\varphi_0$, which has zero trace.
Using \eqref{hd:conformal} gives
\[
 \lambda_{\rm lin}\int_M F\big(\varphi^p-\varphi_0^p-
     p\varphi_0^{p-1}(\varphi-\varphi_0)\big)
 \leq-\int_\Sigma\bd(\varphi-\varphi_0)\leq0,
\]
since $H=k$ implies $-\bd\varphi\leq mt=-\bd\varphi_0$.
Strict convexity and $F>0$ force $\varphi=\varphi_0$, giving
$g=a^2d^{-2}g_{\rm Eucl}$ as in Section~\ref{sec:scalar}.
\end{proof}

\section{Spinorial position and comparison of squared radii}\label{sec:tuple}
On the Euclidean ball $D_{\rm E}(x_i\Phi_0)=\Phi_0 C_i$. Although the
$x_i$ need not extend as coordinates on $M$, we can solve these
equations for the products. Their Clifford contraction supplies a
position one-form with an exact divergence identity. Why do we need two functions to play the role of $|x|^2$?
The squared norm of the Clifford contraction gives the divergence
identity we need, but its boundary value need not be one. The
second function will equal one on $\Sigma$. We shall estimate the
errors in their differentials together.

Throughout this section $(M^n,h)$ is a compact connected scalar-flat
spin filling of the unit round sphere $\Sigma$, $n\geq3$,
$k=n-1$ and $H=H_h\geq k/2$. Let $\Psi$ solve
\eqref{trace:graph} with $f=0$ and $F_0=\Phi$. Recall that
$\eta=\Psi|_\Sigma-\Phi$, $a_\Sigma=\|\eta\|_\Sigma$ and
$e=\|\nabla\Psi\|_2$. In dimension three we use the quaternionic
frame described after Lemma~\ref{trace}.

In the definition of $B$ choose $\zeta_0=1/8$ for $n=3$ and
$\zeta_0=1/(3n)$ for $n\geq4$. Apply Lemma~\ref{trace} with
$F_0=BX_0$, where $X_0=(x_i\Phi)_i$, to solve
\begin{equation}\label{tuple:problem}
 D_h(BY)=B(\Psi C_i)_i,\qquad
 \B(BY|_\Sigma)=\B(BX_0).
\end{equation}
Here $\B$ is the operator obtained for the tuple. The individual
equations are $D_hY_i=\Psi C_i$ since $B$ is invertible. Put
$\delta=Y|_\Sigma-X_0$ and $b_\Sigma=\|B\delta\|_\Sigma$.
By the first assertion of \eqref{orth},
\[
 0=\ip{BX_0}{B\delta}=\ip{X_0}{\delta}
       -\zeta_0\ip{\xi}{\C\delta},\qquad |BY|^2=j+|B\delta|^2
 \quad\text{on }\Sigma .
\]
Put $\ell=|\Psi|$, $\rho=\ell^2$, $V_0=\int_M\rho$ and $\chi=\C Y$.
Since $C_i^2=-\Id$, $D_h\chi=\sum_i\Psi C_i^2=-n\Psi$. Hence
$\divg\langle\cl\Psi,\chi\rangle
=\ip{D_h\Psi}{\chi}-\ip{\Psi}{D_h\chi}=n\rho$.
On $\Sigma$, $\chi=\xi+\C\delta$ and
$\ip{\cl_N\eta}{\xi}=\ip{\eta}{\Phi}=0$, so integration gives
\begin{equation}\label{v0}
 nV_0=\omega+\int_\Sigma\langle\xi,\C\delta\rangle+
                 \int_\Sigma\langle\cl_N\eta,\C\delta\rangle .
\end{equation}
Denote the last term by $I_0$.

\begin{lemma}[The energy of the coordinate spinors]\label{tuple:energy}
On a scalar-flat spin filling of the unit sphere with $H\ge k/2$,
let $\Psi$ solve \eqref{trace:graph} with $f=0$, $F_0=\Phi$ and
let $Y$ solve \eqref{tuple:problem} with $X_0=(x_i\Phi)_i$.
For $V_0=\int_M|\Psi|^2$, $M_0=\int_\Sigma(k-H)$ and
$b_\Sigma=\|B(Y|_\Sigma-X_0)\|_\Sigma$ we have
\begin{equation}\label{aff}
 \int_M|\nabla(BY)|^2+nj V_0-2j\omega
 \le  k\zeta_0(nV_0-\omega)+\frac j2 M_0
                   +2r_0^2 I_0-\Lambda_0 b_\Sigma^2 .
\end{equation}
Here $\omega=|\Sigma|$, $j=1-\zeta_0$, $r_0^2=1-n\zeta_0$,
$\Lambda_0=(3k-4)/4$, and $I_0=\int_\Sigma\ip{\cl_N\eta}{\C\delta}$
pairs $\eta=\Psi|_\Sigma-\Phi$ with the contraction of $\delta=Y|_\Sigma-X_0$.
\end{lemma}
\begin{proof}
Since $(\Psi C_i)_i=-\C^*\Psi$ and $B\C^*=r_0\C^*$,
$|D_h(BY)|^2=nr_0^2\rho$. On the boundary we have
\[
 (\A-k/2)(x_i\Phi)=\cl_\Sigma(dx_i)\Phi=x_i\Phi+\xi C_i,
 \qquad (\A-k/2)\xi=-k\xi.
\]
It follows that
$B^2(\A-k/2)X_0=X_0-(1-k\zeta_0)\C^*\xi$.
Pairing this expression first with $X_0$ and then with $\delta$
gives $k\zeta_0$ and $-r_0^2\ip{\xi}{\C\delta}$, respectively.
The part involving $k-H$ has no mixed term. Consequently
\eqref{reilly} and \eqref{orth} give
\[
 \int_M|\nabla(BY)|^2\le nr_0^2 V_0+k\zeta_0\omega
 -2r_0^2\int_\Sigma\ip{\xi}{\C\delta}
       +\tfrac j2 M_0-\Lambda_0 b_\Sigma^2 .
\]
Substitute \eqref{v0} and use $j-r_0^2=k\zeta_0$.
\end{proof}

On the ball, $\int|\nabla(BY)|^2=j\omega$ and $nV_0=\omega$.
We would like to estimate both departures from these equalities.
This is why we used $BY$. Had we taken $B=\Id$, the coefficient
$k\zeta_0$ of $nV_0-\omega$ on the right would be zero.

\subsection{Truncation and the differential defect}

We have an integral bound for the trace of $Y$ but no bound for its
maximum. We therefore shorten $Y$ where $|BY|$ exceeds its model
boundary length. Put $\alpha=k\zeta_0$, $d_0=1-\zeta_0/r_0^2$,
and let $\lambda_*=1/4$ for $n=3$ and $\lambda_*=2/5$ otherwise.
Set
\begin{equation}\label{tuple:cut}
 G_0=|BY|/\sqrt j,\quad
 h_0=(1+\lambda_*(G_0^2-1)_+)^{-1/2},\quad P=h_0Y,\quad s=\min(G_0^2,1).
\end{equation}
Then $s=1$ on the boundary and $|P|\le\mu:=\sqrt j/(r_0\sqrt{\lambda_*})$.
Any larger upper bound for $|P|$ will also do. To compare $\nabla P$
with the derivative of the model tuple, define
\begin{equation}\label{tuple:Z}
 \theta_{i d}=\langle\cl_i\Psi,\Psi C_d\rangle,\quad
 O=\theta/\rho,\quad \ell_*=\min(\ell,1),\quad Z_{i d}=\ell_* O_{i d}\Psi .
\end{equation}
Here $i$ is a frame index and $d$ a tuple index. Set $O=0$ at zeros.
The two orthogonal systems $\cl_i\Psi,\Psi C_d$ show
$\|O\|_{\rm op}\le1$. In dimension three they are bases of the
orthogonal complement of $\Psi$ in the real quaternionic subbundle
when $\ell>0$, so $O$ is orthogonal.

On the model ball $O_{id}$ is the change of orthonormal frame from
the Cartesian frame to $e_i$, so $Z_{id}=\nabla_i(x_d\Phi_0)$.
In the integral of the mixed term we want to differentiate $Z$
without introducing any extra derivatives of $\Psi$ from the
contraction $\C Z$. Since $\divg(\cl\Psi)=D_h\Psi=0$, we use
$Z'=B^{-1}(Z-\zeta_0\C^*\cl\Psi)$.
Then $\langle Z',\nabla(BP)\rangle=\langle Z,\nabla P\rangle
 -\zeta_0\langle\cl\Psi,\nabla(\C P)\rangle$, and the second term
contributes only at the boundary. On the ball $\C Z=\cl\Psi$ and
$Z'=BZ$. Since $|\C Z|^2=|Z|^2$ and
$\langle\C Z,\cl\Psi\rangle=\ell_*\rho|O|^2$, we have
\begin{equation}\label{proj}
 jn\rho-|Z'|^2=n\rho-|Z|^2-\frac{\zeta_0}{r_0^2}|\C Z-\cl\Psi|^2
 \ge d_0(n\rho-|Z|^2)\ge0 .
\end{equation}
Indeed the equality follows by expanding $|Z'|^2$ with
$B^{-2}=\Id+\zeta_0\C^*\C/r_0^2$. For the inequality observe that
$\langle\C Z,\cl\Psi\rangle\geq|Z|^2$ since $\ell_*\leq1$, so
$|\C Z-\cl\Psi|^2\leq n\rho-|Z|^2$. Write
\begin{equation}\label{cost}
 p^2=\int_M(jn\rho-|Z'|^2),\qquad
 L=u^2+p^2=\int_M\underbrace{\big\{|\nabla(BY)|^2+nj\rho
                    -2\langle Z',\nabla(BP)\rangle\big\}}_{\mathcal L}.
\end{equation}
If $G_0<1$ the integrand of $u^2$ is simply
$|\nabla(BY)-Z'|^2$. For the general case let $D_0$ be the differential of the
radial map $BY\mapsto BP$. Its eigenvalues on $G_0>1$ are $h_0$
tangentially and $h_0 v_0$ radially, where $v_0=(1-\lambda_*)h_0^2$.
It is the identity on $G_0<1$. With $A_0=\nabla(BY)$, the density of
$u^2$ has the two expressions
\[
 |D_0 A_0-Z'|^2+\langle(1-D_0^2)A_0,A_0\rangle
       =|A_0-D_0 Z'|^2+\langle(1-D_0^2)Z',Z'\rangle .
\]
On $G_0>1$, completing the square against $Z'$ also gives
\begin{equation}\label{spare}
 \mathcal L\ge j n\rho(1-h_0^2)+(1-v_0^2)|d|BY||^2 .
\end{equation}
Indeed $h_0^2|Z'|^2-2\langle Z',D_0A_0\rangle\ge-|D_0A_0|^2/h_0^2$.
All truncations in the argument are Lipschitz. Equations with derivatives
are understood almost everywhere, using the common tangential derivative
on level sets of positive measure.

We record three consequences for later use. From
$B^{-2}=\Id+\zeta_0\C^*\C/r_0^2$ we obtain
\[
 B^{-1}Z'-Z=\frac{\zeta_0}{r_0^2}\C^*(\C Z-\cl\Psi),\qquad
 \C B^{-1}Z'-\cl\Psi=\frac1{r_0^2}(\C Z-\cl\Psi).
\]
Apply $B^{-1}$ and $\C B^{-1}$ to $\nabla(BP)-Z'$ and use
$\|\C Z-\cl\Psi\|_2\le p/\sqrt{d_0}$ from \eqref{proj}. This gives
\begin{align}
 \|\nabla P-Z\|_2 &\le u/r_0+\zeta_0\sqrt n\,p/(r_0^2\sqrt{d_0})=:U_0,\notag\\
 \|\nabla(\C P)-\cl\Psi\|_2&\le\sqrt n\,u/r_0+p/(r_0^2\sqrt{d_0}),\label{du}\\
 \left\|\tfrac12 ds-\langle Z',BP\rangle/j\right\|_2
 &\le u/\sqrt{j\lambda_*} .\notag
\end{align}
For the last bound, on $G_0\le1$ we have $|BP|\le\sqrt j$ and
$ds/2=\langle\nabla(BP),BP\rangle/j$. On $G_0>1$ we have $ds=0$.
The second expression for the density of $u^2$ controls the squared
radial component of $Z'$ multiplied by
$1-(h_0v_0)^2\ge1-v_0=\lambda_*|BP|^2/j$, as required.

\subsection{Boundary cancellation and weighted volume}
In the mixed term of \eqref{cost} we use pointwise orthogonality
again to cancel the boundary terms linear in either error.

\begin{proposition}[The weighted volume]\label{tuple:volume}
For the harmonic spinor $\Psi$ and coordinate spinors $Y$ of
Lemma~\ref{tuple:energy}, put $V_0=\int_M|\Psi|^2$, $M_0=\int_\Sigma(k-H)$,
$\omega=|\Sigma|$, $a_\Sigma=\|\Psi|_\Sigma-\Phi\|_\Sigma$,
$b_\Sigma=\|B(Y|_\Sigma-X_0)\|_\Sigma$ and $\alpha=k\zeta_0$.
With $P,Z,L$ defined by \eqref{tuple:cut}, \eqref{tuple:Z}
and \eqref{cost}, we have
\begin{equation}\label{master}
 \alpha(\omega-nV_0)+L+(\Lambda_0-\lambda_*)b_\Sigma^2
 \le j M_0/2+4a_\Sigma^2+2K_b a_\Sigma b_\Sigma+2\int_M\langle\divg Z,P\rangle .
\end{equation}
Here $j=1-\zeta_0$, $\Lambda_0=(3k-4)/4$, $r_0^2=1-n\zeta_0$,
$\lambda_*=1/4$ for $n=3$ and $2/5$ otherwise, and $K_b>0$ satisfies
\[
 K_b^2=\begin{cases}
 6-4\zeta_0,&n=3,\\
 (n-2)r_0^2+5-\zeta_0+(1-\zeta_0/r_0^2)^{-1},&n\ge4.
 \end{cases}
\]
\end{proposition}
\begin{proof}
Integrate the last term of \eqref{cost} by parts, using
$\divg(\cl\Psi)=0$. On the boundary set $D_1=Z_N-X_0$. Since
$\ell^2=1+|\eta|^2$ there, $\ell_*=1$. Skew-adjointness and the Clifford
relations give
\[
 0\le-\langle D_1,X_0\rangle
 =\frac{|\cl_N\eta-\eta\sum x_i C_i|^2}{2\rho}
 \le 2|\eta|^2/\rho .
\]
Using $\langle X_0,\delta\rangle=\zeta_0\langle\xi,\C\delta\rangle$,
the boundary contribution including $2r_0^2 I_0$ in \eqref{aff} is
the integral of
\[
 2j(1-h_0)-2h_0\langle D_1,X_0\rangle+
 2\langle(r_0^2+\zeta_0 h_0)\C^*\cl_N\eta-h_0D_1,\delta\rangle .
\]
Since $h_0^{-2}=1+\lambda_*|B\delta|^2/j$ on $\Sigma$,
$2j(1-h_0)\leq\lambda_*|B\delta|^2$. The estimate for
$-\langle D_1,X_0\rangle$ bounds the second term by $4|\eta|^2$.
To check the last one let $z_0=\cl_N\Psi-\C Z_N$, the component perpendicular to
the span of $\Psi C_i$. Thus $\C D_1=\cl_N\eta-z_0$ and
$|Z_N|^2=|\C Z_N|^2=\rho-|z_0|^2$. It follows that
\[
 |D_1|^2=|Z_N|^2-1-2\langle D_1,X_0\rangle
       \le5|\eta|^2-|z_0|^2.
\]
Using $B^{-2}=\Id+\zeta_0\C^*\C/r_0^2$, the squared norm of the coefficient
inside the pairing after applying $B^{-1}$ is bounded by
\[
 \{(n-2h_0)r_0^2+(5-\zeta_0)h_0^2\}|\eta|^2
 +2h_0\langle\cl_N\eta,z_0\rangle-d_0 h_0^2|z_0|^2.
\]
The first coefficient is convex, with its larger endpoint at one.
Use $z_0=0$ in dimension three and complete the square otherwise.
In the latter case the last two terms together are at most
$|\eta|^2/d_0$. Pairing with $B\delta$ and integrating now gives
$2K_b a_\Sigma b_\Sigma$ for the last term. This proves \eqref{master}.
\end{proof}

Why is it important to subtract the model differential? Estimating
the term linear in $\nabla\Psi$ by $e\|P\|_2$ would give only a
first order error. On the ball each $P_i$ is a real multiple of
$\Psi$. We first estimate the part perpendicular to $\Psi$.

\begin{lemma}[The component perpendicular to the harmonic spinor]\label{perp}
For the spinors and constants of Proposition~\ref{tuple:volume} put
$d_0=1-\zeta_0/r_0^2$ and take $u,p$ from \eqref{cost}. Write
$P_i=y_i\Psi/\ell+N_i$, $N_i\perp\Psi$, where $\ell=|\Psi|>0$.
Set $N_i=P_i$, $y_i=0$ at zeros and $N^\perp=(N_i)_i$.
Let $\mu$ bound $|P|$, $e=\|\nabla\Psi\|_2$ and let $U_0$ be the
bound for $\|\nabla P-Z\|_2$ in \eqref{du}. Put
$\iota=1/\sqrt n$, $g_1=1/r_0$, $h_1=1/\sqrt{d_0}$ and define
\[
 R_1=\mu(a_\Sigma+g_1 b_\Sigma)^2+\frac{\mu^2}{2}a_\Sigma(a_\Sigma+g_1 b_\Sigma),\qquad
 x=2\iota\mu^2 e+\max(2\iota,1)\mu U_0 .
\]
With $\tau=1/2$ for $n=3$ and $\tau=1$ otherwise, set
\[
 P_*=\frac{x}{2}+\sqrt{\frac{x^2}4+R_1+\tau\mu^2 h_1^2p^2}
                             +\mu h_1p .
\]
Then $\sqrt n\|\ell|N^\perp|\|_2\le P_*$.
\end{lemma}

\begin{proof}
Put $A_i=\sum_d O_{i d}\langle\Psi,P_d\rangle$ and
$b_0=\ell_*|N^\perp|$. We integrate $\divg(b_0^2 A)$.
The choice of $A$ will produce a multiple of $b_0^2$ on differentiating
$P$, whereas the factor $\ell_*$ keeps derivatives of $\Psi/\ell$
under control.
Indeed, each column of $\theta$ has zero divergence since
$\sum_i\nabla_i\theta_{id}=\ip{D_h\Psi}{\Psi C_d} -\ip{\Psi}{(D_h\Psi)C_d}=0$. Consequently, with $I=\sqrt n\|\ell b_0\|_2$,
the term obtained by replacing $\nabla P$ by $Z$ is
$\int \ell_*\rho|O|^2 b_0^2$. Its difference from $I^2$ is at most
$\tau\mu^2p^2/d_0$ by \eqref{proj}. For $n=3$ use
$\ell_*^2(1-\ell_*)\le(1-\ell_*^2)/2$ and $|O|^2=n$ wherever $\ell>0$.

We compute the two derivative errors first where $\ell|N^\perp|>0$. Put
$E=\Psi/\ell$, $\ell_i=e_i(\ell)$ and
$\nabla_i\Psi=\ell_i E+V_i$ with $V_i\perp E$.
Here $\ell_*'$ denotes the derivative of $\min(\ell,1)$ with
respect to $\ell$ away from $1$.
After division by $\ell b_0$ the coefficient of $\nabla_i P_d-Z_{id}$
in $\divg(b_0^2 A)$ is
$\ell_*\left(|N^\perp| O_{id} E+2(Oy)_i N_d/|N^\perp|\right)$.
Its full norm is at most $\max(\sqrt n,2)\mu$.
To compute the remaining terms, write
$A_i=\sum_d\theta_{id}\langle E,P_d\rangle/\ell
=\ell(Oy)_i$. Since $\nabla_i E=V_i/\ell$ and each column of
$\theta$ has zero divergence, the terms in $\divg A$ and
$e_i(|N^\perp|^2)$ coming from $\nabla\Psi$ are, respectively,
\[
 \sum_i\left(-\ell_i(Oy)_i+\sum_d O_{id}\langle V_i,N_d\rangle\right),
 \qquad -\frac{2}{\ell}\sum_d y_d\langle V_i,N_d\rangle .
\]
Since $b_0^2=\ell_*^2|N^\perp|^2$, the coefficients of $\ell_i$ and
$V_i$ in $\divg(b_0^2 A)/(\ell b_0)$ are respectively
\[
 \frac{2\ell\ell_*'-\ell_*}{\ell}|N^\perp|(Oy)_i,\qquad
 \frac{\ell_*}{\ell}\left(|N^\perp|\sum_d O_{id}N_d
       -\frac{2(Oy)_i}{|N^\perp|}\sum_d y_d N_d\right).
\]
For $\ell>0$ away from $1$ we have
$|2\ell\ell_*'-\ell_*|/\ell=\ell_*/\ell\leq1$.
Since $O$ is a contraction, the combined squared norm is at most $|N^\perp|^2|y|^2+|N^\perp|^4+4|y|^4\le4\mu^4$.
Indeed, after removing $O$ by contraction, the cross term in the
square of the expression in parentheses is
$-4|\sum y_dN_d|^2$. On $\{\ell=1\}$ we have $d\ell=0$ almost
everywhere, so the choice of $\ell_*'$ there is immaterial.
The estimates extend across zeros by the
Lipschitz formula for $A$ and $b_0=|(\Psi/\max(1,\ell))\wedge P|$,
where the exterior product is taken componentwise over the reals.

On $\Sigma$ we have $|N^\perp|\le|\eta|+|\delta|$ by projecting $X_0$
onto $\Psi^\perp$, and $|A|\le(1+|\eta|)\sqrt{\mu^2-|N^\perp|^2}$.
In the term containing $|\eta|$ use
$|N^\perp|\sqrt{\mu^2-|N^\perp|^2}\le\mu^2/2$. Since
$\|N^\perp\|_\Sigma\le a_\Sigma+g_1b_\Sigma$, we obtain
$\int_\Sigma b_0^2 A_N\le R_1$. Integration now gives
$I^2\le xI+R_1+\tau\mu^2h_1^2p^2$. Finally
$\sqrt n\|(1-\ell_*)\ell|N^\perp|\|_2\le\mu h_1p$ by \eqref{proj}.
Adding this to the positive root of the quadratic for $I$ gives $P_*$.
\end{proof}

\subsection{The radial functions and their defects}

The function $s=\min(|BY|^2/j,1)$ has boundary value one.
Where $s<1$, the second choice $S=|\C P|^2$ agrees with
$\widehat s=|\chi|^2$ from Step~3, so we know its Laplacian.
Both equal $|x|^2$ on the ball. To compare their differentials put
\begin{equation}\label{tuple:distances}
\begin{gathered}
 X=\langle\cl\Psi,\C P\rangle,\quad J=ds/2-X,\quad
 \widehat J=dS/2-X,\quad w=s-S,\\
 E_1=\divg X-n\rho,\qquad L_s=\rho s-|X|^2,\qquad L_S=\rho S-|X|^2 .
\end{gathered}
\end{equation}
On $\{G_0<1\}$ we have $P=Y$, $E_1=0$ and
\begin{equation}\label{divj}
 \divg\widehat J=|\nabla\chi-\cl\Psi|^2 .
\end{equation}
Indeed $D_h^2\chi=0$, $\Delta|\chi|^2/2=|\nabla\chi|^2$ and
$\langle\cl\Psi,\nabla\chi\rangle=-\ip{\Psi}{D_h\chi}=n\rho$.
Thus integration by parts replaces a first order error by a square.

\begin{lemma}[Comparison of the two squared distances]\label{tuple:errors}
Let $P$ be the truncated tuple in \eqref{tuple:cut}, $\ell=|\Psi|$,
$s=\min(|BY|^2/j,1)$ and $S=|\C P|^2$. Use the errors
\eqref{tuple:distances}, the energies $L=u^2+p^2$ in \eqref{cost}
and the bound $P_*$ of Lemma~\ref{perp}. With
$(v_*,\epsilon_n)=(\sqrt{2/3},0)$ for $n=3$ and $(1,1)$ otherwise,
$L_S\geq0$ and
\begin{align}
 \|J\|_2&\le J_*:=\frac u{\sqrt{j\lambda_*}}
       +\frac{v_*}{j}P_*+\frac{\mu\iota h_1}{j}p,\notag\\
 \|\nabla(\C P)-\cl\Psi\|_2&\le\sqrt n\,T_*,
 \quad\|\widehat J\|_2\le n\mu T_*,\qquad
 T_*:=g_1u+\iota h_1p/r_0^2,\notag\\
 \|\ell w\|_2&\le\sqrt n\,W_*,
 \quad W_*:=\mu P_*/j+(\lambda_*^{-1}-1)h_1\sqrt L/n,\label{errors}\\
 \|L_s/\ell\|_2&\le\sqrt n\,V_*,\quad
 V_*:=W_*+\epsilon_n\mu^2 h_1\iota p,\notag\\
 \|\sqrt{L_S}\|_2&\le O_*:=P_*+\epsilon_n\mu h_1p,\qquad
 \|E_1/\ell\|_2\le\sqrt n\,(g_1+h_1)\sqrt L .\notag
\end{align}
Here $\mu$ bounds $|P|$, $j=1-\zeta_0$, $g_1=1/r_0$,
$h_1=(1-\zeta_0/r_0^2)^{-1/2}$ and $\iota=1/\sqrt n$.
The quotients at $\ell=0$ are extended by zero.
\end{lemma}
\begin{proof}
For $\ell>0$ put $E=\Psi/\ell$, $Z_0=O\Psi$ and $P_i=y_iE+N_i$
as in Lemma~\ref{perp}. Only $N_i$ contributes to
$X-\langle Z_0,P\rangle$, bounded by $v_*\sqrt n\,\ell|N^\perp|$. In dimension three the projection of
$\C(N_i)_i$ perpendicular to $\Psi$ has norm at most $\sqrt{n-1}|N^\perp|$,
since $\C\C^*=n\Id$ and $\C$ maps the parallel tuple components
isometrically onto $\Psi^\perp$. As
$\langle Z',BP\rangle=\ell_*\langle Z_0,P\rangle-\zeta_0 X$,
\[
 j X-\langle Z',BP\rangle=X-\langle Z_0,P\rangle
                       +(1-\ell_*)\langle Z_0,P\rangle .
\]
For the last term use $|\langle Z_0,P\rangle|\leq\ell\mu$ and
$\sqrt n\,\|(1-\ell_*)\ell\|_2\leq h_1p$ by \eqref{proj}.
This proves the estimate for $J$ by \eqref{du}. The next two follow
from \eqref{du} and
$\widehat J=\langle\nabla(\C P)-\cl\Psi,\C P\rangle$, since
$|\C P|\le\sqrt n\,\mu$.

Let $\Pi$ project onto the span of the $\cl_i\Psi$. These spinors
are orthogonal with length $\ell$, so $|X|^2=\rho|\Pi\C P|^2$
and $L_S=\rho|(\Id-\Pi)\C P|^2$.
The distance of $\C P$ from the span of the $\cl_i\Psi$ is at most
$\sqrt n|N^\perp|$ plus the projection error on $\sum y_d E C_d$,
where $E=\Psi/\ell$. This last error squared is at most
$\mu^2\min(1,n-|O|^2)$ and vanishes in dimension three. This proves
the estimate for $L_S$.

For $w$ and $L_s$, first replace $s$ by $|BP|^2/j$. Since
$|BP|^2/j-s=(\lambda_*^{-1}-1)(1-h_0^2)$, the error after
multiplication by $\ell$ is controlled by \eqref{spare}. The two differences left to estimate are
\[
 \frac{|BP|^2}j-S=\frac{|P|^2-|\C P|^2}j,\qquad
 \frac{|BP|^2}j-|\Pi\C P|^2
 =\frac{|P|^2-\zeta_0|\C P|^2-j|\Pi\C P|^2}j .
\]
For the first one,
$\big||\C P|^2-|P|^2\big|\le n |P|\,|N^\perp|$.
Indeed if $z$ is the norm of the projection of $\C N^\perp$ onto the
span of the $E C_d$, divided by $\sqrt{n-1}$, then $z\le|N^\perp|$ and
$|\C N^\perp|^2\le n|N^\perp|^2-z^2$. This follows by splitting the domain
of $\C$ into parallel and perpendicular tuples and using
$\C\C^*=n\Id$. The positive difference is bounded by
$2\sqrt{n-1}|y|z+(n-2)z^2+(n-1)(|N^\perp|^2-z^2)\le n|P||N^\perp|$
by Cauchy--Schwarz. In fact, with $x=z/|N^\perp|\leq1$, the
two coefficients after division by $|N^\perp|$ have squared
sum $4(n-1)x^2+(n-1-x^2)^2=(n-1+x^2)^2\le n^2$.
Since $\zeta_0|\C P|^2+j|\Pi\C P|^2\leq|\C P|^2$, its excess
over $|P|^2$ satisfies the same bound.
In the reverse direction the mixed term is bounded by
$2\sqrt{n-1}|y||N^\perp|$ since the off-diagonal block of the form
has norm at most $\sqrt{n-1}$. Indeed, if
$Q=\C^*(\zeta_0\Id+j\Pi)\C$ and $Q_{11}$ is its restriction as a
quadratic form to the parallel tuples, then $0\le Q_{11}\le\Id$
and $Q^2\le nQ$. Hence the squared norm of the off-diagonal
block is at most $\|nQ_{11}-Q_{11}^2\|\le n-1$.
Add $|N^\perp|^2$ and the preceding parallel projection error multiplied
by $j$. This gives \eqref{errors}, since $2\sqrt{n-1}|y|+|N^\perp|\le n|P|$.

Finally $X=h_0\langle\cl\Psi,\chi\rangle$.
On $G_0>1$ we have $dh_0=-h_0(1-v_0)d|BY|/|BY|$, which gives
\begin{equation}\label{E}
 E_1=-n(1-h_0)\rho-
 h_0(1-v_0)\frac{\langle\cl\Psi,\chi\rangle\cdot d|BY|}{|BY|}.
\end{equation}
Use $|\chi|\le\sqrt n\,g_1|BY|$ and \eqref{spare} to obtain
the last estimate of \eqref{errors}.
\end{proof}

The remaining term in \eqref{master} involves the derivative of
$|\Psi|$ in the same direction as a term in the scalar equation
on $\{|\Psi|>1\}$. We estimate the two together.

\begin{lemma}[The derivative of the spinor length]\label{tuple:radial}
For the spinors of Proposition~\ref{tuple:volume} set
$\ell=|\Psi|$, $\theta_0=6/5$ and $f=2\theta_0(1-1/\ell)_+$,
with $f=0$ at zeros. Let $X=\langle\cl\Psi,\C P\rangle$,
$e=\|\nabla\Psi\|_2$ and use $u$ from \eqref{cost}, $P_*$ from
Lemma~\ref{perp}, and $v_*,\iota$ from Lemma~\ref{tuple:errors}.
For every $0\le\beta\le\alpha=k\zeta_0$,
\begin{align}
 2\int_M\langle\divg Z,P\rangle-\beta\int_M X\cdot df
 &\le (1+2\alpha\theta_0)e^2\notag\\
 &\quad+2e\sqrt{\iota^2 P_*^2+
 \left((1+\alpha\theta_0)\frac{u}{\sqrt{j\lambda_*}}
       +\frac{(\zeta_0+\alpha\theta_0)v_* P_*}{j}\right)^2}.
 \label{radial}
\end{align}
\end{lemma}
\begin{proof}
To prove this, differentiate $Z=\ell_*\theta\Psi/\rho$, using
$\divg\theta_{\cdot d}=0$. The perpendicular part contributes at most
$2\|(\nabla\Psi)^\perp\|_2\|\ell_*|N^\perp|\|_2$. The parallel part vanishes for
$\ell<1$ and on $\ell>1$ is $-2\,d\log \ell\cdot\langle Z,P\rangle$.
Here
\[
 \langle Z,P\rangle=\frac{\langle Z',BP\rangle}j
              +\frac{\zeta_0}j(X-\langle Z,P\rangle),\qquad
 X=\frac{\langle Z',BP\rangle}j+\frac1j(X-\langle Z,P\rangle).
\]
In both occurrences replace $\langle Z',BP\rangle/j$ by $ds/2$.
The errors are bounded using \eqref{du} together with
$|X-\langle Z,P\rangle|\le v_*\sqrt n\,\ell|N^\perp|$ and
$|df|\le2\theta_0|d\ell|/\ell^2$ on $\ell>1$.
Since $s=1$ at the boundary, the remaining integral is
\[
 -\int_M d\big((\log \ell)_++\beta f/2\big)\cdot ds
 =\int_M(s-1)\Delta\big((\log \ell)_++\beta f/2\big)
 \le(1+2\beta\theta_0)\|d\ell\|_2^2 .
\]
Indeed $\ell\Delta\ell=|(\nabla\Psi)^\perp|^2\geq0$ on $\ell>0$.
On $\ell>1$ the first derivative of $\log\ell+\beta f/2$ with
respect to $\ell$ is positive and its second derivative is
$-\ell^{-2}-2\beta\theta_0\ell^{-3}$. The singular term at
$\ell=1$ is a nonnegative measure, and $-1\leq s-1\leq0$.
The assertion follows by Cauchy--Schwarz in the two components of
$\nabla\Psi$.
\end{proof}

\section{Scalar comparison and a uniform rigidity radius}\label{sec:compare}

We now combine the unweighted spinor estimate with the scalar
equation in \eqref{boundary:split}. The resulting inequality retains
the scalar-curvature excess with a positive weight. This gives both
rigidity and the later interior-energy estimate. The proof uses the
radial functions of Section~\ref{sec:tuple}; the more precise
variational construction in Section~\ref{sec:large} is needed only
for the improved range in high dimensions.

\begin{proposition}[A weighted scalar curvature inequality]\label{unif:comparison}
Let $(M^n,G)$ be a smooth compact connected spin filling of the
unit round sphere $\Sigma$, $n\geq3$, $k=n-1$. Suppose
$R_G\geq0$ and $H_G\geq k/2$. Let $h=V^2G$ be scalar flat with
$V=1$ on $\Sigma$, and put $M_0=\int_\Sigma(k-H_h)$.
For the coordinate spinors $Y$ of \eqref{tuple:problem} put
$s=\min(|BY|^2/j,1)$, with $B$ from Lemma~\ref{trace},
$j=1-\zeta_0$ and $\zeta_0=1/8$ for $n=3$, $1/(3n)$ otherwise.
For $0\leq nt\leq q_*:=1/220$ set
\[
 D(s)=1+\tfrac t2(s-1),\qquad
 F(s)=\frac{D(s)-ts}{(1-t)D(s)^n},\qquad w_t=F(s)V^{n-1}.
\]
Then $w_t>0$ and
\begin{equation}\label{unif:ineq}
 \int_\Sigma\big(k(1-t)-H_G\big)
 \geq \frac18M_0+
       \frac12\int_M\big(R_G-nk(2t-t^2)\big)w_t\,dv_G .
\end{equation}
Equality holds precisely for the smaller round ball of sectional
curvature $2t-t^2$, with the Euclidean ball understood at $t=0$.
\end{proposition}

For $t=0$ this follows by integrating \eqref{conf}. In fact
\[
 \int_\Sigma(k-H_G)
 =M_0+\frac12\int_M R_G V^{n-1}\,dv_G
             +\frac{nk}{2}\int_M\frac{|dV|^2}{V}\,dv_h .
\]
Equality in \eqref{unif:ineq} gives $M_0=0$, $V=1$, so that
Lemma~\ref{zero} applies. Let $t>0$ and put
\begin{equation}\label{unif:I}
 I=\frac1t\int_\Sigma\bd V
    -\frac1{2kt}\int_M\big(R_G-nk(2t-t^2)\big)\frac{F(s)}{V}\,dv_h .
\end{equation}
Indeed by \eqref{boundary:split} and $dv_h=V^n\,dv_G$,
\[
 \int_\Sigma(kc-H_G)-\tfrac12\int_M(R_G-nk(2t-t^2))w_t\,dv_G
 =M_0-kt(\omega-I),\qquad c=1-t .
\]
To bound $kt(\omega-I)$ by $7M_0/8$, we recover $nV_0$ in $I$
and apply Proposition~\ref{tuple:volume} to $\omega-nV_0$.

\subsection{The static multiplier}
On the ball dilation gives the solution $(D-ts)D^{-n/2}/c$ of
the linearized equation in Lemma~\ref{zero}. Changing variables
from $\varphi=V^{-m}$ to $V$ contributes the factor
$D^{-m-1}=D^{-n/2}$, giving precisely $F$. Put
\begin{equation}\label{scalar:coeff}
 p_0=1/(cD^n),\quad A=nF/D,\quad B_1=A+p_0,\quad A_1=F(1-t/2)/D .
\end{equation}
Primes denote derivatives in $s$. Then
$-2F'/t=B_1$ and $np_0+2sp_0'=A$. Put
$\delta_0=V-D$, $\Pi_0(s)=\int_1^s p_0(y)\,dy$. Thus $F=1$ and
$\delta_0=0$ on the boundary.

\begin{lemma}[The contribution of the weighted volume]\label{scalar}
Under the hypotheses of Proposition~\ref{unif:comparison}, let
$0<nt\leq1/220$, $I$ be given by \eqref{unif:I} and
$V_0=\int_M\rho$, $\rho=|\Psi|^2$. Use the two squared distances
$s,S$, the one-form $X$ and the errors \eqref{tuple:distances}.
With the coefficients \eqref{scalar:coeff}, $\delta_0=V-D(s)$,
$w=s-S$ and $X_N=X(N)$, we have
\begin{align}
 I\ge{}& n V_0-\frac{t}{2c}\int_\Sigma w X_N\notag\\
 &+\int_M\left\{n A_1\left(\frac D V-(1-\delta_0/D)\rho\right)
       +(1-F+p_0\delta_0+tp_0w/2)E_1\right\}
       +\mathcal R,\label{identity}\\
 \mathcal R={}&\int_M\left\{-\frac{tA}2 L_S
  +(2\delta_0+tw)p_0'(X\cdot J-L_s)
  +\frac{t\delta_0 A}{2D}L_s-\frac{t\delta_0 B_1}D X\cdot J\right.\notag\\
 &\hspace{23mm}\left.-\frac{tV B_1^2}{2nF}|J|^2
       +tp_0 J\cdot\widehat J+\frac t2\Pi_0(s)|\nabla\chi-\cl\Psi|^2\right\}.
 \notag
\end{align}
\end{lemma}
\begin{proof}
Integrate $\Delta V$ against $F/t$. The term containing
$R_G-nk(2t-t^2)$ cancels the second integral in \eqref{unif:I}.
Using $F=1$ on $\Sigma$ we obtain
\[
 I=\int_M\left\{\frac{nF(1-t/2)}V+\frac{nF}{2tV}|dV|^2+
                       \frac{F'}t ds\cdot dV\right\}.
\]
Subtract the divergence of
$(F-1-p_0\delta_0)X$, which integrates to zero. Its scalar coefficient
has differential $(-tA/2-p_0'\delta_0)ds-p_0\,dV$. Thus the terms
depending on $dV$ are bounded below by
\[
 \frac{nF}{2tV}|dV|^2-(AX+B_1J)\cdot dV
 \ge-\frac{tV}{2nF}|AX+B_1J|^2 .
\]
The remaining terms before expanding this square are
\[
 \frac{nF(1-t/2)}V+(1-F+p_0\delta_0)(n\rho+E_1)
                +(tA+2p_0'\delta_0)(|X|^2+X\cdot J).
\]
In the expansion the coefficient of $X\cdot J$ at $\delta_0=0$
is $-tp_0$. Estimating this term by $|J|$ would leave an error
of first order. Instead write $J=\widehat J+dw/2$ and note that
\[
 p_0 X\cdot\widehat J
  =\tfrac12 d\Pi_0(s)\cdot\widehat J-p_0J\cdot\widehat J,\qquad
 \divg(p_0X)=A\rho+p_0 E_1+2p_0'(X\cdot J-L_s).
\]
Integrating both derivatives by parts gives
\begin{align*}
 -t\int_M p_0 X\cdot J
 ={}&t\int_M p_0 J\cdot\widehat J+
       \frac t2\int_M\Pi_0(s)|\nabla\chi-\cl\Psi|^2
           -\frac{t}{2c}\int_\Sigma w X_N\\
 &+\frac t2\int_M w\{A\rho+p_0 E_1+2p_0'(X\cdot J-L_s)\}.
\end{align*}
For the second term use \eqref{divj} against $\Pi_0(s)$, which
vanishes on $G_0\ge1$ and on $\Sigma$. Equivalently replace
$\widehat J$ by $d|\chi|^2/2-\langle\cl\Psi,\chi\rangle$ in the
integral against $d\Pi_0$. Now $L_s=L_S+\rho w$ cancels the
term $tA\rho w/2$. Collecting terms proves \eqref{identity}.
\end{proof}

\subsection{The contribution from spinor lengths above one}
If $\rho=1$, the expression $D/V-(1-\delta_0/D)\rho$ reduces
to $(V-D)^2/(VD)$. It can be negative when $\rho>1$. We use
$\divg X=n\rho+E_1$ to compensate for this loss.

\begin{lemma}[Recovering the square in the conformal factor]\label{scalar:excess}
In the setting of Lemma~\ref{scalar} put $z=1-V/D$,
$y=(1-1/\ell)_+$ and $f=2\theta_0 y$, where $\ell=|\Psi|$,
$\theta_0=6/5$ and $y=0$ at zeros. With $\mathcal L$ the
nonnegative integrand in \eqref{cost}, almost everywhere on $M$
\begin{align}
 &n A_1\left(\frac D V-(1-\delta_0/D)\rho\right)
               +(1-F+p_0\delta_0)E_1+f\divg X
 \ge\frac n{20}\rho z^2-\frac{23}{20j}\mathcal L .\label{excess}
\end{align}
\end{lemma}
\begin{proof}
The term $tp_0w E_1/2$ will be estimated separately.
To see where $f$ comes from, divide by $n\rho$ where $\ell>0$.
The elementary inequality
\[
 \frac{\ell^{-2}}{1-z}-(1+z)\ge -2y+\frac{(z-y)^2}{1-z}
\]
is an equality if $\ell\ge1$. If $G_0\le1$ then $E_1=0$ almost
everywhere there. Since $1-t/2\le D\le1$, we have
$.998\le A_1\le1.006$ and $1-z\le1.001$. Hence
$2(\theta_0-A_1)y + A_1 (z-y)^2/(1-z)\ge z^2/20$.
This also deals with all points with $\ell=0$ by continuity of the
undivided expressions, or directly by \eqref{E}.

On $G_0>1$, $s=D=F=1$, $0\le z<1$, $p_0=1/c$.
Put $K_0=23/20$. Apply \eqref{E} and use
$K_0(1-v_0^2)|d|BY||^2/j$ from \eqref{spare} to complete the
square in the radial derivative. The loss after division by $n\rho$
is at most
\[
 \frac{j h_0^2(1-v_0)}{4K_0 r_0^2(1+v_0)}(2\theta_0 y-p_0 z)^2
 \le .128\,h_0(2\theta_0 y-p_0 z)^2 .
\]
Indeed $j/r_0^2\le3/2$, $v_0\ge3h_0^2/5$, and
$\max_{0\le x\le1}x(1-3x^2/5)/(1+3x^2/5)<.39$ by differentiation.
Thus, after adding $K_0\mathcal L/j$ to the left in \eqref{excess}
and dividing by $n\rho$, we have the lower bound
\[
\begin{aligned}
 &A_1\left(-2y+\frac{(z-y)^2}{1-z}\right)+2\theta_0 y
 -(1-h_0)(2\theta_0 y-p_0z)\\
 &\hspace{21mm}{}+K_0(1-h_0^2)-.128\,h_0(2\theta_0 y-p_0z)^2 .
\end{aligned}
\]
By concavity it suffices to check $h_0=0,1$.
At zero it is
\[
 A_1\left(-2y+\frac{(z-y)^2}{1-z}\right)+p_0 z+K_0
 \ge K_0-A_1+(p_0-A_1)z\ge z^2/20 .
\]
At one we have $2(\theta_0-A_1)y\ge .4 y^2$ and
$A_1/(1-z)\ge .998$. Subtracting $z^2/20$ leaves at least
$.3y^2+.898(z-y)^2$ before the square loss. This absorbs that
loss by Cauchy--Schwarz since
$.128(1.4^2/.3+1.002^2/.898)<1$. This proves \eqref{excess}.

\end{proof}

\subsection{Control of the scalar comparison error}

Let us return to the integral in Lemma~\ref{scalar}. We keep the
volume term and the integral of $X\cdot df$ separate, since we
already know how to estimate them together. The other terms are
quadratic in the errors of Lemma~\ref{tuple:errors}. Put
\[
 D_b=(\sqrt n\,g_1+\sqrt{\lambda_*}/\sqrt j)b_\Sigma,\qquad X_*=\mu J_* .
\]
For the interior terms containing $\delta_0$, those containing $w$,
the boundary integral and the remaining terms, respectively, set
\begin{equation}\label{scalar:bounds}
\begin{aligned}
 R_a&=5.1 q_*\big((2+1/n)X_*+3V_*/2\big)^2,\\
 R_b&=.51 q_* W_*(X_*+V_*),\qquad
 R_c=.51 W_*(g_1+h_1)\sqrt L,\\
 R_d&=.51\left\{\frac{\lambda_* b_\Sigma^2}{nj}
             +2\iota g_1 a_\Sigma b_\Sigma+(\iota+\mu)D_b(\iota D_b+\mu a_\Sigma)\right\},\\
 R_e&=.51 O_*^2+.51(1+1/n)^2J_*^2
                   +1.01\mu J_*T_*+.51T_*^2 .
\end{aligned}
\end{equation}
In these bounds finite decimals denote exact rational numbers.

\begin{lemma}[The lower bound for the normal derivative integral]\label{scalar:bound}
Under the hypotheses of Proposition~\ref{unif:comparison}, take
$0<nt\le q_*=1/220$, $c=1-t$, $I$ from \eqref{unif:I} and $X$
from \eqref{tuple:distances}.
Write $V_0=\int_M|\Psi|^2$, $f=2\theta_0(1-1/|\Psi|)_+$ as in
Lemma~\ref{scalar:excess} and take $L$ from \eqref{cost}.
For the boundary errors $a_\Sigma,b_\Sigma$ of
Proposition~\ref{tuple:volume}, $g_1=1/r_0$, $K_0=23/20$ and the bounds
\eqref{scalar:bounds}, we have
\begin{align}
 I-\omega \ge{}& (1+t/c)(nV_0-\omega)+\int_M X\cdot df
         -\frac{K_0}j L\notag\\
         &-\theta_0(a_\Sigma^2+2\sqrt n\,g_1 a_\Sigma b_\Sigma)
              -q_*(R_a+R_b+R_c+R_d+R_e).\label{scalarfinal}
\end{align}
\end{lemma}
\begin{proof}
In \eqref{identity} the terms with $\delta_0$ in $\mathcal R$
are bounded in absolute value after integration by
\[
 1.006\,nt\sqrt n\|\ell z\|_2\big((2+1/n)X_*+3V_*/2\big)
 \le n\|\ell z\|_2^2/20+q_*R_a .
\]
Indeed $2p_0'=-ntp_0/D$, $|\delta_0|=D|z|$, $|X|\le\sqrt n\mu \ell$.
For instance $|J|$ is paired with $\ell|z|$ and
$|L_s|/\ell$ with the same factor. The positive term of
\eqref{excess} cancels $n\|\ell z\|_2^2/20$.
For the coefficient bounds use
$1\le p_0\le[(1-t)(1-nt/2)]^{-1}$ and $D-ts\in[c,1]$.
The term with $tw p_0'$ costs at most $q_*R_b$ by \eqref{errors},
and the term $tp_0w E_1/2$ costs at most $q_*R_c$.
The other terms of $\mathcal R$ cost at most $q_*R_e$, since
$1\le F\le1.005$, $B_1\le1.006(n+1)$,
$|\Pi_0|\le1.005$, and $\Pi_0=0$ where $P\ne Y$.
In the last integral we can therefore use the bound for
$\nabla(\C P)-\cl\Psi$.

Integrate $-f\divg X$ in \eqref{excess} by parts. On $\Sigma$,
$X_N\le1+\ell|\C\delta|$, $f\le\theta_0|\eta|^2$ and
$f\ell\le2\theta_0|\eta|$. This gives the term with $\theta_0$
in \eqref{scalarfinal}. Finally $h_0^{-2}=1+\lambda_*|B\delta|^2/j$
on $\Sigma$. Completing the square in $\C\delta$ gives
$1-S\le-2\langle\xi,\C\delta\rangle+\lambda_*|B\delta|^2/j$.
Also $\|\C P-\xi\|_\Sigma\le D_b$ since
$1-h_0\le\sqrt{\lambda_*}|B\delta|/\sqrt j$.
Consequently
\[
 \|1-S\|_\Sigma\le(1+\sqrt n\mu)D_b,\qquad
 \|X_N-1\|_\Sigma\le D_b+\sqrt n\mu a_\Sigma.
\]
Use \eqref{v0} and $|I_0|\le\sqrt n\,g_1 a_\Sigma b_\Sigma$ to conclude
$-t\int_\Sigma wX_N/(2c)\ge (t/c)(nV_0-\omega)-q_*R_d$.
This accounts for all terms in \eqref{scalarfinal}.
\end{proof}

\subsection{Completion of the scalar comparison}
The coefficient of $nV_0-\omega$ in \eqref{scalarfinal} is
$1+t/c$. We choose $\beta=\alpha/(1+t/c)$ so that this term
cancels the volume error in \eqref{master}. Multiply \eqref{scalarfinal} by $\beta$
and use \eqref{master} and \eqref{radial}. Since $\beta\le\alpha$,
\begin{equation}\label{last}
 \beta(\omega-I)+L+(\Lambda_0-\lambda_*)b_\Sigma^2
 \le jM_0/2+\mathcal Q,
\end{equation}
where
\begin{equation}\label{scalar:quadratic}
\begin{aligned}
 \mathcal Q={}&4a_\Sigma^2+2K_b a_\Sigma b_\Sigma+(1+2\alpha\theta_0)e^2\\
 &+2e\sqrt{\iota^2P_*^2+
       \left((1+\alpha\theta_0)\frac{u}{\sqrt{j\lambda_*}}
                   +(\zeta_0+\alpha\theta_0)v_* P_*/j\right)^2}\\
 &+\alpha\left\{\frac{K_0}j L+\theta_0(a_\Sigma^2+2\sqrt n\,g_1 a_\Sigma b_\Sigma)
                +q_*(R_a+R_b+R_c+R_d+R_e)\right\}.
\end{aligned}
\end{equation}
The left side absorbs $u^2+p^2$ and $(\Lambda_0-\lambda_*)b_\Sigma^2$.
We control $e^2$ and $a_\Sigma^2$ separately by \eqref{init}.

\begin{lemma}[Absorption of the squared errors]\label{arithmetic}
For $n\geq3$ and $e,a_\Sigma,b_\Sigma,u,p\geq0$, let
$\mathcal Q$ be the expression in \eqref{scalar:quadratic} with
$L=u^2+p^2$, $q_*=1/220$, $\mu=\sqrt j/(r_0\sqrt{\lambda_*})$ and
the coefficients in
\eqref{scalar:bounds} and \eqref{errors}.
If $n=3$ then $\mathcal Q\le 140(e^2+a_\Sigma^2/2)+b_\Sigma^2/4+L$.
If $n\ge4$ then $\mathcal Q\le 100(e^2+5a_\Sigma^2/4)+.85(n/4)b_\Sigma^2+L$.
\end{lemma}
We give the arithmetic in Appendix~\ref{app:arithmetic}.

\begin{proof}[Conclusion of the proof of Proposition~\ref{unif:comparison}]
For $n=3$ we have $\Lambda_0-\lambda_*=1/4$ and $\beta=c/4$.
Thus \eqref{init} and \eqref{last} give $\beta(\omega-I)\leq71M_0$,
and $71kt/\beta=568t/c<7/8$. For $n\geq4$ we have
$\Lambda_0-\lambda_*\ge .85(n/4)$ and $\beta=ck/(3n)$.
We obtain $\beta(\omega-I)\leq51M_0$ and $51kt/\beta=153nt/c<7/8$.
Thus $kt(\omega-I)\leq7M_0/8$, with strict inequality when $M_0>0$.
Equations \eqref{boundary:split} and \eqref{unif:I} give \eqref{unif:ineq}.

Suppose equality holds. We have $M_0=0$ and $I=\omega$. By
\eqref{init} and Lemma~\ref{zero} the metric $h$ is Euclidean
on the unit ball and $\Psi=\Phi_0$. The tuple $Y_i=x_i\Phi_0$
solves the second problem, so by uniqueness this is our tuple.
In particular $s=S=|x|^2$, $X=x$, $\rho=1$ and
$J=\widehat J=E_1=L_s=L_S=0$. Going back to \eqref{identity} gives
\[
 0=I-\omega\geq n\int_{B_1} A_1\left(\frac D V-2+\frac V D\right)
          =n\int_{B_1}A_1\frac{(V-D)^2}{VD}.
\]
It follows that $G=D(|x|^2)^{-2}g_{\rm Eucl}$, as claimed. Conversely
the three integrals in \eqref{unif:ineq} vanish for this metric.
\end{proof}
\begin{proof}[Proof of the uniform assertion in Theorem~\ref{main}]
Since $1-\cos r\leq r^2/2$, our radius gives $nt\leq1/400$.
Whenever $nt\leq1/220$, the metric $G=(\sin r)^{-2}g$ satisfies
$H_G\geq kc>k/2$ and $R_G\geq nk(2t-t^2)$. In \eqref{unif:ineq}
the left side is nonpositive and the right side nonnegative.
Equality and rescaling give the prescribed isometry onto $D_r$.
\end{proof}

For the Hawking mass we choose the reference curvature so that
the boundary integral vanishes even for variable $H_G$.

\begin{corollary}[The scalar curvature and the average mean curvature]\label{gr:average}
Let $(M^n,G)$ be a smooth compact connected spin filling of the
unit round sphere $\Sigma$, $n\geq3$, $k=n-1$, with $R_G\geq0$
and $H_G\geq k/2$. If $\overline H_G=|\Sigma|^{-1}\int_\Sigma H_G$
satisfies $\overline H_G/k\geq1-1/(220n)$, then
$\overline H_G\leq k$. With $t=1-\overline H_G/k$ and the positive
weight $w_t=F(s)V^{n-1}$ of Proposition~\ref{unif:comparison},
\begin{equation}\label{gr:scalaravg}
 \frac{\int_M R_G w_t\,dv_G}{\int_M w_t\,dv_G}
    \leq nk\left(1-\frac{\overline H_G^{\,2}}{k^2}\right).
\end{equation}
Equality holds precisely for the smaller round ball of sectional
curvature $1-\overline H_G^{\,2}/k^2$, including the Euclidean
case.
\end{corollary}
\begin{proof}
Since $H_G\le H$ and $M_0\ge0$, we have $\overline H_G\le k$.
Thus $0\le nt\le1/220$. The left side of \eqref{unif:ineq} vanishes
for this $t$. Dropping $M_0/8$ and dividing by $\int_M w_t\,dv_G$
gives the result, with equality exactly as in \eqref{unif:ineq}.
\end{proof}

\section{Harmonic extension and boundary energy}\label{sec:exterior}
For the uniform radius the proof continues in Section~\ref{sec:total}.
The constructions in this section and the next give the refined radius
and the quantitative geometric consequences of Section~\ref{sec:harmonicmaps}.
To reach $n(1-\cos r)=3/4$ we need a better bound on $ds/2-X$.
We allow the boundary values of $s$ to vary and measure their error
by an exterior Dirichlet integral. We therefore return to the
Atiyah--Patodi--Singer condition of Lemma~\ref{lem:aps}, which leaves
precisely the modes that decay in the exterior. A harmonic transmission
problem will then control the change of weight in the signed
mean-curvature integral.

Throughout this section $(M^n,h)$ is a smooth compact connected
spin filling of the unit sphere $\Sigma=\Sph^k$, $k=n-1\geq2$.
We write $H$ for its outward mean curvature and solve anew
for $\Psi,\chi,Y_j$.

\subsection{The interior and exterior spinor energy}
Let $E=\R^n\setminus B_1$ be the exterior of the open unit ball.
On both sides $N$ points into $E$, whose outward normal is $-N$.
Write $\Lambda,\mathcal N$ for the outward Dirichlet-to-Neumann
maps on $B_1,E$. A spherical harmonic $f_j$ of degree $j$ extends
as $R^jf_j$ and $R^{2-n-j}f_j$, $R=|x|$. Hence
$\Lambda f_j=jf_j$, $\mathcal N f_j=(n-2+j)f_j$. For
$f=\sum f_j\in H^{1/2}(\Sigma)$ with decaying exterior extension
$\widetilde f$, Green's formula gives
\begin{equation}\label{eq:star}
 (f,g)_*=\int_\Sigma\ip{\mathcal N f}{g},\qquad
 \|f\|_*^2=(f,f)_*=\sum_{j\geq0}(n-2+j)\|f_j\|_\Sigma^2
             =\int_E|\nabla\widetilde f|^2 .
\end{equation}
Use duality on $\Sigma$ for nonsmooth traces and the parallel
frame $\Phi_0$ for spinors. Any other extension with the same
trace and zero limit at infinity has at least this energy.

\begin{proposition}[The spinor energy]\label{prop:E}
Let $(M,h)$ be a spin filling of the unit sphere with $R_h=0$ and
$H\geq0$. Let $\Phi$ be the trace of a parallel orthonormal
Euclidean spinor frame $\Phi_0$. Solve
\begin{equation}\label{aps:psi}
 D_h\Psi=0,\qquad \Pi_+(\Psi|_\Sigma)=\Phi,\qquad
 \eta=\Psi|_\Sigma-\Phi .
\end{equation}
Then $\Psi$ extends continuously across $\Sigma$ to a unique
solution of $D_{\rm E}\Psi=0$ on the Euclidean exterior $E$ with
limit $\Phi_0$. Put $\rho=|\Psi|^2$. With $\|\eta\|_*^2$ the
Dirichlet energy of the decaying harmonic extension of $\eta$,
\begin{equation}\label{base}
 E_0:=\int_M|\nabla\Psi|^2+\|\eta\|_*^2
      =\int_{M\cup E}|\nabla\Psi|^2=\tfrac12\int_\Sigma(k-H)\rho .
\end{equation}
In addition, $\rho$ is continuous across $\Sigma$ and satisfies
\begin{equation}\label{eq:rhojump}
 \Delta_h\rho=2|\nabla^h\Psi|^2\ \text{in }M^\circ,\qquad
 \Delta_{\rm E}\rho=2|\nabla^{\rm E}\Psi|^2\ \text{in }E^\circ,\qquad
 \bd\rho_{\rm in}-\bd\rho_{\rm out}=(k-H)\rho\ \text{on }\Sigma .
\end{equation}
Both derivatives point from $M$ into $E$.
\end{proposition}
\begin{proof}
Lemma~\ref{lem:aps} gives the interior solution. Since
$\A\Phi=k\Phi/2$, the trace error $\eta$ has only negative modes.
This is exactly the compatibility needed at infinity.
In the radial parallel frame the boundary operator and mean
curvature at radius $R$ are $\A/R$ and $k/R$, since the unit
tangent frame scales by $R^{-1}$. Thus \eqref{boundary:normal} gives
\[
 \partial_R\Psi=R^{-1}(\A-k/2)\Psi,\qquad
 \Psi_\lambda(R)=R^{\lambda-k/2}\Psi_\lambda(1)
\]
on projecting onto the $\lambda$ eigenspace of $\A$.
By the spectral gap the limit at infinity fixes every positive
mode. Only the $k/2$ mode survives, with value $\Phi$. Every
negative mode decays. Taking its value from the interior trace
gives $\Psi=\Phi_0+\sum_{\lambda<0}R^{\lambda-k/2}\eta_\lambda$.
The series converges smoothly up to $R=1$ by smoothness of
$\eta$, since differentiation costs only powers of $1+|\lambda|$.
Thus $\Psi-\Phi_0=O(R^{-k})$ is the harmonic extension of $\eta$
as $D_{\rm E}^2=-\Delta$. In particular
\begin{equation}\label{lem:exterior}
 \mathcal N\eta=-\partial_R\Psi|_{R=1}=(k/2-\A)\eta .
\end{equation}
The same formula holds for every negative spectral trace.
Since $(\A-k/2)\Phi=0$, the pairing with $\A-k/2$ in
\eqref{reilly} reduces to
$-\int_\Sigma\ip{\mathcal N\eta}{\eta}=-\|\eta\|_*^2$.
The remaining term is $\int_\Sigma(k-H)\rho/2$, proving
\eqref{base}. On either side
$\nabla^*\nabla\Psi=0$ by \eqref{eq:schlic}, so
$\Delta\rho=2|\nabla\Psi|^2$. Subtracting \eqref{boundary:normal}
on the two sides cancels the common tangential derivative and
gives $\nabla_N\Psi_{\rm in}-\nabla_N\Psi_{\rm out}=(k-H)\Psi/2$.
Pairing with $2\Psi$ gives \eqref{eq:rhojump}.
\end{proof}

If $E_0=0$, Lemma~\ref{zero} applies since $\Psi$ is parallel with trace $\Phi$.

\subsection{The position one-form and its quadratic divergence defect}\label{sec:affine}
To recover $d|x|^2/2=x$ and $\divg x=n$ on a filling we again
use $\chi_{\rm E}=\cl_{\rm E}(x)\Phi_0$ as our guide. It satisfies
$\nabla^{\rm E}_{e_i}\chi_{\rm E}=\cl_{\rm E}(e_i)\Phi_0$, so
$D_{\rm E}\chi_{\rm E}=-n\Phi_0$. Since its trace $\cl_N\Phi$
has eigenvalue $-k/2$, we prescribe zero positive part.
The identities below express the error in the radial differential
as a one-form whose divergence is quadratic. When the error is paired
with a gradient and integrated by parts, its interior contribution is
quadratic in the twistor derivative. The boundary contribution is
handled by the spectral condition.

\begin{lemma}[Identities for the squared distance]\label{aff:position}
Let $R_h=0$, $H\geq0$ on a spin filling of the unit sphere. For
the harmonic spinor $\Psi$ satisfying $\Pi_+(\Psi|_\Sigma)=\Phi$,
let $\chi$ solve
\begin{equation}\label{aps:chi}
 D_h\chi=-n\Psi,\qquad \Pi_+(\chi|_\Sigma)=0 .
\end{equation}
Set $\rho=|\Psi|^2$, $\wh s=|\chi|^2$ and
$\gamma=\chi|_\Sigma-\xi$, where $\xi=\cl_N\Phi$. Put
\[
 X_i=\ip{\cl_i\Psi}{\chi},\qquad
 T_i=\nabla_i\chi-\cl_i\Psi,\qquad \wh J_i=\ip{T_i}{\chi}.
\]
Then
\begin{equation}\label{X}
\begin{gathered}
 \tfrac12d\wh s=X+\wh J,\qquad
 \divg X=n\rho,\qquad |X|^2\leq\rho\wh s,\\
 \tfrac12\Delta\wh s=n\rho+|T|^2,\qquad
 \divg\wh J=|T|^2 .
\end{gathered}
\end{equation}
The weighted volume $V_0=\int_M\rho$ satisfies
\begin{align}
 nV_0&=\int_\Sigma X_N=\int_\Sigma\ip{\xi}{\chi},\label{V}\\
 k(nV_0-\omega)&=\tfrac12\int_\Sigma(k-H)\wh s-
                         \|T\|_2^2-\|\gamma\|_*^2 .\label{chi:energy}
\end{align}
Here $X_N=X(N)$, $\omega=|\Sigma|$ and $\|\gamma\|_*^2$ is
the exterior Dirichlet energy in \eqref{eq:star}.
\end{lemma}
\begin{proof}
Metric compatibility gives
$\partial_i\wh s/2=\ip{\nabla_i\chi}{\chi}=X_i+\wh J_i$.
By skew-adjointness,
$\divg X=\ip{D_h\Psi}{\chi}-\ip{\Psi}{D_h\chi}=n\rho$.
For a unit vector $Z$, $|X(Z)|\leq|\cl(Z)\Psi||\chi|=\sqrt{\rho\wh s}$.
Since $D_h^2\chi=-nD_h\Psi=0$ and $\sum_i\cl_iT_i=0$,
\eqref{eq:schlic} gives
\[
 \tfrac12\Delta\wh s=|\nabla\chi|^2
 =n\rho-2\ip{\Psi}{\textstyle\sum_i\cl_iT_i}+|T|^2=n\rho+|T|^2 .
\]
Thus $\divg\wh J=|T|^2$.

On $\Sigma$ we have $\cl_N\Psi=\xi+\cl_N\eta$. Since $\cl_N\eta$
has only positive modes it is orthogonal in $L^2$ to $\chi|_\Sigma$.
Integrating $\divg X$ gives \eqref{V}, hence
$\int_\Sigma\ip{\xi}{\gamma}=nV_0-\omega$. Apply \eqref{reilly}
to $\chi$. Its left hand side is $\|T\|_2^2-nkV_0$. On the right
use $(\A-k/2)\xi=-k\xi$ and \eqref{lem:exterior} on the negative
modes of $\gamma$. Expanding the pairing gives
\[
 \|T\|_2^2-nkV_0
 =-k\omega-2k(nV_0-\omega)-\|\gamma\|_*^2
                     +\tfrac12\int_\Sigma(k-H)\wh s ,
\]
which is \eqref{chi:energy}.
\end{proof}

The first identity in \eqref{X} has an error linear in $T$.
For $P|_\Sigma=0$ the last identity turns it into a quadratic
error, $\int_M\wh J\cdot dP=-\int_M P|T|^2$. Similarly we keep
the sign of $X_N-1$ when using \eqref{chi:energy}.

We will also use these spinors when $R_h\geq0$. Lemma~\ref{lem:aps}
still gives the solutions of \eqref{aps:psi} and \eqref{aps:chi},
and $\divg X=n\rho$ and \eqref{V} are unchanged. Both follow
directly from the first order equations and the boundary conditions.
In this case the same calculation using \eqref{eq:schlic} gives
\[
 \divg\big(\tfrac12d|\chi|^2-X\big)
       =|T|^2+\tfrac14 R_h|\chi|^2 .
\]

To estimate $T$ and $\gamma$ we separate the summands of
$\cl_{\rm E}(x)\Phi_0$. As in Lemma~\ref{zero}
write $\cl_{\rm E}(\partial_{x_j})\Phi_0=\Phi_0 C_j$. The
constant skew-adjoint matrices $C_j$ obey
$C_i C_j+C_j C_i=-2\delta_{ij}\Id$. Right multiplication
commutes with $D_h$ and $\A$. Guided by
$D_{\rm E}(x_j\Phi_0)=\Phi_0 C_j$, solve
\begin{equation}\label{aps:Y}
 D_hY_j=\Psi C_j,\qquad \Pi_+(Y_j|_\Sigma)=\Pi_+(x_j\Phi),
                 \qquad 1\leq j\leq n .
\end{equation}
For these affine spinors put $\delta_j=Y_j|_\Sigma-x_j\Phi$
and $K=\sum_j|Y_j|^2$. Then $\chi=\sum_jY_jC_j$, since the
sum has Dirac derivative $-n\Psi$ and positive projection
$\Pi_+\xi=0$. In particular $\gamma=\sum_j\delta_j C_j$.
On the ball $K=\wh s=|x|^2$. On $M$, using $K$ can save the
factor $\sqrt n$ lost in estimating $\sum_j\nabla Y_j C_j$.

\subsection{Uniform bounds from the exterior geometry}

There is no a priori Poincar\'e constant for the fillings in
Theorem~\ref{main}. We shall obtain a weighted inequality by
integrating $\divg X=n\rho$. For this we need a bound on $\chi$.
Since $\A+|\A|=2\A\Pi_+$, \eqref{boundary:normal} becomes
\begin{equation}\label{aff:robin}
 \nabla_N \psi+(|\A|+H/2)\psi=2\A\Pi_+\psi-\cl_N D_h\psi .
\end{equation}

\begin{lemma}[A maximum principle for the spinors]\label{aff:maximum}
Let $(M,h)$ be a spin filling of the unit sphere with $R_h\geq0$ and
$H\geq k(1-t)$ with $0\leq t\leq1$. For a smooth tuple of
spinors satisfying $D_h^2\psi=0$ put
$F=2\A\Pi_+(\psi|_\Sigma)-\cl_N(D_h\psi)|_\Sigma$. Then
\begin{equation}\label{maxim}
 \|\psi\|_{L^\infty(M)}\leq\frac{2\|F\|_{L^\infty(\Sigma)}}{k(1-t)+\sqrt{k(k-1)}} .
\end{equation}
\end{lemma}
\begin{proof}
Since $\Delta|\psi|^2=2|\nabla \psi|^2+R_h|\psi|^2/2\geq0$, take a
maximum point $x\in\Sigma$. To estimate the nonlocal term at
$x$, put $\lambda_\Sigma=\sqrt{k(k-1)}/2$ and extend $\psi|_\Sigma$ to
the half-cylinder by $U(y)=\exp(y(\lambda_\Sigma-|\A|))\psi|_\Sigma$.
The spectral gap $|\A|\geq k/2>\lambda_\Sigma$ gives uniform decay.
By the boundary Lichnerowicz formula,
\[
 (\partial_y^2-2\lambda_\Sigma\partial_y)U
 =(\A^2-\lambda_\Sigma^2)U=(\nabla^\Sigma)^*\nabla^\Sigma U .
\]
Thus $(\partial_y^2-2\lambda_\Sigma\partial_y+\Delta_\sigma)|U|^2
=2|\partial_y U|^2+2|\nabla^\Sigma U|^2\geq0$.
At $(0,x)$ the maximum principle gives $\partial_y|U|^2\leq0$,
hence $\ip{|\A|\psi}{\psi}(x)\geq\lambda_\Sigma|\psi(x)|^2$.
At the same point on the filling $\partial_N|\psi|^2\geq0$.
Pairing \eqref{aff:robin} with $\psi$ yields
$0\leq\ip{\nabla_N\psi}{\psi} \leq |F||\psi|-(\lambda_\Sigma+H/2)|\psi|^2$,
which proves \eqref{maxim}.
\end{proof}

For $\Psi$ we have $F=k\Phi$, so
$\|\Psi\|_\infty\leq 2k/(k(1-t)+\sqrt{k(k-1)})$.
For $\chi$ we have $F=n\cl_N\Psi$. To estimate $K$ set
$\psi_j=Y_j+\chi C_j/n$, so $D_h\psi_j=0$. Its Euclidean model
$x_j\Phi_0+\chi_{\rm E}C_j/n$ is homogeneous of degree one
and Dirac harmonic. Its trace $\phi_j=x_j\Phi+\xi C_j/n$ equals
its normal derivative. Thus $(\A-k/2)\phi_j=\phi_j$, while
$\A\xi=-k\xi/2$. Hence $\Pi_+(x_j\Phi)=\phi_j$,
$\Pi_-(x_j\Phi)=-\xi C_j/n$, and $F_j=(k+2)\phi_j$ in
\eqref{aff:robin}. Since $\sum_j\psi_j C_j=0$, we have
$K=\sum_j|\psi_j|^2+|\chi|^2/n$ and on the model
$\sum_j|\phi_j|^2=1-1/n$. Applying \eqref{maxim} gives
\[
 |\chi|\leq\frac{2n\|\Psi\|_\infty}{k(1-t)+\sqrt{k(k-1)}},\qquad
 K\leq\frac{4(k+2)^2(1-1/n)}{(k(1-t)+\sqrt{k(k-1)})^2}
              +\frac{|\chi|^2}n .
\]

Let $C_\Psi,C_\chi,C_Y$ bound $|\Psi|,|\chi|,\sqrt K$. Since
$|X|\leq C_\chi\sqrt\rho$, integration of $\divg(P^2X)$ gives
$n\|\sqrt\rho P\|_2^2\leq C_\chi C_\Psi\|P\|_\Sigma^2+
2C_\chi\|\sqrt\rho P\|_2\|dP\|_2$. Solving for the norm yields
\begin{equation}\label{poin}
 n\|\sqrt\rho P\|_2\leq2C_{\chi}\|dP\|_2+\sqrt{nC_{\chi}C_{\Psi}}\|P\|_\Sigma .
\end{equation}
This holds by approximation for every $P\in H^1(M)$.

Squaring a spinor changes its spectral support. To bound the
traces of $\wh s$ and $K$ we use a difference formula.
\begin{lemma}[The exterior energy norm]\label{lem:exterior-norm}
For a smooth scalar or vector-valued function $P$ on the unit
sphere $\Sigma=\Sph^k$ of area $\omega$, let $\|P\|_*^2$ be the
Dirichlet energy of its decaying harmonic extension to $E$.
For spinors use the Euclidean parallel frame. Then
\[
 \|P\|_*^2=(k-1)\|P\|_\Sigma^2+
 \frac1\omega\iint_{\Sigma\times\Sigma}
 \frac{|P(x)-P(y)|^2}{|x-y|^n}\,d\sigma_x\,d\sigma_y .
\]
In particular for any bilinear product of norm at most one,
$\|P Q\|_*\leq\|P\|_\infty\|Q\|_*+\|Q\|_\infty\|P\|_*$.
If $G$ is Lipschitz on the range of $P$ together with the origin
and $G(0)=0$, then $\|G(P)\|_*\leq\operatorname{Lip}(G)\|P\|_*$.
For spinor traces let $P_0$ be the trace $\Phi$ of the parallel
frame, $\xi=\cl_N\Phi$ or the tuple $(x_j\Phi)_j$. If
$P=P_0+\delta$, $\Pi_+\delta=0$ and $|P|\leq L$ with $L\geq1$, then
\begin{equation}\label{aff:Ktrace}
 \||P|^2-1\|_*\leq (2L+2/\sqrt k)\|\delta\|_* .
\end{equation}
If $L\geq2$ for $k=2$ or $L\geq\sqrt3$ for $k\geq3$, the
constant may be replaced by $2L\sqrt{n/k}$.
\end{lemma}
\begin{proof}
We have $\mathcal N=\Lambda+k-1$ by the harmonic expansion
preceding \eqref{eq:star}. For the harmonic extension $u$
to the ball, symmetrize the Poisson integral to get
\[
 \int_\Sigma\left\langle\frac{P(x)-u(Rx)}{1-R},P(x)\right\rangle d\sigma_x
 =\frac{1+R}{2\omega}\iint_{\Sigma\times\Sigma}
             \frac{|P(x)-P(y)|^2}{|Rx-y|^n}\,d\sigma_x\,d\sigma_y .
\]
Let $R\uparrow1$, using $|Rx-y|^2\geq R|x-y|^2$. This gives
the formula, and the product estimate follows by differencing
the two factors separately. The estimate for $G(P)$ follows by
applying the Lipschitz bound to $G(P(x))-G(P(y))$ and to
$G(P(x))-G(0)$. Applying the formula to $P(x)=x$
with $\Lambda x=x$, rotational invariance gives
$\int_\Sigma|x-y|^{2-n}\,d\sigma_y=\omega$.

Write $A^2$ for the double integral including $1/\omega$ with
$P$ replaced by $\delta$, and $B=\|\delta\|_\Sigma$. In the pairing
of $P(x)-P(y)$ with $P(x)+P(y)$ the term containing only $P_0$
vanishes since $|P_0|=1$. As $|P_0(x)-P_0(y)|\leq|x-y|$,
\[
 \big||P(x)|^2-|P(y)|^2\big|\leq
 2L|\delta(x)-\delta(y)|+(|\delta(x)|+|\delta(y)|)|x-y|.
\]
Since $\big||P|^2-1\big|\leq(L+1)|\delta|$, we obtain
$\||P|^2-1\|_*^2\leq(2LA+2B)^2+(k-1)(L+1)^2B^2$.
Taking the square root and using $L+1\leq2L$ gives the bound
$2L\|\delta\|_*+2B$. Now $\sqrt k B\leq\|\delta\|_*$
by \eqref{lem:exterior}.
For the second bound use
$(LA+B)^2\leq(n/k)L^2 A^2+nB^2$. The coefficient of $B^2$ is
then admissible provided
$4k/(k-1)+k(L+1)^2/(k+1)\leq4L^2$. After division by $L^2$ it
suffices to check the smallest allowed $L$. For $k=2$ this reads
$14\leq16$. For $k\geq3$ use $(\sqrt3+1)^2\leq8$ and
$4k/(k-1)+8k/(k+1)\leq12$.
\end{proof}

\subsection{The unweighted deficit and mean curvature oscillation}\label{sec:weight}

The weights of $k-H$ in \eqref{base} and \eqref{chi:energy}
are $\rho$ and $\wh s$. Since $H$ has no upper bound, an
$L^2(\Sigma)$ estimate of $\wh s-\rho$ alone cannot relate these
integrals. Before changing the weight let us prove the sign for
the constant weight under the weaker assumptions $R_h,H\geq0$.
The same argument also estimates the oscillation of $H$.
\begin{lemma}[Total mean curvature of the round boundary]\label{by}
If $(M^n,h)$ is a compact connected spin filling of the unit
round $\Sph^k$, $k=n-1\geq2$, with $R_h\geq0$ and outward mean
curvature $H\geq0$, then $M_0=\int_\Sigma(k-H)\geq0$.
\end{lemma}
\begin{proof}
Write $(\,\cdot\,,\,\cdot\,)_\Sigma$ for the real $L^2$ pairing.
Take an auxiliary solution $D_h\psi=0$ with trace $\Phi+\eta_1$.
We will choose $\Pi_+\eta_1$ below. Expanding \eqref{reilly} and
using $(\A-H/2)\Phi=(k-H)\Phi/2$ gives
\[
 0\leq\int_M\big(|\nabla\psi|^2+\tfrac14R_h|\psi|^2\big)
           +\tfrac12\int_\Sigma H|\eta_1|^2
  =\tfrac12\int_\Sigma(k-H)+(\A\eta_1,\eta_1)_\Sigma+((k-H)\Phi,\eta_1)_\Sigma .
\]
For $\Pi_+\eta_1=0$ the mixed term has no sign. Instead solve
$\A Z=(k-H)\Phi$ by the spectral gap. The two pairings become
$(\A(\eta_1+Z/2),\eta_1+Z/2)_\Sigma-(\A Z,Z)_\Sigma/4$.
By Lemma~\ref{lem:aps} prescribe $\Pi_+(\psi|_\Sigma)=\Phi-\Pi_+Z/2$.
Then $\eta_1+Z/2$ has only negative modes, so
$2\int_\Sigma(k-H)\geq(\A Z,Z)_\Sigma$.

To evaluate the last pairing we use the calculation with the
Killing spinors in Lemma~\ref{trace}. With $\bar H=\omega^{-1}\int_\Sigma H$
solve
$(-\Delta_\sigma+k(k-2)/4)f=\bar H-H$ with zero mean.
The operator is positive on this subspace even for $k=2$.
Thus
\[
 Z=\frac{2(k-\bar H)}k\Phi+\tfrac{k-2}2 f\Phi+
                       \cl_\Sigma(\nabla^\sigma f)\Phi .
\]
Clifford multiplication is skew-adjoint, so the last term has
zero real inner product with $\Phi$ pointwise. Pairing $Z$ with
$\A Z=(k-H)\Phi$ and integrating by parts gives
\[
 (\A Z,Z)_\Sigma=\frac{2\omega}k(k-\bar H)^2
  +\tfrac{k-2}2\int_\Sigma\left(|df|^2+\tfrac{k(k-2)}4 f^2\right)\geq0 .
\]
This proves the assertion.
\end{proof}

For $k=2$ the last pairing controls only the average of $H$.
The square discarded in completing the estimate also controls
the oscillation of $H$.

\begin{corollary}[The oscillation of the mean curvature]\label{by:osc}
Let $(M^n,h)$ be a compact connected spin filling of the unit
round $\Sigma=\Sph^k$, $k=n-1\geq2$, with $R_h\geq0$ and $H\geq0$.
For $k=2$ assume in addition $H\geq h_0>0$. Writing $\bar H$
for the average of $H$ on $\Sigma$, we have
\[
 \|H-\bar H\|_{\dot H^{-1}(\Sigma)}^2
 \leq
 \begin{cases}
 2(h_0+2)/h_0,&k=2,\quad H\geq h_0>0,\\
 (k+2)/(k-2),&k>2
 \end{cases}
 \ \cdot\int_\Sigma(k-H).
\]
Here the squared norm of a mean zero function $u$ is
$\int_\Sigma u(-\Delta_\sigma)^{-1}u$.
\end{corollary}
\begin{proof}
Let $Z$ solve $\A Z=(k-H)\Phi$ and let $\Phi+\eta_1$ be the
harmonic spinor trace chosen in the proof of Lemma~\ref{by},
so $\Pi_+(\eta_1+Z/2)=0$. For $k=2$ the negative eigenvalues
of $\A$ are at most $-1$. Keeping both squares gives
\[
 \int_\Sigma(2-H)\geq\tfrac12(\A Z,Z)_\Sigma+
 \int_\Sigma\big(H|\eta_1|^2+2|\eta_1+Z/2|^2\big)
 \geq \tfrac12\int_\Sigma\tfrac{H}{H+2}|Z|^2 .
\]
The last inequality follows by minimizing in $\eta_1$. Now
$|Z|^2=(2-\bar H)^2+|df|^2$ and $-\Delta_\sigma f=\bar H-H$.
For $k>2$ it suffices to use the last formula for $(\A Z,Z)_\Sigma$.
Indeed, for each nonzero eigenvalue $\nu$ of $-\Delta_\sigma$ we have
$\nu\geq k$, so $\nu+k(k-2)/4\leq(k+2)\nu/4$. Expanding $\bar H-H$
in spherical harmonics gives the assertion.
\end{proof}

\subsection{A harmonic weight for the signed boundary coefficient}

The coefficient $k-H$ is signed, with no prescribed lower bound.
Consequently, a norm estimate for a change of weight is insufficient
on its own to control the corresponding boundary integral.
By \eqref{eq:rhojump} the jump of $\partial_N\rho$ is $(k-H)\rho$.
We construct a positive function with a similar jump, harmonic on
both sides, so that integration against $k-H$ can be expressed using
first derivatives. Coercivity comes from the exterior Dirichlet
integral and the lower bound on $H$.

\begin{lemma}[The transmission problem]\label{lem:weight}
Let $(M,h)$ be a spin filling of the unit sphere with $R_h=0$,
$H\geq k(1-t)$ and $0\leq t\leq1$. Suppose $\kappa>1/2$ and
$\kappa kt<n-2$. Among real functions of finite Dirichlet energy
on $M$ and the Euclidean exterior $E$, with matching traces,
$w|_M\in H^1(M)$ and $w-1\in L^{2n/(n-2)}(E)$, the functional
\begin{equation}\label{aps:Q}
 Q(w)=\int_{M\cup E}|dw|^2-\kappa\int_\Sigma(k-H)w^2
\end{equation}
has a unique minimizer $v$. It is harmonic on either side, smooth
up to $\Sigma$ from each side, and tends to one at infinity.
Taking both normal derivatives towards $E$, we have
\begin{align}
 \bd v_{\rm in}-\bd v_{\rm out}&=\kappa(k-H) v ,\label{v}\\
 0<v&\leq B_0:=\left(1-\frac{\kappa kt}{n-2}\right)^{-1}.\label{vbound}
\end{align}
\end{lemma}
\begin{proof}
For fixed trace $1+f$ we minimize the Dirichlet integral by
extending $f$ harmonically to each side and adding one.
Writing $\Lambda_{\rm in}$ for the outward Dirichlet-to-Neumann map
of $(M,h)$ gives
\[
 Q(w)=\int_\Sigma f(\Lambda_{\rm in}+\mathcal N)f
                      -\kappa\int_\Sigma(k-H)(1+f)^2 .
\]
By \eqref{eq:star}, $\|\cdot\|_*$ is equivalent to the
$H^{1/2}$ norm. Variations $\psi$ have finite energy, matching
traces and $\psi\in L^{2n/(n-2)}(E)$. Thus
\[
 (n-2)\|\psi\|_\Sigma^2\leq\|\psi\|_*^2\leq\int_E|d\psi|^2,\qquad
 Q(\psi)\geq B_0^{-1}\int_{M\cup E}|d\psi|^2 ,
\]
since $k-H\leq kt$. Hence the trace equation
$(\Lambda_{\rm in}+\mathcal N-\kappa(k-H))f=\kappa(k-H)$
is coercive with principal symbol $2|\xi|_\sigma$. Lax--Milgram
and elliptic regularity give a unique smooth solution. Its
extensions satisfy \eqref{v}, since the exterior normal is $-N$.
Equivalently, for all such variations,
\begin{equation}\label{eq:transweak}
       \int_{M\cup E}dv\cdot d\psi=\kappa\int_\Sigma(k-H) v\psi .
\end{equation}
Thus $Q(v+\psi)=Q(v)+Q(\psi)$. On $E$, spherical harmonic
expansion gives $v-1=O(R^{2-n})$, $dv=O(R^{1-n})$.
Taking $\psi=\min(v,0)$ gives $Q(\psi)=0$, hence $v\geq0$.
A boundary zero would give $\bd v_{\rm out}>0$ by Hopf's
lemma and $\bd v_{\rm in}\leq0$, contradicting \eqref{v}.
The strong minimum principle gives positivity throughout.

With $k-H$ replaced by $kt$ the solution $w$ is $B_0$ on $M$
and $1+(B_0-1)R^{2-n}$ on $E$, since
$(n-2)(B_0-1)=\kappa ktB_0$. Subtract the weak equations and
test with $\psi=(v-w)_+$. This gives
$Q(\psi)=\kappa\int_\Sigma(k-H-kt)w\psi\leq0$, proving
$v\leq w\leq B_0$.
\end{proof}

The two competitors $1$ and $|\Psi|$ explain the choice of $Q$.
By Lemma~\ref{by}, $Q(1)=-\kappa M_0\leq0$. By \eqref{base} and
$|d|\Psi||\leq|\nabla\Psi|$, $Q(|\Psi|)\leq-(2\kappa-1)E_0$.
We can compute exactly how much the minimum improves each bound.

\begin{proposition}[Comparison of the two energies]\label{prop:weighted}
Let $R_h=0$, $H\geq k(1-t)$, $0\leq t\leq1$, $\kappa>1/2$ and
$\kappa kt<n-2$ on a spin filling of the unit sphere. Let $v$
minimize $Q$ in \eqref{aps:Q}, and let $\Psi$ be the harmonic
spinor with $\Pi_+(\Psi|_\Sigma)=\Phi$ and exterior limit
$\Phi_0$ as in Proposition~\ref{prop:E}. Put $E_0=\int_{M\cup E}|\nabla\Psi|^2$,
$M_0=\int_\Sigma(k-H)$ and $e^2=\int_\Sigma(k-H)v$. Then, with
$B_0=(1-\kappa kt/(n-2))^{-1}$ and $\omega=|\Sigma|$,
\begin{align}
 Q(v)&=-\kappa e^2,\qquad
 \int_{M\cup E}|d\log v|^2=\kappa(e^2-M_0),\qquad
               0\leq M_0\leq e^2\leq B_0kt\omega ,\label{budget}\\
 \kappa e^2&=(2\kappa-1)E_0+
    \int_{M\cup E}v^2|\nabla(\Psi/v)|^2 .\label{eq:weightedsquare}
\end{align}
In particular, writing $e_{\rm i}=\|\nabla\Psi\|_{L^2(M)}$ and
$e_{\rm b}=\|\Psi|_\Sigma-\Phi\|_*$ for the exterior contribution, we have
\begin{equation}\label{basebound}
 E_0=e_{\rm i}^2+e_{\rm b}^2\leq\frac{\kappa}{2\kappa-1}e^2 .
\end{equation}
\end{proposition}
\begin{proof}
Testing \eqref{eq:transweak} with $v-1$ gives
$\int_{M\cup E}|dv|^2=\kappa\int_\Sigma(k-H)(v^2-v)$,
hence $Q(v)=-\kappa e^2$. Testing instead by $1-1/v$ gives
\[
 \int_{M\cup E}\frac{|dv|^2}{v^2}
   =\kappa\int_\Sigma(k-H)(v-1)=\kappa(e^2-M_0).
\]
In particular $e^2\geq M_0\geq0$ by Lemma~\ref{by}. The upper
bound follows from $k-H\leq kt$ and $0<v\leq B_0$.

To keep track of the square lost by testing $Q$ with $|\Psi|$,
use $d\rho=2\ip{\nabla\Psi}{\Psi}$ to write
$v^2|\nabla(\Psi/v)|^2=|\nabla\Psi|^2-dv\cdot d(\rho/v)$.
Taking $\psi=\rho/v-1$ in \eqref{eq:transweak}, the integral
of the last product equals
$\kappa\int_\Sigma(k-H)(\rho-v)=\kappa(2E_0-e^2)$
by \eqref{base}. This proves \eqref{eq:weightedsquare}.
All tests are admissible since $v$ is bounded away from zero
on each fixed filling and tends to one at infinity.
\end{proof}

To change the boundary weight, take $\psi=P/v$ in
\eqref{eq:transweak} for bounded $P$ with finite energy, matching
traces and zero limit at infinity. To justify this test, extend the
trace of $P$ across the unit ball by an $H^1$ function. Apply
the Euclidean Sobolev inequality to $(|P|-\epsilon)_+$, which has
compact support, and let $\epsilon\downarrow0$. Thus
$P\in L^{2n/(n-2)}(E)$. Since $v$ is bounded away from zero on
the fixed filling and its exterior, $P/v$ is admissible. We obtain
\begin{equation}\label{log}
 \kappa\int_\Sigma(k-H) P
     =\int_{M\cup E}d\log v\cdot dP-\int_{M\cup E}|d\log v|^2P .
\end{equation}
The right side is bounded in absolute value by
$\sqrt\kappa\,e\|dP\|_{L^2(M\cup E)}+\kappa e^2\|P\|_\infty$.
Moreover, since $dv=v\,d\log v$ and $\mathcal N1=n-2$,
\begin{equation}\label{cor:log}
 \|v-1\|_*\leq\|dv\|_{L^2(M\cup E)}\leq B_0\sqrt\kappa\,e,\qquad
             (n-2)\int_\Sigma(v-1)=\kappa e^2 .
\end{equation}
For the equality, integrate the trace equation for $v-1$ and
use $\Lambda_{\rm in}1=0$ and $\mathcal N1=n-2$.

The jumps in \eqref{eq:rhojump} and \eqref{v} also suggest
comparing $\rho^\kappa$ with $v$ pointwise.

\begin{lemma}[Pointwise control of the spinor length]\label{lem:length}
On a scalar-flat spin filling of the unit sphere with
$H\geq k(1-t)$, $0\leq t\leq1$, take $\kappa>1/2$ such that
$\kappa kt<n-2$. Let $v$ minimize \eqref{aps:Q} and let $\Psi$
solve \eqref{aps:psi} with its harmonic continuation to $E$.
For $\rho=|\Psi|^2$, $E_0=\int_{M\cup E}|\nabla\Psi|^2$ and
$e^2=\int_\Sigma(k-H)v$ we have on $M\cup E$
\begin{equation}\label{refined:length}
     \rho^\kappa\leq v,\qquad E_0\leq\frac{\kappa}{2\kappa-k/n}e^2 .
\end{equation}
\end{lemma}
\begin{proof}
By Proposition~\ref{prop:E}, $\Delta\rho=2|\nabla\Psi|^2$.
Using $|d\rho|^2\leq4\rho|\nabla\Psi|^2$ and $2\kappa>1$, we find
\[
 \Delta(\rho+\delta)^\kappa=\kappa(\rho+\delta)^{\kappa-2}
  \big(2(\rho+\delta)|\nabla\Psi|^2+(\kappa-1)|d\rho|^2\big)\geq0 .
\]
Indeed for $\kappa<1$ the bracket is at least
$2((2\kappa-1)\rho+\delta)|\nabla\Psi|^2$. Thus $\rho^\kappa$
is weakly subharmonic as $\delta\downarrow0$. Its normal derivative
has jump $\kappa(k-H)\rho^\kappa$ by \eqref{eq:rhojump}, also at
zeros since $2\kappa>1$. Integrating by parts on each side gives
$\int_{M\cup E}d(\rho^\kappa)\cdot d\psi\leq
\kappa\int_\Sigma(k-H)\rho^\kappa\psi$ for nonnegative
variations. Subtract \eqref{eq:transweak} and take
$\psi=(\rho^\kappa-v)_+$. Again $Q(\psi)\leq0$ forces $\psi=0$.

For the second estimate, write $C T=\sum_i\cl_iT_i$. Then
$(C^*\zeta)_i=-\cl_i\zeta$, $CC^*=n\Id$ and $\nabla\Psi\in\ker C$.
For a unit covector $\alpha$, $T=\alpha\otimes\Psi/|\Psi|$
has $|T|=|CT|=1$ wherever $\Psi\ne0$. Its projection
$T-C^*CT/n$ onto $\ker C$ has squared length $1-1/n=k/n$.
Pairing with $\nabla\Psi$ gives
$|\ip{d|\Psi|}{\alpha}|^2\leq(k/n)|\nabla\Psi|^2$.
On the zero set $d|\Psi|=0$ almost everywhere. Hence
$-\kappa e^2=Q(v)\leq Q(|\Psi|)\leq(k/n-2\kappa)E_0$.
\end{proof}

For $\kappa\geq1$, concavity of $v^{1/\kappa}$ and
\eqref{basebound} give
\begin{equation}\label{pointwise}
 z=2(v-1)/\kappa,\qquad b=1+z/2,\qquad
          \rho\leq v^{1/\kappa}\leq b,\qquad E_0\leq e^2 .
\end{equation}

\subsection{Quadratic control of the radial comparison error}\label{sec:affest}

We return to a spin filling of the unit sphere with $R_h\geq0$ and
$H=H_h\geq0$. Let us see how the boundary integral reappears in the estimate for
$K=\sum_j|Y_j|^2$. By Lemma~\ref{lem:exterior-norm} it suffices
on $\Sigma$ to bound the exterior energies of
$\delta_j=Y_j-x_j\Phi$. In the interior, estimating $\nabla Y_j$
itself would give a nonzero answer even on the ball. We must first
subtract the derivative of the model spinor.
On the ball $\nabla^{\rm E}(x_j\Phi_0)=dx_j\,\Phi_0$ with
$dx_j(Z)=\ip{\cl_{\rm E}(Z)\Phi_0}{\Phi_0 C_j}$.
Set $\theta_j(Z)=\ip{\cl(Z)\Psi}{\Psi C_j}$. We have
$\divg\theta_j=\ip{D_h\Psi}{\Psi C_j}-\ip{\Psi}{(D_h\Psi)C_j}=0$.
Since $\ip{\Psi C_i}{\Psi C_j}=\rho\delta_{ij}$, orthogonal
projection gives $\sum_j|\theta_j(Z)|^2\leq\rho^2|Z|^2$.

Thus $\theta_j/\rho$ plays the role of $dx_j$ where $\rho>0$.
To account for zeros take $0\leq\zeta(\rho)\leq1$, $\zeta(1)=1$,
and put $\beta=\zeta/\rho$, $Z_j=\beta\theta_j\Psi$ and
$D_j=\nabla Y_j-Z_j$. We will choose $\zeta$ so that $Z_j$
extends by zero to a Lipschitz section. Put
\begin{equation}\label{aps:errors}
 d_*^2=\sum_j\|D_j\|_2^2,\qquad
 B_*=\sum_j\|\delta_j\|_*^2,\qquad
 p_*^2=\int_M\Big(n\rho-\sum_j|Z_j|^2\Big).
\end{equation}
As $\sum_j|Z_j|^2\leq n\rho\zeta^2$, we have
$p_*^2\geq n\int_M\rho(1-\zeta^2)$. Expanding $d_*^2$ and
integrating by parts gives
\[
 d_*^2+p_*^2=\sum_j\int_M|\nabla Y_j|^2+nV_0
 -2\sum_j\int_\Sigma\ip{Z_j(N)}{Y_j}
 +2\sum_j\int_M\ip{\divg Z_j}{Y_j}.
\]

Let us check the cancellation of the volume terms. Since $\Pi_+\delta_j=0$
and $\Pi_-(x_j\Phi)=-\xi C_j/n$, we have
\[
 \sum_j\int_\Sigma\ip{x_j\Phi}{\delta_j}
    =\tfrac1n\int_\Sigma\ip{\xi}{\gamma}=(nV_0-\omega)/n .
\]
For $\A-k/2$ the two projections of $x_j\Phi$ have eigenvalues
$1,-k$, contributing $(1-1/n)\omega-k\omega/n=0$ in
\eqref{reilly}. The mixed term is $-2k(nV_0-\omega)/n$ and
$\delta_j$ contributes $-\|\delta_j\|_*^2$ by \eqref{lem:exterior}.
Since $|D_hY_j|^2=\rho$ and $K=\sum_j|Y_j|^2$, summing
\eqref{reilly} and retaining the scalar curvature term gives
\begin{equation}\label{YReilly}
 \sum_j\int_M|\nabla Y_j|^2
 =nV_0-\tfrac{2k}{n}(nV_0-\omega)-B_*+
       \tfrac12\int_\Sigma(k-H)K-\tfrac14\int_M R_h K .
\end{equation}
Subtracting the Euclidean normal derivative
$x_j\Phi$ in the flux gives
\begin{equation}\label{Yflux}
 \sum_j\int_\Sigma\ip{Z_j(N)}{Y_j}
 =\omega+\frac{nV_0-\omega}n+R_1,\qquad
 R_1=\sum_j\int_\Sigma\ip{Z_j(N)-x_j\Phi}{Y_j}.
\end{equation}
As $nV_0-k(nV_0-\omega)/n=\omega+(nV_0-\omega)/n$, we obtain
\begin{equation}\label{aff:volume}
 d_*^2+B_*+p_*^2=-2R_1+
    2\sum_j\int_M\ip{\divg Z_j}{Y_j}
       +\tfrac12\int_\Sigma(k-H)K-\tfrac14\int_M R_h K .
\end{equation}

\begin{lemma}[The error in the boundary flux]\label{aff:boundary}
On the unit sphere write $\Psi=\Phi+\eta$ and
$Y_j=x_j\Phi+\delta_j$, with $\Pi_+\eta=\Pi_+\delta_j=0$ as in
\eqref{aps:psi} and \eqref{aps:Y}. Let $0\leq\zeta\leq1$ satisfy
$|\Psi|(1-\zeta)\leq L(1-|\Psi|)^2$ for $L\geq2$. Set
\[
 Z_j(N)=\frac{\zeta}{|\Psi|^2}\ip{\cl_N\Psi}{\Psi C_j}\Psi,\qquad
 R_1=\sum_j\int_\Sigma\ip{Z_j(N)-x_j\Phi}{Y_j},
\]
where $Z_j(N)=0$ at zeros of $\Psi$ and
$\Phi_0 C_j=\cl_{\rm E}(\partial_{x_j})\Phi_0$.
With $e_{\rm b}=\|\eta\|_*$ and $B_*=\sum_j\|\delta_j\|_*^2$
given by the exterior energy norm \eqref{eq:star},
\begin{equation}\label{aff:flux}
 |R_1|\leq\tfrac Lk e_{\rm b}^2+
             \frac{\sqrt{2L+1}}k e_{\rm b}\sqrt{B_*} .
\end{equation}
\end{lemma}

\begin{proof}
In $R_1$ only the pairing with $x_j\Phi$ can have a term linear
in $\eta$. Put $u_0=|\Psi|$, $r_0=\ip{\Psi}{\Phi}$. Since
$\cl_N\Phi=\Phi\sum_j x_jC_j$, subtracting $r_0\Phi$ from
$\Psi$ inside the square gives
\[
 0\leq\rho-\sum_j x_j\theta_j(N)
 =\tfrac12\big|\cl_N\Psi-\Psi\textstyle\sum_j x_jC_j\big|^2
 \leq2(u_0^2-r_0^2).
\]
For $u_0>0$ we have $|r_0|\leq u_0$ and $\beta\leq1/u_0^2$. Thus
\begin{align*}
 \left|r_0-\sum_j x_j\ip{Z_j(N)}{\Phi}\right|
 &\leq u_0(1-\zeta)+2(u_0^2-r_0^2)/u_0\\
 &\leq L(1-u_0)^2+4(u_0-r_0)\leq L|\eta|^2 ,
\end{align*}
since $|\eta|^2=(1-u_0)^2+2(u_0-r_0)$. This holds also at a zero.
Expanding the square and using $\sum_j|Z_j(N)|^2\leq\rho$ now gives
$\sum_j|Z_j(N)-x_j\Phi|^2\leq(2L+1)|\eta|^2$.
Since $\int_\Sigma(r_0-1)=\int_\Sigma\ip{\eta}{\Phi}=0$,
$|R_1|\leq L\|\eta\|_\Sigma^2+ \sqrt{2L+1}\,\|\eta\|_\Sigma\|(\delta_j)_j\|_\Sigma$.
Indeed $\Pi_+\eta=\Pi_+\delta_j=0$, so \eqref{lem:exterior}
gives $k\|\eta\|_\Sigma^2\leq e_{\rm b}^2$ and
$k\sum_j\|\delta_j\|_\Sigma^2\leq B_*$. This proves \eqref{aff:flux}.
\end{proof}

To estimate the part of $Y_j$ perpendicular to $\Psi$ without
differentiating $\ip{\Psi}{Y_j}/\rho$, we use the exterior
product in the real inner product space of spinor matrices.

\begin{lemma}[The perpendicular component]\label{aff:perp}
Let $\Psi,\chi,Y_j$ solve \eqref{aps:psi}, \eqref{aps:chi} and
\eqref{aps:Y} on a spin filling of the unit sphere with
$R_h,H\geq0$. Let $C_\Psi,C_\chi,C_Y$ bound $|\Psi|,|\chi|$
and $(\sum_j|Y_j|^2)^{1/2}$, respectively. For any one-forms
$Z_j$ taking values in the real span of $\Psi$, put
$d_*^2=\sum_j\|\nabla Y_j-Z_j\|_2^2$ and $e_{\rm i}=\|\nabla\Psi\|_2$.
Write $e_{\rm b}=\|\Psi|_\Sigma-\Phi\|_*$ and
$B_*=\sum_j\|Y_j|_\Sigma-x_j\Phi\|_*^2$. Then
$\mathcal V=(\Psi\wedge Y_j)_j$ satisfies
$|\mathcal V|=\sqrt\rho\,|Y^\perp|$, where $\rho=|\Psi|^2$
and $Y^\perp$ is the projection of each $Y_j$ onto the real
orthogonal complement of $\Psi$. Moreover,
\begin{equation}\label{aff:wedge}
 \|\sqrt\rho\,\mathcal V\|_2\leq
 \frac{2C_\chi}{n}(C_Ye_{\rm i}+C_\Psi d_*)
 +\sqrt{\frac{C_\chi C_\Psi}{nk}}(e_{\rm b}+C_\Psi\sqrt{B_*}) .
\end{equation}
\end{lemma}

\begin{proof}
Write $D_j=\nabla Y_j-Z_j$, $\eta=\Psi|_\Sigma-\Phi$ and
$\delta_j=Y_j|_\Sigma-x_j\Phi$. Since $\Psi\wedge Z_j=0$,
\[
 \nabla\mathcal V_j=\nabla\Psi\wedge Y_j+\Psi\wedge D_j,\qquad
 \mathcal V_j|_\Sigma=x_j\eta\wedge\Phi+\Psi\wedge\delta_j .
\]
Thus $\|\nabla\mathcal V\|_2\leq C_Ye_{\rm i}+C_\Psi d_*$
and $\sqrt k\,\|\mathcal V\|_\Sigma\leq e_{\rm b}+C_\Psi\sqrt{B_*}$
by \eqref{lem:exterior}. Apply \eqref{poin} to $|\mathcal V|$,
using $|d|\mathcal V||\leq|\nabla\mathcal V|$. This proves
\eqref{aff:wedge} independently of the choice of cutoff in $Z_j$.
\end{proof}

\section{Refined scalar comparison in high dimensions}\label{sec:large}

We first derive a scalar comparison for a general substitute for
the squared radius. Its error contains $|ds/2-X|^2$ with an
unfavorable sign, and the coefficient determines the accuracy
needed to reach $n(1-\cos r)=3/4$. We then minimize this defect
together with the exterior energy of the boundary trace.
Theorem~\ref{maintrial} gives the resulting estimate under
nonnegative scalar and boundary mean curvature, independently
of a positive-curvature reference cap. The final subsection uses
its more precise constant in the comparison as $n\to\infty$.

\subsection{Elimination of the conformal factor}\label{sec:linear}
On a smooth compact connected spin filling $(M^n,G)$ of the unit
sphere with $n\ge3$, $R_G\ge0$, use the scalar-flat metric $h=WG$
of Section~\ref{sec:scalar}. Thus $0<W\le1$ and $H=H_h\ge H_G$.
Put $m=(n-2)/2$, $\varphi=W^{-m/2}$. For $0<t<1$, $c=1-t$,
$a^2=1-c^2$ and $f>0$ on $M$ consider
\begin{equation}\label{cmp:retained}
 \mathcal D_t(f)=\int_\Sigma(kc-H_G)f
       -\tfrac12\int_M(R_G-nka^2)fW^{(n-2)/4}\,dv_G .
\end{equation}
If $R_G\geq nka^2$ in $M$ and $H_G\geq kc$ on $\Sigma$, then
$\mathcal D_t(f)\leq0$ since $f>0$ and $W>0$.
When $kc-H_G$ changes sign we retain $f$ until we reach the collar.
With $p=1+2/m$ and $\lambda_{\rm lin}=nma^2/2$ the conformal formulas read
\[
 -\Delta\varphi=\lambda_{\rm lin}\varphi^p+\tfrac{m}{2k}(R_G-nka^2)\varphi^p,
 \qquad -\bd\varphi=m\left(t-\tfrac{k-H}k\right)+\tfrac{m}k(kc-H_G).
\]
For $-\Delta f=Pf$ move the Laplacian from $\varphi-1$ to $f$.
Since $\varphi^p\,dv_h=W^{(n-2)/4}\,dv_G$,
\[
 \tfrac1k\mathcal D_t(f)=\int_\Sigma\left(\tfrac{k-H}k-t\right)f
  +\tfrac1m\int_M f\{\lambda_{\rm lin}\varphi^p-P(\varphi-1)\}\,dv_h .
\]
We choose $P$ by taking the tangent line to $\lambda_{\rm lin}\varphi^p$
at the round value $1+g=d^{-m}$, where $d=1+t(s-1)/2>0$.
Here $s$ is any smooth substitute for $|x|^2$, and $\rho=|\Psi|^2$
for the harmonic spinor with $\Pi_+\Psi|_\Sigma=\Phi$. With
primes denoting $s$ derivatives, the error in applying the Euclidean
radial Laplacian is $E_Q=\Delta Q(s)-\rho(2nQ'+4sQ'')$.
For $D=d^{-m-1}$ we have $g'=-mtD/2$ and $2d-ts=2-t$, so
$-2ng'-4sg''=nmt\,d^{-m-2}(d-ts/2)=\lambda_{\rm lin} d^{-m-2}$.
Hence $-\Delta g=\lambda_{\rm lin}\rho d^{-m-2}-E_g$.

We would like to multiply the tangent line by $\rho$,
but $\rho$ can exceed one. The harmonic weight $v$ of
Lemma~\ref{lem:weight} gives a way around this. For $\kappa\geq1$,
\eqref{pointwise} gives $\rho\leq b=1+(v-1)/\kappa$. When $b<2$
we may therefore use $\rho(2-b)\leq b(2-b)\leq1$ instead.
This is the only property of $b$ needed in the next lemma.

\begin{lemma}[Elimination of the conformal factor]\label{cmp:scalar}
Let $h=WG$ be scalar flat with $W=1$ on $\Sigma$. Take
$m=(n-2)/2$, $p=1+2/m$, $a^2=2t-t^2$, $\lambda_{\rm lin}=nma^2/2$
and $0<t<1$. For smooth $s$ with
$d=1+t(s-1)/2>0$ set $g=d^{-m}-1$ and
$E_g=\Delta g-\rho(2ng'+4sg'')$. Suppose $0\leq\rho\leq b<2$
and put $z=2(b-1)$. If $f>0$ solves
$-\Delta f=Pf$, where $P=(2-b)P_0$ and
$P_0=p\lambda_{\rm lin}\rho d^{-2}$, then the difference
$\mathcal D_t(f)$ in \eqref{cmp:retained} satisfies
\begin{equation}\label{hd:start}
 \tfrac1k\mathcal D_t(f)\geq\int_\Sigma((k-H)/k-t)f
 +\tfrac1m\int_\Sigma(g\bd f-f\bd g)
 +\tfrac1m\int_M fE_g-\frac{na^2}4\int_M f\rho d^{-m-2}z .
\end{equation}
\end{lemma}
\begin{proof}
Since $\lambda_{\rm lin}\varphi^p\geq0$, it bounds $\rho(2-b)$ times
its tangent line at $1+g$. Subtracting $P(\varphi-1)$ gives
\begin{equation}\label{linear:loss}
 \begin{aligned}
 \lambda_{\rm lin}\varphi^p-P(\varphi-1)
 &\geq \lambda_{\rm lin}\rho(1-z/2)d^{-m-2}-Pg\\
 &=(-\Delta-P)g+E_g-\tfrac12\lambda_{\rm lin}\rho d^{-m-2}z .
 \end{aligned}
\end{equation}
Green's formula gives $\int_M f(-\Delta-P)g=\int_\Sigma(g\bd f-f\bd g)$
since $(-\Delta-P)f=0$. Substitution in the formula for
$\mathcal D_t(f)/k$ proves the claim.
\end{proof}

What trace should we prescribe for $f$? From now on we take
$\rho=|\Psi|^2$ and $X_i=\ip{\cl_i\Psi}{\chi}$ for the spinors
with the ordinary spectral condition. We use the harmonic
$b=1+(v-1)/\kappa$, so $\Delta z=0$. We first remove
$\bd g$, since we have no estimate for $\bd s$. Set
$J=ds/2-X$ and $L_0=X\cdot ds-2s\rho$. Taking the divergence
of $dQ=2Q'(X+J)$ and using $\divg X=n\rho$ gives
$E_Q=2\divg(Q'J)+2Q''L_0$. Thus for smooth $U$,
\begin{equation}\label{cmp:radial}
 \int_M UE_Q-\int_\Sigma U\bd Q
 =-2\int_\Sigma UQ'X_N
   +2\int_M\big(UQ''L_0-Q'J\cdot dU\big).
\end{equation}
Taking $U=f$, $Q=g$ leaves $g\bd f$. Recall the solution
$F=(d-ts)D/c$ of the linearized equation in Lemma~\ref{zero}.
We have $F(1)=1$, $F'=-tD/(2c)-ntF/(4d)$, and a second
differentiation gives $-2nF'-4sF''=p\lambda_{\rm lin} d^{-2}F$.
Hence $-\Delta F=P_0F-E_F$ on $M$.
To keep the weight $b$, write $u=f-F-z/2$. The term
$g\bd u$ in $g\bd f$ gives a positive Dirichlet integral
if we prescribe $u=\alpha g$ on $\Sigma$ for $\alpha>0$.
Indeed, since $\Delta z=0$,
\begin{align*}
 \tfrac1m\int_\Sigma g\bd u
 &=\frac1{m\alpha}\int_M(|du|^2+u\Delta u),\\
 -\Delta u&=E_F+P(u+z/2)+(P-P_0)F .
\end{align*}
Before division by $m$, the terms in $\bd F,E_F$ give
$-\alpha^{-1}(\int_M uE_F-\int_\Sigma u\bd F)$.
Applying \eqref{cmp:radial} again, the coefficient of $J\cdot du$
becomes $2(F'-\alpha g')/(m\alpha)$. To cancel $-nt/4$ in
$F'(1)$ against $\alpha g'(1)=-\alpha mt/2$ we choose
$\alpha=(m+1)/m$. Thus $R=F+\alpha g$ gives the trace
$f|_\Sigma=R+z/2$, $1/(m\alpha)=2/n$, and
\[
 F'-\alpha g'=-\tfrac{tD}{2c}-\tfrac{nt}{4d}(F-d^{-m}),
 \qquad F-d^{-m}=\frac{t(d-s)D}{c}.
\]

It remains to account for the errors. We separate the terms in
$u,z$ from those involving the error in the squared distance,
since only the latter depend on our choice of $s$ through $ds$.
The terms of degree at least two in $u,z$ from $u\Delta u$
and $fz$ give
\begin{equation}\label{large:termsI}
 \mathcal I=-\int_M\left\{\tfrac{u}{m+1}
     [P(u+z/2)+(P-P_0)F]
      +\frac{na^2}4\rho d^{-m-2}z(u+z/2)\right\},
\end{equation}
where $P-P_0=-P_0z/2$. Substituting $df=F'ds+du+dz/2$
in \eqref{cmp:radial} leaves the following interior terms
containing $u$ or $z$ and a radial error,
\[
 \tfrac4n\big\{(F'-\alpha g')J\cdot du-(F''-\alpha g'')uL_0\big\}
 +\tfrac1m(g''zL_0-g'J\cdot dz).
\]
The remaining terms are
$\tfrac2m(Fg''L_0-g'F'J\cdot ds)-\tfrac{na^2}4 F\rho d^{-m-2}z$.
Here $ds$ does not vanish on the ball. Estimating $J\cdot ds$
directly would give only one power of $e$. To gain the second,
compare $s$ with $\widehat s=|\chi|^2$. Put $w=\widehat s-s$,
$D_\perp=\rho\widehat s-|X|^2\geq0$ and $D_0=D_\perp+|J|^2$.
Then $ds=2X+2J$ gives $L_0=2\rho w+J\cdot ds-2D_0$, while
$dw=2(\widehat J-J)$.
The coefficient of $J\cdot ds$ reduces to
$2(Fg''-g'F')/m=nt^2 FD/(4d)+tDF'=-t^2D^2/(2c)$.
Put $B=D^2/c$ and $H_3=t^2B/2$. Since $4g''/m=nt^2d^{-m-2}/2$,
the three terms become
\[
 -\frac{4Fg''}m D_0-H_3J\cdot ds
   +\left(\frac{t^2}2w-\frac{a^2}4z\right)nF\rho d^{-m-2}.
\]

Since $B'=-ntB/(2d)$,
$\divg(BX)=(nB+2sB')\rho+B'L_0=nF\rho d^{-m-2}+B'L_0$.
Integrating by parts in $w$ leaves
$-H_3(X\cdot dw+J\cdot ds)=H_3(J\cdot dw-\widehat J\cdot ds)$.
The first product is quadratic. The second can now be integrated
by parts since $\divg\widehat J=|T|^2$. In fact, for
$G_1(s)=\int_1^sB(y)\,dy$,
$\int_M B\widehat J\cdot ds=\int_\Sigma G_1\widehat J_N-\int_M G_1|T|^2$.
We keep this term intact until we have chosen $s$.
In the $z$ term, $BX=dG_1/2-BJ$ and $\Delta z=0$ give
$\int_M BX\cdot dz=\tfrac12\int_\Sigma G_1\bd z-\int_M BJ\cdot dz$.
Adding $g\bd z/(2m)$ and $-g'J\cdot dz/m$ gives coefficients
$H_2=g/(2m)+a^2G_1/8$ and $-2H_2'$ of $\bd z$ and $J\cdot dz$.
Including the term $(-H_3'w+a^2 B'z/4)L_0$ from $\divg(BX)$,
we collect the radial errors as
\begin{equation}\label{large:radials}
\begin{aligned}
 \mathcal J&=\int_M\left\{
 \tfrac4n(F'-\alpha g')J\cdot du-2H_2'J\cdot dz
 -\frac{4Fg''}mD_0+H_3(J\cdot dw-\widehat J\cdot ds)\right\},\\
 \mathcal L&=\int_M\left\{
   -\tfrac4n(F''-\alpha g'')u+2H_2''z-H_3'w\right\}L_0 .
\end{aligned}
\end{equation}
The fluxes from \eqref{cmp:radial} and $\divg(BX)$ cancel
$-tf$ on the ball. We therefore combine them as
\begin{equation}\label{large:flux}
 \mathcal F=\int_\Sigma
 \left\{\left(tDf+\frac{2gF'}m+H_3w-\frac{a^2}4Bz\right)X_N-tf\right\}.
\end{equation}

\begin{proposition}[The scalar comparison]\label{cmp:main}
On the scalar-flat filling $h=WG$ take the spinors $\Psi,\chi$
of Section~\ref{sec:affine} with the ordinary spectral condition.
Assume the hypotheses of Lemma~\ref{cmp:scalar} with
$\rho=|\Psi|^2$ and harmonic $b$, so $z=2(b-1)$ is harmonic.
For smooth $s$ with $d=1+t(s-1)/2>0$
set $g=d^{-m}-1$, $F=(d-ts)d^{-m-1}/c$ and $\alpha=(m+1)/m$.
Suppose $f>0$ satisfies
\[
 -\Delta f=p\lambda_{\rm lin}\rho(2-b)d^{-2}f,\qquad
 f|_\Sigma=F+\alpha g+z/2.
\]
Then $u=f-F-z/2$ satisfies the following estimate, with
$H_2=g/(2m)+\tfrac{a^2}{8c}\int_1^s d(y)^{-n}\,dy$, the interior
terms \eqref{large:termsI}, \eqref{large:radials} and the
boundary term \eqref{large:flux}.
\begin{equation}\label{linear:identity}
 \tfrac2n\int_M|du|^2+
 \left(\tfrac1k\int_\Sigma(k-H) f+\int_\Sigma H_2\bd z+\mathcal F\right)
 \leq \tfrac1k\mathcal D_t(f)-\mathcal I-\mathcal J-\mathcal L .
\end{equation}
\end{proposition}

\begin{proof}
In \eqref{hd:start} use \eqref{cmp:radial} for $g$ and then for
$F$ as above. The trace $u=\alpha g$ gives $2\int_M|du|^2/n$.
The fluxes contribute $\mathcal F+\int_\Sigma H_2\bd z$,
including the term $-t\int_\Sigma f$. Moving the three remaining
interior terms to the right gives \eqref{linear:identity}.
\end{proof}

\subsection{Variational construction of the squared radial function}\label{sec:trial}

In $n\mathcal J$ the coefficient of $-|ds/2-X|^2$ is
$4nFg''/m=q^2FD/(2d)$. At $s=0$ it tends to
$q^2\exp(q/2)/2$ as $n\to\infty$ with $q$ fixed.
We estimate this term by the spinor energy. On the ball
$K=\sum_j|Y_j|^2=|x|^2$ satisfies $dK/2=X$ and $K|_\Sigma=1$.
On $M$ the negative modes of the $Y_j$ are unknown. We measure
the two errors together by
\begin{equation}\label{large:distance}
 \mathcal R(s_0)=\int_M|\tfrac12 ds_0-X|^2+\tfrac14\|s_0-1\|_*^2 .
\end{equation}
We shall use $K$ to bound the minimum. The minimizing function
will then enter the scalar curvature comparison. The estimate below
is uniform over the fillings in its statement. Its parameter
$\varepsilon$ measures the dimensional error and the pointwise
boundary deficit; it contains no norm of the interior metric.

\begin{theorem}[The spinorial squared distance]\label{maintrial}
Let $(M^n,h)$ be smooth, compact, connected and spin with unit
round boundary, $n\geq3$, $R_h\geq0$, $H_h\geq0$. Take the
solutions of
\[
 D_h\Psi=0,\quad \Pi_+\Psi|_\Sigma=\Phi,\qquad
 D_h\chi=-n\Psi,\quad \Pi_+\chi|_\Sigma=0,
\]
where $\Phi$ is the trace of the Euclidean parallel frame.
Put $X_i=\ip{\cl_i\Psi}{\chi}$, $\eta=\Psi|_\Sigma-\Phi$,
\[
 \varepsilon=\tfrac1n+\frac{\|(k-H_h)_+\|_\infty}{k},\qquad
 E_0=\int_M|\nabla\Psi|^2+\|\eta\|_*^2 .
\]
Here $\|\cdot\|_*^2$ denotes the Dirichlet energy of the decaying
harmonic extension to the Euclidean exterior $E$.
For $\mathcal R$ in \eqref{large:distance} there are absolute constants $C_0,C$ such that
\begin{equation}\label{trial:main}
 \inf_{s_0\in H^1(M)}\mathcal R(s_0)
       \leq(C_0+C\sqrt{\varepsilon})E_0,\qquad
 C_0\left(\tfrac34\right)^2\exp(3/8)<1 .
\end{equation}
\end{theorem}

For $H_h\geq k(1-t)$ we have $\varepsilon\leq(1+q)/n$, so
at $q=3/4$ the strict inequality persists with $C_0+C\sqrt\varepsilon$
for large $n$. To find $C_0$ we first compute the error for $K$.
A mixed term will tell us what to subtract from $K$.

For this purpose solve $D_hY_j=\Psi C_j$ with
$\Pi_+Y_j|_\Sigma=\Pi_+(x_j\Phi)$ and write
$\delta_j=Y_j|_\Sigma-x_j\Phi$. In \eqref{YReilly} the curvature
terms give $\mathcal C(K)$ with
$\mathcal C(f)=\tfrac12\int_\Sigma(k-H)f-\tfrac14\int_M R_h f$.
Since $k-H$ can change sign, use \eqref{eq:schlic},
\eqref{boundary:normal} and \eqref{lem:exterior},
\[
 \Delta\rho=2|\nabla\Psi|^2+\tfrac12 R_h\rho,\qquad
 \bd\rho=(k-H)\rho-2\ip{\mathcal N\eta}{\Psi}.
\]
Testing with $P/2$ for real Lipschitz $P$ and using $(\eta,\Phi)_*=0$ gives
\begin{equation}\label{trial:curvature}
 \mathcal C(\rho P)=
 \int_M\left(P|\nabla\Psi|^2+\tfrac12 d\rho\cdot dP\right)
                        +(\eta,P\Psi-\Phi)_* .
\end{equation}
We would like to use $P=K/\rho$ and compare $\nabla Y_j$ with
$\theta_j\Psi/\rho$. Both quotients require care near the zeros of $\Psi$.

Take $t=\|(k-H)_+\|_\infty/k\leq1$ in \eqref{maxim}.
For $\Psi$ the source is $k\Phi$ and the denominator divided by $k$
is $1-t+\sqrt{1-1/k}=2+O(\varepsilon)\geq1/\sqrt2$.
Thus $|\Psi|,|\chi|,\sqrt K\leq1+C\varepsilon$ by Lemma~\ref{aff:maximum}
and the estimates following it. By \eqref{trial:curvature} with
$P=1$ and \eqref{poin},
\begin{align}
 E_0+\tfrac14\int_M R_h\rho
 &=\tfrac12\int_\Sigma(k-H)\rho
 \leq(\tfrac12+C\varepsilon)\int_\Sigma(k-H)_+,\label{trial:boundary}\\
 n\|\sqrt\rho P\|_2
 &\leq C\big(\|dP\|_2+\sqrt n\|P\|_\Sigma\big)
          \qquad(P\in H^1(M)).\label{as:poin}
\end{align}
Apply \eqref{as:poin} to $1-\rho$, using
$|d\rho|\leq2\sqrt\rho|\nabla\Psi|$ and
$\sqrt n\|\rho-1\|_\Sigma\leq C\|\rho-1\|_*\leq C'\|\eta\|_*$
by $\mathcal N\geq n-2$ and \eqref{aff:Ktrace}. We obtain
\begin{equation}\label{trial:rho}
 \|d\rho\|_2+\|\rho-1\|_*+n\|\sqrt\rho(1-\rho)\|_2
 \leq C\sqrt{E_0}.
\end{equation}

Choose $\delta=1-\min\{1/2,\sqrt\varepsilon\}$. Then
$\delta^{-1}=1+O(\sqrt\varepsilon)$ and \eqref{trial:rho} gives
\begin{equation}\label{trial:small}
 \|\sqrt\rho\|_{L^2(M\cap\{\rho<\delta\})}
 \leq\frac{C\sqrt{E_0}}{n(1-\delta)}\leq C'\sqrt{\varepsilon E_0}.
\end{equation}
This controls $\sqrt\rho$ on the exceptional set, though
$|\nabla\Psi|^2$ could still carry the entire energy there.

With $\rho=|\Psi|^2$ and $\delta$ as above use the fields
\begin{equation}\label{large:subtract}
 \theta_j(A)=\ip{\cl(A)\Psi}{\Psi C_j},\quad
 \beta=1/\max(\rho,\delta),\quad \zeta=\rho\beta,\quad
 Z_j=\beta\theta_j\Psi,\quad D_j=\nabla Y_j-Z_j .
\end{equation}
Continuity of $Z_j$ precludes an interface term in its divergence.
Let $d_*^2=\sum_j\|D_j\|_2^2$ and $B_*=\sum_j\|\delta_j\|_*^2$.
The term $p_*^2$ measures the loss in projecting onto the span of the $\Psi C_j$.
\begin{equation}\label{large:errors}
 D_*^2=d_*^2+B_*+p_*^2,\qquad
 p_*^2=\int_M\Big(n\rho-\sum_j|Z_j|^2\Big),\qquad
 U_0=\sum_j\ip{D_j}{Y_j}.
\end{equation}
Thus $dK/2=U_0+\sum_j\ip{Z_j}{Y_j}$ and
$|U_0|^2\leq K\sum_j|D_j|^2$.

We extend only the errors so that $K=1$ on $E$ when they vanish.

\begin{lemma}[Extension of the sum of squares]\label{trial:ext}
In the setting of Theorem~\ref{maintrial}, let $Y_j$ solve
\eqref{aps:Y}. Extend $\delta_j=Y_j|_\Sigma-x_j\Phi$ to $E$ by the decaying harmonic
extension $\widetilde\delta_j$. With $R=|x|$ and $\nu=x/R$ set
\[
 Y_j=\nu_j\Phi_0+\widetilde\delta_j,\quad
 D_j=\nabla^{\rm E}\widetilde\delta_j,\quad
 K=\sum_j|Y_j|^2,\quad U_0=\sum_j\ip{D_j}{Y_j}.
\]
Then $K,|\Psi|^2\leq1+C\varepsilon$ on $E$ and
\[
 \|\tfrac12dK-U_0\|_{L^2(E)}\leq \frac{2\sqrt{B_*}}{n-2},
 \qquad B_*=\sum_j\int_E|D_j|^2=\sum_j\|\delta_j\|_*^2 .
\]
\end{lemma}
\begin{proof}
Apply the maximum principle to $\Psi$ and to the length of the
harmonic tuple $(Y_j-(1-R^{-k})\nu_j\Phi_0)_j$, since
$R^{-k}\nu_j$ is harmonic. Comparison with $(1+C\varepsilon)R^{1-k}$
gives $\sqrt K\leq1+(R-1)R^{-k}+C\varepsilon\leq1+C'\varepsilon$.
Since $\sum_j\nu_jd\nu_j=0$ and $\|d\nu\|_{\rm op}=1/R$,
$|\tfrac12dK-U_0|=|\sum_j\ip{\Phi_0}{\widetilde\delta_j}d\nu_j|
\leq|\widetilde\delta|/R$. Integrating
$\divg(x|\widetilde\delta|^2/R^2)$ over $E$ gives
$(n-2)\|\widetilde\delta/R\|_{L^2(E)}\leq2\sqrt{B_*}$
by Cauchy--Schwarz. The inner flux is nonpositive and the
flux at infinity vanishes.
\end{proof}

With these extensions,
$\int_{M\cup E}\sum_j|D_j|^2=D_*^2-p_*^2$ and
$\int_{M\cup E}|\nabla\Psi|^2=E_0$. We first estimate the error
for $K$ itself. Keeping the mixed term with $d\rho$ will tell us
how to improve this choice of squared distance.

\begin{proposition}[The error in the squared radius]\label{trial:aff}
Assume the hypotheses of Theorem~\ref{maintrial}. Let
$K=\sum_j|Y_j|^2$, $\rho=|\Psi|^2$ and
$\delta=1-\min\{1/2,\sqrt\varepsilon\}$. Use the fields
\eqref{large:subtract}--\eqref{large:errors} on $M$ and
the extensions of Lemma~\ref{trial:ext} on $E$.
Then $D_*^2\leq CE_0$ and
\begin{equation}\label{trial:gradient}
 \|\tfrac12dK-X-U_0\|_{L^2(M)}+\|\tfrac12dK-U_0\|_{L^2(E)}
                \leq C\sqrt{\varepsilon E_0}.
\end{equation}

More precisely, let $P=P(\rho,K)$ equal $K/\rho$ on
$\rho\geq\delta$ and satisfy $0\leq\rho P\leq K$ below the cutoff. On a rectangle containing
the range of $(\rho,K)$ and $(1,1)$ assume $P$ continuous and
piecewise $C^1$ with bounded $C^1$ norms up to the cutoff.
Then, with $C$ depending only on these bounds,
\begin{equation}\label{as:aff}
 D_*^2\leq\int_{M\cup E}\left(P|\nabla\Psi|^2+
        \tfrac12P_\rho|d\rho|^2+P_K U_0\cdot d\rho\right)
             +C\sqrt\varepsilon E_0 .
\end{equation}
\end{proposition}

\begin{proof}
Adding $p_*^2$ to $d_*^2$ replaces $\sum_j\int_M|Z_j|^2$ by $nV_0$.
Writing the two curvature terms in \eqref{aff:volume} as
$\mathcal C(K)$ gives
\begin{equation}\label{trial:afterflux}
 D_*^2=2\sum_j\int_M\ip{\divg Z_j}{Y_j}-2R_1+\mathcal C(K).
\end{equation}

On $\Sigma$, $u=|\Psi|$ satisfies
$1-\zeta=(1-u^2/\delta)_+\leq(1-u)^2/(1-\delta)\leq|\eta|^2/(1-\delta)$,
since $\delta(1-u)^2-(1-\delta)(\delta-u^2)=(u-\delta)^2$.
As $u\leq1$ where $\zeta<1$, \eqref{aff:flux} with $L=1/(1-\delta)$ gives
\[
 |R_1|\leq C\left(\frac{E_0}{k(1-\delta)}
       +\frac{\sqrt{E_0 B_*}}{k\sqrt{1-\delta}}\right)
 \leq C'\sqrt\varepsilon(E_0+\sqrt{E_0}D_*).
\]
As $0\leq K-\rho P\leq C(\delta-\rho)_+$ by continuity and
the derivative bound, $R_h\geq0$, $k-H\leq k\varepsilon$ and
$k\|\eta\|_\Sigma^2\leq E_0$ give
\[
 \mathcal C(K)-\mathcal C(\rho P)
 \leq Ck\varepsilon\int_\Sigma(\delta-\rho)_+
 \leq\frac{C\varepsilon E_0}{1-\delta}\leq C'\sqrt\varepsilon E_0 .
\]

Since $P(1,1)=1$, harmonicity of $\Psi$ on $E$ allows us to
compute $(\eta,P\Psi-\Phi)_*$ using the extension $P\Psi-\Phi_0$.
Thus \eqref{trial:curvature} gives
\[
 \mathcal C(\rho P)=\int_{M\cup E}
  \big(P|\nabla\Psi|^2+\tfrac12d\rho\cdot(P_\rho d\rho+P_KdK)\big).
\]
Replacing $dK/2$ by $U_0$ costs $C\sqrt{E_0 B_*}/(n-2)$ on $E$
by Lemma~\ref{trial:ext}. On $M$ the difference cancels a term
in $\divg Z_j$. Write $Y_j=y_j\Psi+Y_j^\perp$, where
$y_j=\ip{\Psi}{Y_j}/\rho$ for $\rho>0$ and $y_j=0$ otherwise.
Since $\ip{\Psi}{Y_j^\perp}=0$, we have
$dK/2-U_0=\zeta\sum_j y_j\theta_j$. Using $\divg\theta_j=0$
and $2\ip{\nabla\Psi}{\Psi}=d\rho$ we get
\begin{equation}\label{trial:interior}
\begin{aligned}
 &2\sum_j\ip{\divg Z_j}{Y_j}
       +P_K(\tfrac12dK-U_0)\cdot d\rho\\
 &\quad=(\beta+2\rho\beta'+\zeta P_K)
                 \sum_jy_j\theta_j\cdot d\rho
        +2\beta\sum_j\ip{\nabla_{\theta_j^\sharp}\Psi}{Y_j^\perp}.
\end{aligned}
\end{equation}
The coefficient in parentheses vanishes above the cutoff
and $d\rho=0$ almost everywhere on $\{\rho=\delta\}$. Below it,
$|\sum_jy_j\theta_j|\leq\rho|y|\leq\sqrt{\rho K}$, so the first term
has integral bounded by $C\sqrt\varepsilon E_0$ by
\eqref{trial:rho} and \eqref{trial:small}.

For the last term use $\mathcal V_j=\Psi\wedge Y_j$.
Since $\Psi\wedge Z_j=0$, \eqref{aff:wedge} gives
$n\|\sqrt\rho\,\mathcal V\|_2\leq C(\sqrt{E_0}+D_*)$.
By $\|\theta\|_{\rm op}\leq\rho$, $\beta\leq2$ and
$|\mathcal V|=\sqrt\rho|Y^\perp|$ the term is at most
$4\sqrt\rho|\nabla\Psi||\mathcal V|$ in absolute value,
with integral at most $C\sqrt{E_0}(\sqrt{E_0}+D_*)/n$.

This proves \eqref{as:aff} with error
$C\sqrt\varepsilon(E_0+\sqrt{E_0}D_*)$. First take $P=\beta K$.
As $\|U_0\|_{L^2(M\cup E)}\leq CD_*$ and
$\|d\rho\|_{L^2(M\cup E)}\leq C\sqrt{E_0}$, we get
$D_*^2\leq C(E_0+\sqrt{E_0}D_*)$. Hence $D_*\leq C'\sqrt{E_0}$
and \eqref{as:aff} follows for every admissible $P$.

On $\rho\geq\delta$, $y_j\Psi$ contributes $y_j\theta_j$ to both
$X$ and $dK/2-U_0$. Hence $(dK/2-X-U_0)_i=-\ip{\cl_i\Psi}{\sum_jY_j^\perp C_j}$.
By orthogonality of the $\cl_i\Psi$ the error is at most
$\sqrt{n\rho}\,|Y^\perp|=\sqrt n\,|\mathcal V|$. Since
$\rho\geq1/2$ here, our estimate for $\mathcal V$ bounds the
$L^2$ norm by $C\sqrt{E_0/n}$. Where $\rho<\delta$, both
$|X|$ and $|dK/2-U_0|$ are bounded by $C\sqrt\rho$.
Using \eqref{trial:small} there and Lemma~\ref{trial:ext} on $E$
proves \eqref{trial:gradient}.
\end{proof}

By the exterior Dirichlet principle
and \eqref{trial:gradient},
$\mathcal R(K)^{1/2}\leq\|U_0\|_{L^2(M\cup E)}+C\sqrt{\varepsilon E_0}$.
The bound $\|U_0\|_{L^2(M\cup E)}^2\leq(1+C\varepsilon)(D_*^2-p_*^2)$
gives $\mathcal R(K)\leq CE_0$. Hence we need only consider small
$\varepsilon$, when $\delta=1-\sqrt\varepsilon$ and $K\leq2$.

Above the cutoff, \eqref{as:aff} contains $U_0\cdot d\log\rho$.
The square of $U_0-\tfrac12d\log\rho$ cancels this term. Put
$s_0=K-\mathcal G(\rho)$, where $\mathcal G(1)=0$ and
$\gamma_0=\mathcal G'$ equals $1/\rho$ above $\delta$ with bounded
continuation below. Using $s_0-1$ as exterior competitor,
\eqref{trial:gradient} and $\|U_0\|_2+\|d\rho\|_2\leq C\sqrt{E_0}$
on $M\cup E$ give
\[
 \mathcal R(s_0)\leq\int_{M\cup E}|U_0-\tfrac12\gamma_0d\rho|^2
                                      +C\sqrt\varepsilon E_0 .
\]
Add and subtract $\int_{M\cup E}\sum_j|D_j|^2=D_*^2-p_*^2$
and apply \eqref{as:aff} to $D_*^2$. We obtain
\begin{equation}\label{as:both}
\begin{aligned}
 \mathcal R(s_0)+p_*^2
 &\leq\int_{M\cup E}\big\{P|\nabla\Psi|^2+
       (\tfrac12P_\rho+\tfrac14\gamma_0^2)|d\rho|^2\\
 &\qquad +(P_K-\gamma_0)U_0\cdot d\rho+
             |U_0|^2-\textstyle\sum_j|D_j|^2\big\}
                   +C\sqrt\varepsilon E_0 .
\end{aligned}
\end{equation}

First suppose $K\leq1$. Above the cutoff $P_K=\gamma_0=1/\rho$
and the last line of the integrand is nonpositive. What remains is
\[
 \frac K\rho|\nabla\Psi|^2+\frac{1-2K}{4\rho^2}|d\rho|^2
 \leq\frac{\max(K,1-K)}{\rho}|\nabla\Psi|^2
 \leq\frac1\delta|\nabla\Psi|^2 .
\]
Here $0\leq|d\rho|^2\leq4\rho|\nabla\Psi|^2$.

Below $\delta$ the constant continuation $P=K/\delta$,
$\gamma_0=1/\delta$ gives $(1+\rho/\delta)|\nabla\Psi|^2/\delta$
at $K=1$. This nearly doubles the bound, and \eqref{trial:small}
gives no control of the energy there. For $K<1$ we can use
$|U_0|^2\leq K\sum_j|D_j|^2$ to absorb a mixed term proportional
to $1-K$. Thus, writing $x=\rho/\delta$, we take
\[
 \delta\gamma_0=a_1(x),\qquad
 \delta P=K a_1(x)+K(2-K)b_1(x),\qquad
 a_1(1)=1,\quad b_1(1)=0 .
\]
The last two conditions give continuity at the cutoff. Since
$P_K-\gamma_0=2(1-K)b_1/\delta$, completing the square gives
\[
 (P_K-\gamma_0)U_0\cdot d\rho+|U_0|^2-\sum_j|D_j|^2
       \leq K(1-K)b_1^2|d\rho|^2/\delta^2 .
\]
The bound is affine in $|d\rho|^2$, so we check its two
endpoints. At $K=1$ the coefficients of $|\nabla\Psi|^2/\delta$
are $a_1+b_1$ and $a_1+b_1+2x(a_1+b_1)'+xa_1^2$.
Setting the latter equal to $C_0$ gives
$(\sqrt x(a_1+b_1))'=(C_0-xa_1^2)/(2\sqrt x)$.
Integrating from zero to $x$ with the substitution $xy^2$ and
using $a_1(1)+b_1(1)=1$ yields the formulas below.

For $0\leq K\leq1$ and $a_1,b_1\geq0$ the first coefficient
is $\delta P\leq a_1+b_1\leq C_0$. Substituting
$\delta P=K(2-K)(a_1+b_1)-K(1-K)a_1$, the second becomes
\[
 C_0-(1-K)^2(C_0-xa_1^2)-K(1-K)(a_1+2xa_1'-4xb_1^2).
\]
The lemma bounds this by $C_0$ and ensures $\rho P\leq K$.

\begin{lemma}[Choice of the correction below the cutoff]\label{trial:coeff}
For $B_i^d(x)=\binom di x^i(1-x)^{d-i}$ take
\[
 a_1=\tfrac13 B_1^6+\tfrac59 B_2^6+\tfrac19 B_3^6+B_4^6+B_5^6+B_6^6 .
\]
Then $0\leq a_1\leq1$ on $[0,1]$ and $a_1(1)=1$. Putting
\[
 I(x)=\int_0^1xy^2a_1(xy^2)^2\,dy,\qquad
 C_0=1+I(1),\qquad b_1(x)=C_0-I(x)-a_1(x),
\]
we have $C_0<6/5$ and, for $0\leq x\leq1$,
\[
 b_1(x)\geq0,\qquad x(a_1+2b_1)\leq1,\qquad
                 a_1+2xa_1'\geq4xb_1^2 .
\]
In particular $C_0(3/4)^2\exp(3/8)<1$.
\end{lemma}
\begin{proof}
If $a_1(0)=0$, divide the last inequality by $x$ and let
$x\downarrow0$. This requires $3a_1'(0)\geq4C_0^2$, excluding $a_1=x$ despite its
small $I(1)=1/7$. At one, $x(a_1+2b_1)$ reaches its maximum,
so its derivative $I(1)-a_1'(1)$ is nonnegative. This motivates
the choice of the first and last Bernstein coefficients.
They give $0\leq a_1\leq1$, $a_1'(0)=2$ and
$1-a_1=O((1-x)^3)$ at one. For $a_1=\sum_i p_i x^i$ we obtain
\[
 I(x)=\sum_{i,j}\frac{p_i p_j x^{i+j+1}}{2i+2j+3},
 \qquad I(1)=\frac{4196725549}{23916867975}<\frac15 .
\]
We keep the exact value of $I(1)$ for use in Lemma~\ref{lim:matrix}.
For $r_0=3/16$ the ratios in $\exp(r_0)$ from the quadratic term
on are at most $r_0/3$. Thus $\exp(r_0)<1+U_*$ with
$U_*=r_0+r_0^2/(2(1-r_0/3))$
and $C_0(3/4)^2\exp(3/8)<\tfrac65(3/4)^2(1+U_*)^2<1$.

To verify the three remaining inequalities, first divide out
the zeros at the endpoints. The resulting polynomials
\[
 \frac{b_1}{1-x},\qquad\frac{1-x(a_1+2b_1)}{1-x},\qquad
 \frac{a_1+2xa_1'-4xb_1^2}{x}
\]
have degrees $12,13,26$. On each quarter, write
$f((h+t)/4)=\sum_i f_i t^i$ for $h=0,1,2,3$.
For degree $d$, expanding $t^i(t+(1-t))^{d-i}$ gives the
coefficient $\sum_{i=0}^j\binom ji f_i/\binom di$ of $B_j^d$.
The coefficients of the three quotients are bounded below by
$2/5$, $1/400$ and $1/16$, respectively. Since the basis functions
are nonnegative and sum to one, the bounds hold for the quotients.
\end{proof}

\begin{proof}[Proof of Theorem~\ref{maintrial}]
Take $a_1,b_1$ from Lemma~\ref{trial:coeff} and integrate
$\gamma_0$ from $1$ to $\rho$ to obtain $\mathcal G$. Below
the cutoff $\rho P=Kx(a_1+(2-K)b_1)$ lies between zero and $K$
for $0\leq K\leq2$. The derivatives are uniformly bounded
since $\delta\geq1/2$. Thus Proposition~\ref{trial:aff} applies.
As $xa_1^2\leq1\leq C_0$, the two endpoint estimates above
bound the integrand of \eqref{as:both} by
$C_0|\nabla\Psi|^2/\delta$ for $K\leq1$.

Finally, for $1<K\leq1+C\varepsilon$,
$|U_0|^2-\sum_j|D_j|^2\leq C\varepsilon\sum_j|D_j|^2$.
In the other terms of \eqref{as:both} replace the coefficients
by their values at $K=1$, where the mixed term vanishes.
They change by $O(\varepsilon)$, so the total error in the
integral is $O(\varepsilon)(E_0+D_*^2)$. Consequently
$\mathcal R(s_0)+p_*^2\leq(C_0/\delta+C\sqrt\varepsilon)E_0$.
Now $\delta^{-1}=1+O(\sqrt\varepsilon)$ gives \eqref{trial:main}.
For $\varepsilon$ bounded away from zero use $\mathcal R(K)\leq CE_0$.
\end{proof}

To control $\rho|\chi|^2-|X|^2$ we need to estimate
$\nabla_i\chi-\cl_i\Psi$. Cauchy--Schwarz on $\sum_jD_j C_j$
loses $\sqrt n$. Replacing $Y_j$ by a multiple of $\Psi$ allows
us to use the orthogonality of the $\Psi C_j$.

\begin{lemma}[A comparison spinor for the position vector]\label{trial:comparison}
Under the hypotheses of Theorem~\ref{maintrial} take
$D_hY_j=\Psi C_j$, $\Pi_+(Y_j|_\Sigma)=\Pi_+(x_j\Phi)$.
Set $\rho=|\Psi|^2$, $\xi=\cl_N\Phi$,
$U_j=\ip{\Psi}{Y_j}$ and $F_0=(2\rho-1)_+\sum_j U_j\Psi C_j$.
Then, with $(\cl\Psi)_i=\cl_i\Psi$,
\begin{equation}\label{trial:F}
 \|\nabla F_0-\cl\Psi\|_2+\|F_0-\xi\|_*\leq C\sqrt{E_0}.
\end{equation}
\end{lemma}
\begin{proof}
We have $dU_j=\ip{\nabla\Psi}{Y_j}+\ip{\Psi}{D_j}+\rho\beta\theta_j$.
The first two terms have squared sum bounded by
$2K|\nabla\Psi|^2+2\rho\sum_j|D_j|^2$. As
$\|\sum_j u_j C_j\|_{\rm op}=|u|$ and $|U|\leq\sqrt{\rho K}$,
their contribution and the derivative of $(2\rho-1)_+\Psi$
cost $C(\sqrt{E_0}+D_*)$ in $L^2$.
The remaining term is $\rho(2\rho-1)_+\sum_j Z_j C_j$.
By orthogonality $|\sum_j Z_j C_j|^2=\sum_j|Z_j|^2\leq n\rho$.
Replacing its prefactor by one costs at most
$C\sqrt n\|\sqrt\rho(1-\rho)\|_2\leq C'\sqrt{E_0/n}$ by
\eqref{trial:rho}. The remaining squared error integrates to at most $p_*^2$, since
\[
 \left|\cl\Psi-\sum_j Z_j C_j\right|^2
   =n\rho-(2\beta-\rho\beta^2)\sum_j|\theta_j|^2
   \leq n\rho-\sum_j|Z_j|^2
\]
by $\rho\beta\leq1$. Now apply Proposition~\ref{trial:aff}.

On $\Sigma$ we have
\[
 F_0-\xi=(2\rho-1)_+\sum_j\ip{\Psi}{\delta_j}\Psi C_j+
 \big((2\rho-1)_+\ip{\Psi}{\Phi}\Psi-\Phi\big)\sum_jx_j C_j .
\]
In the frame $\Phi$, the first term and the parenthesis are
uniformly Lipschitz in $(\eta,(\delta_j)_j)$ and vanish at zero.
Lemma~\ref{lem:exterior-norm} bounds their exterior norms by
$C(\|\eta\|_*+\sqrt{B_*})$. Multiplication by $\sum_j x_j C_j$
adds at most the $L^2$ norm, since
$\|\sum_j(x_j-y_j)C_j\|_{\rm op}=|x-y|$ and
$\omega^{-1}\int_\Sigma|x-y|^{2-n}\,dy=1$.
\end{proof}

For $\rho>0$, $|X|^2/\rho$ is the squared length of the
projection of $\chi$ onto the real span of the $\cl_i\Psi$.

\begin{proposition}[The radial one-form]\label{trial:position}
Take $\Psi,\chi$ and $E_0$ as in Theorem~\ref{maintrial} on a
spin filling with $R_h,H_h\geq0$. Put $\rho=|\Psi|^2$,
$\wh s=|\chi|^2$ and $\xi=\cl_N\Phi$. Then
\begin{equation}\label{as:T}
 \|\nabla\chi-\cl\Psi\|_2+\|\chi-\xi\|_*\leq C\sqrt{E_0}.
\end{equation}
For $X_i=\ip{\cl_i\Psi}{\chi}$ and the outward unit conormal
$N^\flat$ we have
\[
 \|\nabla X-\rho h\|_2^2+n\|X-N^\flat\|_\Sigma^2
     \leq CE_0\leq C'\int_\Sigma(k-H_h)_+ .
\]
Moreover, the error in the squared length satisfies
\begin{equation}\label{as:perp}
 D_\perp:=\rho\wh s-|X|^2\geq0,\qquad n^2\int_M D_\perp\leq CE_0.
\end{equation}
\end{proposition}
\begin{proof}
Write $T_i=\nabla_i\chi-\cl_i\Psi$ and $\gamma=\chi|_\Sigma-\xi$.
We test the equation for $T$ against $G=\chi-F_0$, using the
comparison spinor in Lemma~\ref{trial:comparison}.
Since $D_h\Psi=D_h^2\chi=0$, \eqref{eq:schlic} and \eqref{boundary:normal} give
\[
 \divg T=\tfrac14 R_h\chi,\qquad
 T_N=(\A-k/2)\gamma+k\cl_N\eta+\tfrac12(k-H)\chi .
\]
Indeed subtracting $\cl_N\Psi$ from $\nabla_N\chi$ leaves
$k\cl_N\Psi$ in addition to $(\A-H/2)\chi$, and
$k\cl_N\Phi=-(\A-k/2)\xi$. Put $\mathcal T^2=\|T\|_2^2+\|\gamma\|_*^2$
and $P_G=\ip{\chi}{G}$. Integrating by parts with
$G|_\Sigma=\gamma-(F_0-\xi)$, using \eqref{lem:exterior}
and $\cl_N\eta\perp\gamma$, gives
\begin{align*}
 \mathcal T^2&=\int_M\ip{T}{\nabla F_0-\cl\Psi}
    +(\gamma,F_0-\xi)_*-k\int_\Sigma\ip{\cl_N\eta}{F_0-\xi}
    +\mathcal C(P_G)\\
 &\leq C\sqrt{E_0}(\mathcal T+\sqrt{E_0})+\mathcal C(P_G)
\end{align*}
by \eqref{trial:F} and $\mathcal N\geq n-2$.

Take $Q=P_G/\max(\rho,1/2)$. Since $F_0=0$ for $\rho\leq1/2$,
$P_G-\rho Q=(1-2\rho)_+|\chi|^2\geq0$, bounded by $C|\eta|^2$
on $\Sigma$. Thus $\mathcal C(P_G)\leq\mathcal C(\rho Q)+CE_0$
by $R_h\geq0$ and $k-H\leq k$.

By \eqref{as:poin}, the trace gap and \eqref{trial:F},
$n\|\sqrt\rho\,G\|_2\leq C(\|\nabla G\|_2+\|G\|_*)\leq C'(\mathcal T+\sqrt{E_0})$.
Bessel's inequality applied to $\ip{\cl_i\Psi}{G}$ gives
$|dP_G|\leq C(|T|+|\nabla G|)+\sqrt\rho\,|G|$. The reciprocal
cutoff contributes at most $C|d\rho|$ to $|dQ|$.
On $\Sigma$ use $P_G=\ip{\xi}{G}+\ip{\gamma}{G}$,
the multiplier estimate for $\xi$ in Lemma~\ref{trial:comparison}
and Lemma~\ref{lem:exterior-norm} for the products. Indeed,
$\Psi/\max(\rho,1/2)-\Phi$ is a bounded Lipschitz function of
$\eta$ vanishing at zero, so its exterior norm is at most
$C\|\eta\|_*$. The constant part $\Phi$ acts by multiplication.
Thus $\|dQ\|_2+\|Q\Psi\|_*\leq C(\mathcal T+\sqrt{E_0})$.
Equation~\eqref{trial:curvature} now gives
$\mathcal C(\rho Q)\leq C\sqrt{E_0}(\mathcal T+\sqrt{E_0})$,
and the same bound for $\mathcal T^2$ proves \eqref{as:T}.

To estimate $X$ differentiate in an orthonormal frame and use
$\xi=\cl_N\Phi$ on $\Sigma$. This gives
\begin{align*}
 \nabla_i X_j-\rho h_{ij}
   &=\ip{\cl_j\nabla_i\Psi}{\chi}+\ip{\cl_j\Psi}{T_i},\\
 X_j-N_j&=\ip{\cl_j\Psi}{\gamma}+\ip{\cl_j\eta}{\xi}
                                      \quad\text{on }\Sigma .
\end{align*}
Bessel's inequality in $j$ bounds the squared norms by
$2|\chi|^2|\nabla\Psi|^2+2\rho|T|^2$ and $2\rho|\gamma|^2+2|\eta|^2$,
respectively. Apply the spectral gap, \eqref{as:T} and
\eqref{trial:boundary}.

In differentiating $D_\perp$ the terms $2\rho X_i$ cancel, leaving
\[
 \nabla_i D_\perp
 =2\ip{\nabla_i\Psi}{\wh s\Psi+\cl(X)\chi}
                +2\ip{T_i}{\rho\chi-\cl(X)\Psi}.
\]
Since $\ip{\Psi}{\cl(X)\chi}=-|X|^2$, the two spinors paired
with $\nabla_i\Psi$ and $T_i$ have squared lengths $\wh sD_\perp$
and $\rho D_\perp$. Applying the identity to $\sqrt{D_\perp+\tau}$
and letting $\tau\downarrow0$ gives
$|d\sqrt{D_\perp}|\leq|\chi||\nabla\Psi|+\sqrt\rho|T|$.
On $\Sigma$ we may compare $\chi$ with $\cl_N\Psi$ in the same
span, so $D_\perp\leq\rho|\chi-\cl_N\Psi|^2
          =\rho|\gamma-\cl_N\eta|^2$. Thus \eqref{as:poin} and \eqref{as:T} give
$n\|\sqrt{\rho D_\perp}\|_2\leq C\sqrt{E_0}$. This proves
\eqref{as:perp} on $\rho\geq1/2$. On the complement use
$D_\perp\leq C\rho(1-\rho)^2$ and \eqref{trial:rho}.
\end{proof}

\subsection{The limiting comparison and its positive quadratic form}\label{sec:limit}

We return to Proposition~\ref{cmp:main}. For the collar we need
the comparison on a slightly larger sphere, before using either
curvature bound relative to the model. On a smooth compact
connected spin filling $(M^n,G)$ of the unit sphere we assume
\begin{equation}\label{large:range}
 R_G\geq0,\qquad H_G\geq k(1-1/n),\qquad
 0<q=nt\leq q_+,\qquad 3/4<q_+<1 .
\end{equation}
We choose $q_+$ independently of $n$. On bounded $s$-intervals,
expanding $\log D$ gives $D(s)=(1+q(s-1)/(2n))^{-n/2}
=\exp(q(1-s)/4)+O(q^2/n)$ through two derivatives. Thus the
coefficient of $|ds/2-X|^2$ in $n\mathcal J$ is $-q^2D^2/2$ to
leading order.

In Lemma~\ref{lem:weight} use $1/n$ as boundary parameter
independently of $t=q/n$. Take $\kappa=1+n^{-1/2}$ and
$L_v=d\log v$. Unsubscripted integrals are over $M\cup E$.
By \eqref{budget} and \eqref{pointwise},
\[
 e^2=\int_\Sigma(k-H) v,\qquad
 0\leq E_0\leq e^2,\qquad
 \int|L_v|^2=\kappa(e^2-M_0),\qquad M_0=\int_\Sigma(k-H)\geq0.
\]
With $z=2(v-1)/\kappa$, $b=1+z/2$, \eqref{vbound} gives
$0<v\leq1+C/n$, $\rho\leq v^{1/\kappa}\leq b\leq1+C/n$
and $b\geq1-1/\kappa=1/(\sqrt n+1)$. Here and below
$|o(e^2)|\leq\eps_n e^2$ with $\eps_n\to0$ uniformly in the
filling and $0<q\leq q_+$, however small $e$ may be.

Recall that $u|_\Sigma=\alpha g(s)$ with $(\alpha g)'=-qD/4$.
Thus $\|s-1\|_*$ controls the energy of $u$ on $E$. Varying the
trace of $s$ will also relate the two normal derivatives.

\begin{lemma}[The minimizing function]\label{lim:min}
Let $h$ be a scalar-flat spin filling of the unit sphere with
$H_h\geq k(1-1/n)$. For the spinors of Theorem~\ref{maintrial}
set $X_i=\ip{\cl_i\Psi}{\chi}$, $\rho=|\Psi|^2$.
For all sufficiently large $n$, the functional
$\mathcal R(s)=\|ds/2-X\|_2^2+\tfrac14\|s-1\|_*^2$
has a unique minimizer in $H^1(M)$. It is smooth,
$-C/n\leq s\leq1+C/n$, and, with $J=ds/2-X$ and $\mathcal N$
the exterior Dirichlet-to-Neumann map,
\begin{align}
 \Delta s=2n\rho,\qquad 2J_N&=-\mathcal N(s-1),\qquad
            \int_\Sigma(s-1)=0,\label{as:robin}\\
 \int_M|J|^2+\tfrac14\|s-1\|_*^2
         &\leq (C_0+O(n^{-1/2}))E_0.\label{as:J}
\end{align}
\end{lemma}
\begin{proof}
The trace Poincar\'e inequality and $\|\psi\|_*^2\geq(n-2)\|\psi\|_\Sigma^2$
give coercivity. The unique minimizer of this strictly convex
quadratic functional satisfies
\begin{equation}\label{lim:variation}
  2\int_M J\cdot d\psi=-(s-1,\psi)_*\qquad(\psi\in H^1(M)).
\end{equation}
Use $\divg X=n\rho$ and integrate by parts for the first two
equations. Taking $\psi=1$ gives the third since $\mathcal N1=n-2$.
Subtracting the zero-trace solution of $\Delta s=2n\rho$ leaves
on $\Sigma$ the sum of the two Dirichlet-to-Neumann maps.
Its principal symbol is $2|\xi|$, giving smoothness by elliptic
regularity. Theorem~\ref{maintrial} gives \eqref{as:J} since
$\varepsilon\leq2/n$.

At a maximum of a subharmonic $Q$ on $\Sigma$, both $\bd Q$
and $\Lambda Q$ are nonnegative. Thus $\mathcal N=\Lambda+k-1$
gives $(k-1)\max_M Q\leq\max_\Sigma(\bd+\mathcal N)Q$.
For $Q=s-1$ this last maximum is $2\max_\Sigma X_N\leq C$.

For the other direction take $Q=\wh s-s$, since
$\Delta Q=2|T|^2$ by \eqref{X}. The trace of $\chi$ has only
negative modes, so \eqref{boundary:normal} and \eqref{lem:exterior}
give $\nabla_N\chi=-\mathcal N\chi+(k-H)\chi/2+n\cl_N\Psi$,
hence $\bd\wh s=-2\ip{\mathcal N\chi}{\chi}+(k-H)\wh s+2nX_N$.
On the unit ball the squared length of the harmonic extension
of $\chi$ lies below the harmonic extension of $\wh s$, with
equality on the boundary. Thus $\Lambda\wh s\leq2\ip{\Lambda\chi}{\chi}$.
Subtracting $(\bd+\mathcal N)s=2X_N+k-1$ and completing the square gives
\[
 (\bd+\mathcal N)(\wh s-s)
 \leq -(k-1-k/n)\wh s+2k\sqrt{\rho\wh s}-(k-1)
 \leq C,
\]
since $k^2\sup\rho/(k-1-k/n)-(k-1)\leq C$.
Thus $s\geq\wh s-C/n\geq-C/n$.
\end{proof}

With this choice of $s$, $d>0$ and $b<2$ for large $n$.
The boundary value problem in Proposition~\ref{cmp:main} reads
\begin{equation}\label{large:fproblem}
 -\Delta f=p\lambda_{\rm lin}\rho(2-b)d^{-2}f,\qquad
 f|_\Sigma=b+F-1+\alpha g .
\end{equation}
At $s=1$ this value equals $b$. Since $F',\alpha g'\in[-Cq,0]$
and $s\leq1+C/n$, it is at least $1/(\sqrt n+1)-Cq/n>0$
on $\Sigma$. This explains the choice of $\kappa$.

By \eqref{X} we have $\Delta\wh s\geq2n\rho$ and
$P_0(2-b)\leq nq(1+C/n)\rho$. Thus $1+\sup\wh s-\wh s$ is a
positive supersolution since $\sup\wh s\leq1+C/n$ and $q_+<1$.
Dividing by this supersolution gives the maximum principle.
The homogeneous Dirichlet kernel is therefore zero. Fredholm
solvability and the positive boundary values give a unique
positive solution.
Comparison with the harmonic function $b$ gives
$|f-b|\leq Cq+\tfrac q2(1+C/n)\|f\|_\infty(\sup\wh s-\wh s)$.
The coefficient of $\|f\|_\infty$ is below $1/2$, so $f-b=O(q)$.

As before put $u=f-F-z/2$, extend $u$ harmonically to $E$ with
limit zero and write $A^2=\int|du|^2$. Then
\begin{equation}\label{as:u}
 \|f\|_\infty\leq C,\qquad \|u\|_\infty\leq Cq,\qquad
 n\|\sqrt\rho u\|_{L^2(M)}\leq C(A+qe).
\end{equation}
Indeed $u=(f-b)-(F-1)$ on $M$, while $|u|=|\alpha g|\leq Cq|s-1|$
on $\Sigma$. Thus $\sqrt n\|u\|_\Sigma\leq Cqe$ by \eqref{as:J},
and we apply \eqref{as:poin}.

To apply the change of weight in \eqref{log}, we must extend functions of $s$
without differentiating $s$ itself. Write $x=\alpha g$, so
$x'=-qD/4$. Truncate $u$ to the image of $[-C/n,1+C/n]$ under $x$
and call the result $U$. Since $u|_\Sigma=x(s)$ and $x(1)=0$,
$U=u$ on $E$ by the maximum principle. With $d_q=\exp(q/4)$,
\[
 -Cq/n\leq U\leq d_q-1+Cq/n,\qquad |dU|\leq|du|,\qquad
 |d(x^{-1}(U))|\leq C|du|/q .
\]
Thus for $Q\in C^1$ with $Q(1)=0$, $Q(x^{-1}(U))$ extends
$Q(s)|_\Sigma$ to both sides, tends to zero at infinity and
by \eqref{log} gives
\begin{equation}\label{lim:extend}
 \left|\int_\Sigma(k-H) Q(s)\right|
           \leq C\|Q'\|_\infty(e^2+eA/q).
\end{equation}

We can now combine the two Dirichlet integrals. Write
$\mathcal D=\frac nk\mathcal D_t(f)$. We seek a lower bound by
a positive multiple of $e^2$, so we may assume $\mathcal D\leq e^2$.
In particular, if $R_G\geq nka^2$ in $M$ and $H_G\geq kc$ on
$\Sigma$, then $\mathcal D\leq0$ by \eqref{cmp:retained}.
In $n\mathcal J$ the coefficients of $J\cdot du$ and $-D_0$ are
$4(F'-\alpha g')=O(q/n)$ and $4nFg''/m=q^2FD/(2d)
\leq q^2d_q^2/2+O(q^2/n)$, since
$F'-\alpha g'=-tD/(2c)-q(F-d^{-m})/(4d)$ and
$F-d^{-m}=t(d-s)D/c$. In \eqref{linear:identity} write
$D_0=|J|^2+D_\perp$ and use $\int_M D_\perp\leq Ce^2/n^2$
by \eqref{as:perp}. Keeping $|J|^2$ and the two terms involving
$H_2=g/(2m)+a^2G_1/8$, we obtain
\begin{equation}\label{as:leading}
\begin{aligned}
 \mathcal D\geq{}&2\int_M|du|^2-\frac{q^2d_q^2}{2}\int_M|J|^2
       +\int_\Sigma(k-H) f\\
 &+n\int_\Sigma H_2\bd z-2n\int_M H_2'J\cdot dz+o(e^2+A^2).
\end{aligned}
\end{equation}
The estimates for the omitted terms are in Appendix~\ref{app:lim}.

By Lemma~\ref{lem:exterior-norm},
$2\int_E|du|^2=2\|x(s)\|_*^2\leq
\tfrac18 q^2(d_q+O(q/n))^2\|s-1\|_*^2$.
Thus the cost of replacing $\int_M|du|^2$ by $A^2$ is precisely
accounted for by the boundary term of $\mathcal R$. By
\eqref{as:J} the first two terms of \eqref{as:leading} give at least
\[
 2A^2-\frac{q^2d_q^2}{2}\mathcal R(s)-o(e^2)
       \geq 2A^2-a_q E_0-o(e^2),\qquad a_q=\tfrac12 C_0q^2d_q^2 .
\]

Next, on $\Sigma$ write $f=b+2U+(F-1-x)$. The last parenthesis
vanishes at one and its derivative is $O(q/n)$ by the same
cancellation as above. Apply \eqref{lim:extend} to this difference
and \eqref{log} to $U$. Since
$\int_\Sigma(k-H) b=e^2/\kappa+(1-1/\kappa)M_0$, we obtain
\begin{equation}\label{lim:boundary}
 \int_\Sigma(k-H) f=e^2+\frac2\kappa\int
          (L_v\cdot dU-U|L_v|^2)+o(e^2+A^2).
\end{equation}
It remains to join the two $H_2$ terms. Here we need
\eqref{lim:variation}, since estimating the normal derivative
of $z$ separately would lose the exterior cancellation.

\begin{proposition}[The scalar comparison for large $n$]\label{lim:energy}
Assume \eqref{large:range} with $n$ sufficiently large. On the
scalar-flat representative $h=WG$ take the minimizer $s$ of
Lemma~\ref{lim:min} and the solution $f$ of \eqref{large:fproblem}.
Use the harmonic weight $v$ with $\kappa=1+n^{-1/2}$, put
$L_v=d\log v$, $e^2=\int_\Sigma(k-H)v$ and take $E_0,C_0$ from
Theorem~\ref{maintrial}. Write $\mathcal D=n\mathcal D_t(f)/k$
with $\mathcal D_t$ from \eqref{cmp:retained}. Extend $u=f-F-(v-1)/\kappa$
harmonically to $E$ with zero limit. Let $U$ be its truncation
to the range of $\alpha g$ on $[-C/n,1+C/n]$ from
Lemma~\ref{lim:min}. If $\mathcal D\leq e^2$, then
$A=\|du\|_{L^2(M\cup E)}\leq Ce$ and, with
$a_q=C_0q^2\exp(q/2)/2$,
\begin{equation}\label{as:quadratic}
 \mathcal D\geq e^2-a_q E_0+2A^2+
 2\int\big\{(1-vU)L_v\cdot dU-U|L_v|^2\big\}+o(e^2).
\end{equation}
\end{proposition}
\begin{proof}
Since $H_2=g/(2m)+a^2G_1/8$, $G_1'=D^2/c$ and $D=(1+x/\alpha)^\alpha$,
$nH_2'=-x' B_1(x)$ with $B_1(x)=(1-t/2)(1+x/\alpha)^\alpha/c-1$.
Thus $B_1'(x)=(1-t/2)/(cd)=1+O(q/n)$ and $B_1(0)=t/(2c)$,
so $B_1(x)=x+O(q/n)$. Extend $nH_2$ as $nH_2(x^{-1}(U))$.
Harmonicity of $z$ gives $n\int_\Sigma H_2\bd z=-\int_M B_1(U)\,dU\cdot dz$.
To obtain the integral on $E$, take $\psi=znH_2'(s)$
in \eqref{lim:variation}. Then
\[
 -2n\int_M H_2'J\cdot dz
     =(s-1,znH_2')_*+2n\int_M H_2''zJ\cdot ds .
\]
The last term is at least $-Ce^2/n$. Indeed,
$nH_2''=-q^2D(1+2B_1(x))/(16d)\in[-Cq^2,0]$ and
$J\cdot ds=2|J|^2+2J\cdot X$. For $|J|^2$ use $z\leq C/n$
and \eqref{as:J}, and for $J\cdot X$ use
$\|zX\|_2\leq C\|\sqrt\rho z\|_2\leq Ce/n$
by \eqref{as:poin} and \eqref{cor:log}.

To obtain $dU$ on $E$ as well, extend $s-1$ by $x^{-1}(u)-1$
and use the decaying harmonic extension $p_2$ of $znH_2'$ for
the other factor. Since $-Cq/n\leq B_1\leq Cq$, $0<-x'\leq Cq$
and $-C\leq z\leq C/n$, the maximum principle gives $p_2\leq Cq^2/n$.
Using first the harmonicity of $p_2$ and then that of $u$, we get
\begin{align*}
 (s-1,znH_2')_*
 &=\int_E dp_2\cdot d(x^{-1}(u))\\
 &=-\int_\Sigma zB_1(u)\mathcal N u
      -\int_E p_2(x^{-1})''(u)|du|^2 .
\end{align*}
Indeed $(x^{-1})'nH_2'=-B_1$ on $\Sigma$, and
$(x^{-1})''=-x''/(x')^3=4/(qdD^2)>0$. Thus the last term is
at least $-CA^2/n$. Green's formula gives
\[
 -\int_\Sigma zB_1(u)\mathcal N u
   =-\int_E B_1(u)\,du\cdot dz-\int_E zB_1'(u)|du|^2 .
\]
The same lower bound holds for the last term since $B_1'>0$ and
$z\leq C/n$.

Since $U=u$ on $E$, replacing $B_1(U)$ by $U$ on both sides
costs $CqeA/n$. Using $dz=2vL_v/\kappa$, we obtain the lower bound
$-\frac2\kappa\int vU L_v\cdot dU-o(e^2+A^2)$ for the two $H_2$ terms.
Together with \eqref{lim:boundary} and $\kappa\to1$ this proves
\eqref{as:quadratic} with error $o(e^2+A^2)$. Now
$\|dU\|_2\leq A$, $\|L_v\|_2\leq\sqrt\kappa e$ and $\mathcal D\leq e^2$
imply $2A^2\leq C(e^2+eA)+o(e^2+A^2)$, so $A\leq Ce$.
\end{proof}

How far does \eqref{as:quadratic} alone take us?
\begin{corollary}[A first radius bound]\label{lim:half}
For all sufficiently large $n$, a compact connected spin filling
of $(\Sph^{n-1},\sin^2r\,\sigma)$ with $R[g]\geq n(n-1)$,
$H_g\geq(n-1)\cot r$ and $n(1-\cos r)\leq1/2$,
$0<r<\pi/2$, is isometric to the round cap $D_r$.
\end{corollary}
\begin{proof}
Take $G=(\sin r)^{-2}g$, so $\mathcal D\leq0$. Completing the
square in \eqref{as:quadratic} costs at most
$\tfrac12\int (1-vU)^2|L_v|^2$ since $A^2\geq\int|dU|^2$.
Using $|1-vU|\leq1+C/n$, $U\leq d_q-1+Cq/n$,
$E_0\leq e^2$ and $\int|L_v|^2\leq\kappa e^2$ gives
\[
 0\geq\left(\tfrac12-a_q-2(d_q-1)+o(1)\right)e^2
 \geq\left(\tfrac12-\tfrac3{20}\left(\tfrac87\right)^2-\tfrac27+o(1)\right)e^2 .
\]
Indeed $d_q\leq\exp(1/8)\leq8/7$ and $C_0<6/5$.
The coefficient is positive for large $n$, so $E_0\leq e^2=0$
and Lemma~\ref{zero} applies.
\end{proof}

At $q=3/4$ the coefficient $1/2-a_q-2(d_q-1)$ is negative.
What did we lose? We estimated $E_0$ and $\int|L_v|^2$ separately,
although $2E_0-e^2=\int_\Sigma(k-H)(\rho-v)$. Since the jumps of
$\bd\rho$ and $\bd v$ are $(k-H)\rho$ and $\kappa(k-H)v$,
the quotient $\rho/v^{1/\kappa}$ has continuous normal derivative.
We can therefore estimate the difference without a new boundary integral.

\begin{lemma}[The energy of the quotient]\label{lim:balance}
On a scalar-flat spin filling of the unit sphere with
$H\geq k(1-1/n)$ take the harmonic spinor $\Psi$ of
Theorem~\ref{maintrial}, extended to $E$ with limit $\Phi_0$.
Let $v$ be the harmonic weight of Lemma~\ref{lem:weight} with
$\kappa=1+n^{-1/2}$. Put $\rho=|\Psi|^2$, $L_v=d\log v$,
$\sigma_0=1/\kappa$ and
\[
 E_0=\int_{M\cup E}|\nabla\Psi|^2,\qquad
 e^2=\int_\Sigma(k-H)v,\qquad Z=\rho v^{-\sigma_0}.
\]
For all sufficiently large $n$ we have
$0\leq Z\leq1$, $\|dZ\|_{L^2(M\cup E)}\leq e$ and
\begin{equation}\label{as:balance}
             2E_0=e^2+\int vL_v\cdot dZ+o(e^2).
\end{equation}
Moreover for any bounded nonnegative $\mathcal P$ of finite energy
with matching traces and limit $\mathcal P_*$ at infinity,
\begin{equation}\label{pr:P}
 \int\big\{d(Z\mathcal P)\cdot dZ+\tfrac12 \mathcal P|dZ-\sigma_0 ZL_v|^2\big\}
       \leq \mathcal P_* e^2 .
\end{equation}
\end{lemma}
\begin{proof}
The bound for $Z$ follows from \eqref{pointwise}. By the product
rule the jump of $\bd Z$ is $(1-\kappa\sigma_0)(k-H) Z=0$.
On each side $\Delta\rho=2|\nabla\Psi|^2$ and $\Delta v=0$, so
\begin{align*}
 \Delta Z&=2v^{-\sigma_0}|\nabla\Psi-\sigma_0\Psi L_v|^2
            +\sigma_0(1-\sigma_0)Z|L_v|^2,\\
 dZ-\sigma_0 ZL_v&=2v^{-\sigma_0}\ip{\nabla\Psi-\sigma_0\Psi L_v}{\Psi}.
\end{align*}
Cauchy--Schwarz gives $Z\Delta Z\geq\tfrac12|dZ-\sigma_0 ZL_v|^2$.
Integrating against $\mathcal P$, the terms on $\Sigma$ cancel.
At infinity $\partial_R\rho=O_h(R^{-n})$ by Proposition~\ref{prop:E},
whereas the flux of $v$ is $-\kappa e^2$ by \eqref{v}.
As $\rho,v\to1$, the flux of $Z$ is $\sigma_0\kappa e^2=e^2$.
This proves \eqref{pr:P}, giving $\|dZ\|_2\leq e$ for $\mathcal P=1$.

Take $\rho-v$ in \eqref{log}. As $dv=vL_v$, the $v$ terms cancel and
\[
 \kappa(2E_0-e^2)=\int(L_v\cdot d\rho-\rho|L_v|^2)
 =\int v^{\sigma_0}L_v\cdot dZ+(\sigma_0-1)\int\rho|L_v|^2 .
\]
Even for small $v$, $|v^{\sigma_0}-v|\leq C(1-\sigma_0)$ since
$y^\sigma|\log y|$ is bounded for $0<y\leq2$, $1/2\leq\sigma\leq1$.
Now $\|L_v\|_2+\|dZ\|_2\leq Ce$ gives \eqref{as:balance}
with error $O(e^2/\sqrt n)$.
\end{proof}

We now have two mixed terms to treat. By Lemma~\ref{trial:coeff},
$U_*=33/160$ and $a_*=\tfrac12(3/4)^2 C_0(1+U_*)^2$ satisfy
$d_{3/4}<1+U_*$ and $a_{3/4}<a_*<1/2$. By continuity choose
$q_+>3/4$ so both inequalities remain strict at $q_+$. Thus
$a_q<a_*$ and $-C/n\leq U\leq U_*$ for large $n$.
By \eqref{as:quadratic}, \eqref{as:balance} and $A^2\geq\int|dU|^2$,
\begin{equation}\label{pr:start}
\begin{aligned}
 \mathcal D\geq{}&(1-a_*/2)e^2+\int\big\{2|dU|^2+2(1-vU)L_v\cdot dU\\
         &\hspace{30mm}-2U|L_v|^2-\tfrac12 a_* v L_v\cdot dZ\big\}
              +o(e^2).
\end{aligned}
\end{equation}

To control $L_v\cdot dZ$, use \eqref{pr:P} with a positive
$C^1$ weight $\mathcal P(v,U,Z)$. Only $\mathcal P_*=\mathcal P(1,0,1)$
occurs on the right. At the limiting values $v=Z=0$, $U=U_*$ and $dZ=0$,
the integrand on the left vanishes. Even allowing $1-a_*/2$
for $|L_v|^2$, completing the square in $dU$ leaves the
negative coefficient $1-a_*/2-2U_*-1/2$.

To decrease the coefficient of $L_v\cdot dU$, take a second
$C^1$ weight $\mathcal S(v,U,Z)$ in \eqref{log}, satisfying
$0\leq\mathcal S\leq C((1-v)^2+U^2+(1-Z)^2)$. The functions $1-v,U,1-Z$
decay at infinity, each with exterior energy $O(e^2)$.
Thus $\int_\Sigma\mathcal S\leq Ce^2/n$ by the trace inequality.
Since $k-H\leq k/n$,
\begin{equation}\label{pr:S}
 \int\big\{(v\mathcal S_v-\mathcal S)|L_v|^2+\mathcal S_U L_v\cdot dU+\mathcal S_Z L_v\cdot dZ\big\}
      =\kappa\int_\Sigma(k-H) \mathcal S\leq Ce^2/n .
\end{equation}
Add to \eqref{pr:start} the left sides of \eqref{pr:P} and
\eqref{pr:S} minus their upper bounds. Replacing $\sigma_0$ by one
costs $o(e^2)$ by $\|dZ\|_2+\|L_v\|_2\leq Ce$. Using
$e^2=M_0+\int|L_v|^2+o(e^2)$ from \eqref{budget} gives
\begin{equation}\label{lim:sum}
 \mathcal D\geq(1-\mathcal P_*-a_*/2)M_0+\int Q(L_v,dU,dZ)+o(e^2).
\end{equation}
Indeed, substituting $d\mathcal P=v\mathcal P_vL_v+\mathcal P_UdU+\mathcal P_ZdZ$ in \eqref{pr:P},
the symmetric matrix of $Q$ on each component of the three one-forms is
\begin{equation}\label{large:matrix}
\begin{aligned}
 Q_{11}&=1-\mathcal P_*-a_*/2-2U-\mathcal S+v\mathcal S_v+Z^2\mathcal P/2,\\
 Q_{12}&=1-vU+\mathcal S_U/2,\qquad
 Q_{13}=(vZ\mathcal P_v-Z\mathcal P+\mathcal S_Z-a_*v/2)/2,\\
 Q_{22}&=2,\qquad Q_{23}=Z\mathcal P_U/2,\qquad
 Q_{33}=3\mathcal P/2+Z\mathcal P_Z .
\end{aligned}
\end{equation}
At $v=Z=1$, $U=0$, both $\mathcal S$ and its first derivatives
vanish. Taking $\mathcal P=a_*/4$ constant makes
$3\mathcal P=\mathcal P+a_*/2$, so
\[
 Q=2|dU+L_v/2|^2+\frac{3a_*}{8}|dZ-L_v|^2
                    +\left(\tfrac12-a_*\right)|L_v|^2 .
\]
This explains the restriction on $C_0$ in Theorem~\ref{maintrial}.
We now choose the weights so as to have positivity over the
whole range of $v,U,Z$.

\begin{lemma}[Positivity of the quadratic form]\label{lim:matrix}
Let $C_0=1+I(1)$ be the constant of Lemma~\ref{trial:coeff},
$U_*=33/160$ and $a_*=\tfrac12(3/4)^2C_0(1+U_*)^2$. For
each fixed $C'>0$ and all sufficiently large $n$ there are
$C^1$ weights $\mathcal P>0$, $\mathcal S$ on
$0<v\leq1+C'/n$, $-C'/n\leq U\leq U_*$, $0\leq Z\leq1$
for which the matrix $Q$ in \eqref{large:matrix}, with
$\mathcal P_*=\mathcal P(1,0,1)$, satisfies
\[
 \mathcal P(1,0,1)<\tfrac18,\qquad
 0\leq \mathcal S\leq C\big((1-v)^2+U^2+(1-Z)^2\big),\qquad Q\geq\delta I .
\]
The constant $\delta>0$ and the $C^1$ bounds are independent
of $n$ for all sufficiently large $n$.
\end{lemma}
\begin{proof}
Write $x=1-v$, $y=U/U_*$ and $w=1-Z$. On $y=1$ we want
to decrease $Q_{12}$ without decreasing $Q_{11}$. The factor
$1-y$ makes $\mathcal S=\mathcal S_v=\mathcal S_Z=0$ there
while allowing $\mathcal S_U<0$. To keep $Q_{33}$ positive
we retain a part of $\mathcal P$ independent of $y$. On the
unit cube take
\begin{align*}
 18\mathcal S&=(1-y)\left\{2x^2+3w^2+
 y^2\left(\tfrac38+\tfrac45 Z^2+w^2\right)+4xvy(1-y)Z^2\right\},\\
 18\mathcal P&=(1-y)\left\{\tfrac{5+x}{18}+\tfrac32 w^2+
       v\left(2-v(1-y)+\tfrac53 w\right)\right\}
       +v^2\left(\tfrac57+\tfrac18 w^2\right)+\frac{x^2}{12}.
\end{align*}
The mixed term in $\mathcal S$ is bounded by $C(x^2+y^2)$.
The last two terms in $18\mathcal P$ give a positive lower bound and
$18\mathcal P(1,0,1)=5/18+1+5/7<18/8$.

Using $\partial_v=-\partial_x$, $\partial_U=U_*^{-1}\partial_y$
and $\partial_Z=-\partial_w$, the leading principal minors have
degrees $(2,3,4)$, $(4,4,4)$ and $(6,6,10)$ in $(x,y,w)$.
Apply the Bernstein expansion in Lemma~\ref{trial:coeff} in
each variable. The products of basis functions are nonnegative
and sum to one. Bisect each edge of any cube having a nonpositive
coefficient. On the left half a row $A_0,\ldots,A_d$ acquires
coefficient $2^{-i}\sum_{j=0}^i\binom ij A_j$ in position $i$.
For the right half reverse the row before and after this operation.

With $C_0=1+I(1)$ and $U_*=33/160$, the
first minor needs no bisection. For the other two the numbers
of cubes still requiring subdivision after successive bisections
are $3,1,0$ and $4,2,0$. The same recursion on the final cubes gives lower bounds $1/5$, $1/3000$ and $1/400000$
for the respective coefficients. Replacing $C_0$ by $6/5$
would make the second minor negative at $(1/4,1/2,0)$.
Sylvester's criterion and compactness give uniform positivity.

It remains to allow $x$ and $y$ to be slightly negative. For
$n$ sufficiently large, $x,y\geq-1/10$, whence $v,1-y\leq11/10$.
Writing $x_-=\max(-x,0)$ and similarly for $y_-$, we have
\[
 4xvy(1-y)Z^2\geq-5(x_-|y|+|x|y_-)
 \geq-x^2-\tfrac14y^2-25(x_-^2+y_-^2).
\]
Add $25(x_-^2+y_-^2)$ inside the braces in the formula for
$18\mathcal S$. This gives both bounds for
$\mathcal S$. The correction is $C^1$, vanishes on the cube and
has derivatives $O(1/n)$, so $\mathcal P$ and $Q$ stay uniformly positive.
\end{proof}

\begin{proposition}[Weighted comparison in large dimensions]\label{lim:weighted}
There are absolute constants $3/4<q_+<1$, $\delta_0>0$ and
$C$ with the following property. Let $(M^n,G)$ be a smooth compact
connected spin filling of the unit sphere with $R_G\geq0$ and
$H_G\geq k(1-1/n)$. On its scalar-flat representative $h=WG$
let $v$ be the harmonic weight for $\kappa=1+n^{-1/2}$ and put
$e^2=\int_\Sigma(k-H_h)v$. For all sufficiently large $n$ and
$0<nt\leq q_+$ there is a smooth function $0<f\leq C$ with
$f|_\Sigma\geq1/(2\sqrt n)$ and $\sqrt n\,\|f-1\|_\Sigma\leq Ce$ such that
\[
 \int_\Sigma\big(k(1-t)-H_G\big)f
 \geq \frac{k}{n}\delta_0 e^2+
 \frac12\int_M\big(R_G-nk(2t-t^2)\big)fW^{(n-2)/4}\,dv_G .
\]
\end{proposition}
\begin{proof}
Choose $s$ by Lemma~\ref{lim:min} and solve \eqref{large:fproblem}
for $f$. Suppose first $\mathcal D=n\mathcal D_t(f)/k\leq e^2$.
Take the weights in
Lemma~\ref{lim:matrix} and decrease $\delta$ if necessary so
that $0<\delta<1/2$. Since $1-\mathcal P_*-a_*/2>1/2$,
\eqref{lim:sum} and \eqref{budget} give
\[
 \mathcal D\geq \tfrac12 M_0+\delta\kappa(e^2-M_0)+o(e^2)
                \geq\big(\delta+o(1)\big)e^2 .
\]
Since $0\leq M_0\leq e^2$, $\delta_0=\delta/2$ works, also for
$\mathcal D>e^2$. We proved the pointwise bounds when constructing
$f$. On $\Sigma$, $|f-1|\leq|v-1|/\kappa+Cq|s-1|$, so
\eqref{cor:log}, \eqref{as:J} and the exterior trace inequality
give the last estimate.
\end{proof}

\begin{proof}[Conclusion of the proof of Theorem~\ref{main}]
Take $G=(\sin r)^{-2}g$ with $n(1-\cos r)\leq3/4$.
Then $H_G\geq kc\geq k(1-1/n)$ and $R_G\geq nka^2$.
By \eqref{cmp:retained} and Proposition~\ref{lim:weighted},
$0\geq\mathcal D_t(f)\geq k\delta_0e^2/n$. Thus $E_0=0$
by \eqref{pointwise}. The spinor is parallel with trace $\Phi$
by \eqref{base}, so Lemma~\ref{zero} gives the required isometry.
\end{proof}

\section{Total mean curvature and removal of the boundary weight}\label{sec:total}

The preceding comparisons control the boundary integral directly
when the mean curvature has a fixed positive lower bound, and with
a weight in the refined dimensional range. A collar of prescribed
scalar curvature reduces arbitrary positive boundary mean curvature
to these cases. Its monotonicity formula also supplies the equality
statement for a varying mean curvature.

We prove Theorem~\ref{gr:by} first for $\partial M=\Sigma$.
Put $c(s)=\sqrt{1-\lambda s^2}$. If $n(1-c(R))\leq1/220$ and
$RH_g\geq k/2$, apply Proposition~\ref{unif:comparison} to $R^{-2}g$.
This also deals with constant $H_g$, since $RH_g<k/2$ everywhere
gives strict inequality.

For variable $H_g>0$ we attach a collar as in Bartnik~\cite{BartnikQS}
and Shi and Tam~\cite{ST}, increasing the radius until $sH(s)\geq k/2$
everywhere. For a related use of the reaction term in the
quasi-spherical equation to obtain a uniform positive lower bound
for the mean curvature, see Wang and Wei~\cite{WW}. Here we also
need to compare the total mean curvatures at the two ends of the
collar without losing the equality case. Only the comparison at
$L$ changes for the larger radius. Let $\lambda L^2<(n-2)/n$.

\subsection{A collar monotonicity formula}
Put $D(s)=s^{k-1}c(s)^2$ for $R\leq s\leq L$. Writing $z$ for the
ratio of the outward mean curvature to its model value, we have
\begin{equation}\label{gr:collar}
 g_{\rm col}=\frac{ds^2}{c(s)^2z^2}+s^2\sigma,\qquad H(s,\cdot)=\frac{kc(s)}s z .
\end{equation}
With $F=c(s)z$ the second fundamental form is $F/s$ times
the leaf metric. The variation of $H$ with lapse $1/F$ and
the Gauss equation give
\[
 R[g_{\rm col}]=\frac{k(k-1)}{s^2}(1-F^2)-\tfrac{2k}s F\partial_sF
                    -\frac{2F}{s^2}\Delta_\sigma(F^{-1}).
\]
Multiplying by $s^k/k$ combines the first two terms into
$\partial_s\{s^{k-1}(1-F^2)\}$. Thus $R[g_{\rm col}]=nk\lambda$
is equivalent to
\begin{equation}\label{gr:z}
 2D\,\partial_s z=-\tfrac2k s^{k-2}\Delta_\sigma(1/z)+D'(1/z-z).
\end{equation}
For constant initial data $z(R)=z_0$ this gives
$D(s)(z^2-1)=D(R)(z_0^2-1)$. Solving for $z_0$ explains the
square root in the following monotonicity formula.

\begin{lemma}[Monotonicity along the collar]\label{gr:parabolic}
Let $k=n-1\geq2$, $0<R<L$ and $0<\lambda L^2<(n-2)/n$.
Set $D(s)=s^{k-1}(1-\lambda s^2)$. For every smooth $z_0>0$ on
the unit $\Sph^k$, the equation
$2D\partial_s z=-(2/k)s^{k-2}\Delta_\sigma(1/z)+D'(1/z-z)$
with $z(R,\cdot)=z_0$ has a unique smooth positive solution on
$[R,L]\times\Sph^k$. The function $p=1+D(s)(z^2-1)/D(R)$
satisfies $\min z_0^2\leq p\leq\max z_0^2$, and
\begin{equation}\label{gr:flux}
 \tfrac{d}{ds}\int_{\Sph^k} D(R)(\sqrt p-1)\,d\sigma
 =\frac{s^{k-2}}{k}\left(\frac{D(s)}{D(R)}-1\right)
   \int_{\Sph^k}\frac{|\nabla^\sigma\log z|^2}{p^{3/2}}\,d\sigma .
\end{equation}
\end{lemma}
\begin{proof}
Since $D'=s^{k-2}(k-1-(k+1)\lambda s^2)>0$, the two radial
solutions starting at the minimum and maximum of the initial
data stay positive and bounded. Comparison gives the bounds for
$p$. Indeed, for $y=1/z$ the equation reads $2D\,\partial_s y=\tfrac2k s^{k-2}y^2\Delta_\sigma y+D'(y-y^3)$. The barriers keep this equation uniformly parabolic for the given
data. Parabolic H\"older and then Schauder estimates on the closed
sphere give continuation to $L$, uniqueness and continuous dependence.

Multiplying \eqref{gr:z} by $z$ gives
$D(R)\partial_s p=-(2/k)s^{k-2}z\Delta_\sigma(1/z)$.
Consequently the derivative on the left of \eqref{gr:flux} is
\[
 \frac{s^{k-2}}{k}\int_{\Sph^k}
       d_\sigma(z/\sqrt p)\cdot d_\sigma(1/z),\qquad
 d_\sigma(z/\sqrt p)=\frac{1-D(s)/D(R)}{p^{3/2}}d_\sigma z ,
\]
where $d_\sigma$ is the angular differential. This proves the identity.
\end{proof}

\subsection{The uniform-radius comparison at the outer sphere}

Choose $0<z(R,\cdot)<RH_g/(kc(R))$. Attach the collar to $M$,
so the mean curvature strictly decreases across the seam. We claim
\begin{equation}\label{gr:terminal}
                  \int_{\Sph^k}(\sqrt{p(L)}-1)\,d\sigma\leq0 .
\end{equation}
Write $z=z(L,\cdot)$, $c=c(L)$ and $\eta=D(R)/D(L)$. Then
$z^2\geq 1-\eta$. The function
$z\mapsto\eta(\sqrt{1+(z^2-1)/\eta}-1)$ is concave on
$[\sqrt{1-\eta},\infty)$ and has derivative one at one. Thus
$\eta(\sqrt{p(L)}-1)\leq z-1$.
It suffices to show that the integral of $z-1$ is nonpositive.

How far must we go out to ensure $H_G\geq k/2$ after rescaling?
Since $z^2\geq1-\eta$, it suffices that
$c(L)^2-(R/L)^{n-2}c(R)^2\geq1/4$. The largest loss occurs
when $n=3$. Take $R\sqrt\lambda\leq1/\sqrt{200n}$ and
$L=3R/\sqrt5$. Then
$\lambda L^2\leq 3/1000$. On rescaling the metric by $L^{-2}$
the outer boundary is the unit sphere and the corresponding
mean curvature is $H_G=kcz$. We have
\begin{align*}
 n(1-c)&=\frac{n\lambda L^2}{1+c}
 \leq \frac{9}{1000(1+\sqrt{1-3/1000})}<\frac1{220},\\
 \left(\frac{H_G}{k}\right)^2
 &\geq c^2-(R/L)^{n-2}c(R)^2
 \geq 1-3/1000-\sqrt5/3>1/4 .
\end{align*}
Hence both the radius and the mean curvature are in the range of
Proposition~\ref{unif:comparison}. We must take care of the corner
at the initial sphere before applying it.
For completeness, use signed distance $x$ at the seam before
rescaling. Write the metric as $dx^2+\gamma(x)$ with $\gamma$
continuous and smooth on either side. Then
\begin{equation}\label{gr:corner}
 R[dx^2+\gamma]=R_\gamma-\tr_\gamma\ddot\gamma+
       \tfrac34|\dot\gamma|_\gamma^2-\tfrac14(\tr_\gamma\dot\gamma)^2 .
\end{equation}
Convolve in $x$ at scale $\epsilon$ with a smooth even kernel
$\varpi$ of integral one, positive on $(-1,1)$ and zero outside.
Use a fixed cutoff away from the seam, where the error is $o(1)$
in $C^2$. In $|x|\leq\epsilon$ the jump in $\dot\gamma$ contributes
$(2(H_--H_+)+O(\epsilon))\varpi(x/\epsilon)/\epsilon$ to
\eqref{gr:corner}, with both mean curvatures taken in the same
direction. All regular terms stay bounded. Since $H_->H_+$, the
jump contribution tends to $+\infty$ if $x/\epsilon$ tends to an
interior point of $(-1,1)$. At either endpoint this contribution
is nonnegative and the regular terms approach their one-sided
values. Outside this band the convolution uses only one side.
Thus the scalar curvature is at least $nk\lambda-o(1)$, as in
the strict case of~\cite{Miao}.

After rescaling the scalar curvature is at least
$nk\lambda L^2-o(1)$. The outer metric is unchanged and the
volumes stay bounded by uniform convergence. Apply
\eqref{unif:ineq} with $t=1-c$. Since $0<V\leq1$ and $F$ is
bounded on $0\leq s\leq1$, the scalar curvature integral is
bounded below by $-o(1)$. We obtain
$kc\int_{\Sph^k}(z-1)\leq o(1)$. Passing to the limit gives
\eqref{gr:terminal}. Now increase the initial value to $RH_g/(kc(R))$
through positive constant multiples of the prescribed data.
Lemma~\ref{gr:parabolic} gives \eqref{gr:terminal} in the limit.
Keeping the integral in \eqref{gr:flux} yields the more precise estimate
\begin{equation}\label{gr:gain}
 D(R)\int_{\Sph^k}\left(1-\frac{RH_g}{kc(R)}\right)d\sigma
 \geq \int_R^L\frac{s^{k-2}}k\left(\frac{D(s)}{D(R)}-1\right)
       \int_{\Sph^k}\frac{|\nabla^\sigma\log z|^2}{p^{3/2}}\,d\sigma\,ds .
\end{equation}
The left side is nonnegative exactly when \eqref{gr:total} holds.
In dimension three it is $4\pi c(R)$ times the mass in \eqref{gr:byineq}.
Equality forces $z$ constant on every leaf and hence $H_g$ constant
on $\Sigma$. We can now apply the direct comparison at $R$ since
$RH_g=kc(R)>k/2$. This proves the assertion for connected boundary.

\medskip
\begin{samepage}
\noindent\emph{The effect of a single spherical harmonic.}
Let us see what \eqref{gr:gain} measures. Take
$-\Delta_\sigma Y=\nu Y$, $\nu>0$, with $\int_{\Sph^k}Y^2\,d\sigma=1$,
and solve the collar equation with $z(R,\cdot)=1+\varepsilon Y$.
We are prescribing data for \eqref{gr:z} alone. For fixed $Y$,
smooth dependence on the initial data gives
$z=1+\varepsilon b(s)Y+O_Y(\varepsilon^2)$ in $C^1$ on the collar.
Differentiating \eqref{gr:z} at $\varepsilon=0$ yields
$(Db)'=-\nu s^{k-2}b/k$, $b(R)=1$. Thus
\[
 b(s)=\frac{D(R)}{D(s)}e^{-\nu\tau(s)},\qquad
 \tau(s)=\int_R^s\frac{du}{ku(1-\lambda u^2)} .
\]
\end{samepage}
Since $b(L)>0$, the first variation of $z(L,\cdot)-1$ still
changes sign. On the other hand the right hand side of
\eqref{gr:gain} is $\varepsilon^2 C_\nu+O_Y(\varepsilon^3)$, where
\[
 C_\nu=\frac{\nu}{k}\int_R^L s^{k-2}
   \left(\frac{D(s)}{D(R)}-1\right)b(s)^2\,ds
 =D(R)\nu\int_0^{\tau(L)}
   \left(1-\frac{D(R)}{D(s(\tau))}\right)e^{-2\nu\tau}\,d\tau>0 .
\]
The left hand side of \eqref{gr:gain} would be zero since
$\int_{\Sph^k}Y\,d\sigma=0$. Hence such data cannot arise from
a filling in the theorem for small nonzero $\varepsilon$.
For a fixed collar the expression in parentheses in the last
integral vanishes linearly at $\tau=0$. Consequently
$C_\nu$ is of order $\nu^{-1}$ as $\nu\to\infty$. This last
observation concerns only the quadratic term.

\subsection{Strictness for additional boundary components}

To obtain strictness when there are other boundary components,
double across them and cap the second copy of $\Sigma$ by a
round hemisphere of radius $R$. The partial double is spin,
as one sees by removing the open cylinder over $\Sigma$ from the
spin boundary of $M\times[0,1]$ and rounding corners. The unique
spin structure on the sphere extends over the cap. At each seam
$H_--H_+$ is the sum of the outward mean curvatures, hence
nonnegative. We use the strict inequality $nk/R^2>nk\lambda$ in
the hemisphere to correct the errors in smoothing.

Denote the resulting metric by $g_0$. Smooth it to $g_\epsilon$
in disjoint collars away from the remaining boundary using
\eqref{gr:corner}. On $|x|\leq\epsilon$ we now have only
$R[g_\epsilon]\geq-C$ since the $O(\epsilon)$ error in the jump
is multiplied by $\varpi(x/\epsilon)/\epsilon$. Elsewhere
$R[g_\epsilon]\geq nk\lambda-o(1)$, with no error off the collars.

Take a nonzero nonnegative smooth $\chi$ supported inside the
hemisphere off the collars and a smooth $0\leq\zeta_\epsilon\leq1$
equal to one on the bands and zero outside $|x|<2\epsilon$.
With $a_n=4k/(n-2)$, fix $a_n A>C+nk\lambda$ and solve
\[
 \Delta_{g_\epsilon}w_\epsilon=\delta\chi-A\zeta_\epsilon,
                   \qquad w_\epsilon|_\Sigma=0 .
\]
For fixed $\delta>0$ these solutions converge uniformly to the
zero boundary solution of $\Delta_{g_0}w=\delta\chi$. Indeed,
testing by $w_\epsilon$ and using Poincar\'e gives a uniform
$H^1$ bound. Uniform convergence of the metrics and
$\zeta_\epsilon\to0$ in $L^2$ identify the weak limit. Interior
H\"older estimates for divergence form equations give local
uniform convergence, and convergence near $\Sigma$ is in $C^1$
since the functions are harmonic there for a fixed metric.

By the maximum principle and Hopf's lemma $w<0$ inside and
$\bd w>0$ on $\Sigma$. Choose $\delta$ small so that $w>-1/4$
and $a_n\delta\sup\chi\leq nk(R^{-2}-\lambda)/2$. For small
$\epsilon$, $u=1+w_\epsilon$ has positive normal derivative in
a fixed collar of $\Sigma$, and is uniformly below one off it.
Thus $1/2<u\leq1$.

Now
\[
 u^{(n+2)/(n-2)}R[u^{4/(n-2)}g_\epsilon]=R[g_\epsilon]u-a_n\delta\chi+a_n A\zeta_\epsilon
                         \geq nk\lambda u^{(n+2)/(n-2)} .
\]
On the bands this follows from $a_n A-C>nk\lambda$. Elsewhere in
the collars the positive lower bound for $nk\lambda u(1-u^{4/(n-2)})$
absorbs the $o(1)$ error. On the support of $\chi$ we use
$nk(R^{-2}-\lambda)u\geq a_n\delta\chi$. The inequality on the
remaining region follows from $u\leq1$. On $\Sigma$ the metric
is unchanged and the new mean curvature is $H_g+a_n\bd u/2>H_g$.
The comparison for connected boundary therefore gives strict
inequality on the original filling. This argument applies to each
range of radii as soon as the assertion for connected boundary is
known, since the lower bound for $H_g$ is preserved.

\subsection{The unweighted comparison in high dimensions}
\begin{proof}[Conclusion of the proof of Theorem~\ref{gr:by}]
By the preceding subsection we can take $\partial M=\Sigma$.
Use the same collar, with $c(s)=\sqrt{1-\lambda s^2}$ and $D(s)=s^{k-1}c(s)^2$.
Choose $L$ by $c(L)=1-q_+/n$, where $3/4<q_+<1$ is chosen
as in Proposition~\ref{lim:weighted}. If $n(1-c(R))\leq3/4$,
\[
 \frac RL\leq
 \left(\frac{3/2-9/(16n)}{2q_+-q_+^2/n}\right)^{1/2}
  .
\]
The right hand side tends to $\sqrt{3/(4q_+)}<1$. In particular $R/L\leq\beta<1$ uniformly
for large $n$. We again start with a strict decrease in mean
curvature at the seam. As in \eqref{gr:terminal}, it suffices to
prove $\int_{\Sph^k}(\sqrt{p(L)}-1)\leq0$.

Write $z=z(L,\cdot)$, $c=c(L)$, $\eta=D(R)/D(L)$, so
$z^2\geq1-\eta$. At the outer sphere we now control an integral
of $z-1$ against a weight $w$. To see how to use it, minimize
$wz-\sqrt\eta\sqrt{z^2-1+\eta}$
over $z\geq\sqrt{1-\eta}$. For $w>\sqrt\eta$ the minimum occurs
at $z=w\sqrt{(1-\eta)/(w^2-\eta)}$. Since
$\eta\sqrt{p(L)}=\sqrt\eta\sqrt{z^2-1+\eta}$, we get
\begin{equation}\label{eq:remove}
 \eta(\sqrt{p(L)}-1)\leq w(z-1)
       +\frac{\eta(w-1)^2}{w-\eta+\sqrt{(w^2-\eta)(1-\eta)}} .
\end{equation}
Thus the error is quadratic in $w-1$. We must absorb its integral,
multiplied by $kc$, in the energy left over from the scalar comparison.

Smooth as in the proof of \eqref{gr:terminal} and rescale by $L^{-2}$.
The scalar curvature is at least $nk\lambda L^2-o(1)$ and the
volumes stay bounded as the smoothing parameter tends to zero.
The weight in \eqref{cmp:retained} is bounded by
Proposition~\ref{lim:weighted} and $W\leq1$. Indeed, since
$\eta\leq2\beta^{n-2}$, we have
$H_G/k\geq c\sqrt{1-\eta}\geq1-1/n$ for large $n$ as $q_+<1$.
Proposition~\ref{lim:weighted} gives $w=f$ with
\[
 kc\int_{\Sph^k}w(z-1)\leq-\tfrac{k}{n}\delta_0 e^2+o(1),\qquad
 w\geq\tfrac1{2\sqrt n}>\sqrt\eta,\qquad \sqrt n\,\|w-1\|_\Sigma\leq Ce .
\]
Now $w-\eta\geq1/(3\sqrt n)$, so the error is at most
$3kc\sqrt n\,\eta\|w-1\|_\Sigma^2\leq C\sqrt n\,\beta^{n-2}e^2
 \leq k\delta_0e^2/n$ for sufficiently large $n$. Thus
$kc\eta\int_{\Sph^k}(\sqrt{p(L)}-1)\leq o(1)$.
First let the smoothing parameter tend to zero with $n$ fixed,
then increase the initial mean curvature to $H_g$. This gives
\eqref{gr:terminal}, hence \eqref{gr:gain}. As before, equality
forces $H_g$ to be constant, and the large dimensional assertion
of Theorem~\ref{main} gives rigidity.
\end{proof}

\section{Harmonic maps, weighted volume and capacity}\label{sec:harmonicmaps}

We record consequences of the spinorial construction under
nonnegative scalar and boundary mean curvature, with no prescribed
positive-curvature comparison model. The estimates are controlled
by the positive part of the boundary deficit. They provide harmonic
maps and volume and capacity comparisons for the radial sublevel
sets; the possible degeneration where the spinors are small is
kept explicit in the statements.

On the Euclidean ball the coordinates $x_j$ are harmonic with
$dx_j=\ip{\cl(\cdot)\Phi_0}{\Phi_0 C_j}$ and $\bd x_j=x_j$ on
$\Sigma$. We use the spectral condition to recover these relations
quantitatively on a filling, beginning with the orientation of the
approximate coframe.

\begin{lemma}[Orientation of the approximate coframe]\label{lem:orientation}
Let $\Psi$ be the harmonic spinor matrix on a compact connected spin
filling of the unit sphere with $R_h,H_h\geq0$ and
$\Pi_+(\Psi|_\Sigma)=\Phi$. At $p\in M$ put $\rho=|\Psi|^2$,
$\theta_j=\ip{\cl(\cdot)\Psi}{\Psi C_j}$ and $\theta=(\theta_j)_j$.
For $0\leq\zeta\leq1$ let $Z_j=\zeta\theta_j\Psi/\rho$ if $\rho>0$
and $Z_j=0$ otherwise. If $\mathcal O_p$ is the set of orientation
preserving isometries $T_pM\to\R^n$, with orientations agreeing
on the boundary, then in Hilbert--Schmidt norm
\[
 \operatorname{dist}^2(\zeta\theta,\rho\mathcal O_p)
 \leq 3\rho\Big(n\rho-\sum_j|Z_j|^2\Big).
\]
\end{lemma}
\begin{proof}
The singular values $s_i$ of $\zeta\theta$ are at most $\rho$ and
$\sum_i s_i^2=\rho\sum_j|Z_j|^2$. For a polar isometry $A$, the squared
distance from $\zeta\theta$ to $\rho A$ is thus bounded by
$\sum_i(\rho^2-s_i^2)=\rho(n\rho-\sum_j|Z_j|^2)$.

If $A$ reverses orientation we need a lower bound for this last
sum. In a positive frame set $\Omega=\cl_1\cdots\cl_n$ and
$\Omega_0=C_1\cdots C_n$. The parallel volume element commutes
with $\A$ and commutes or anticommutes with $D_h$ according to
parity. Thus $\Omega\Psi=\Psi\Omega_0$ by Lemma~\ref{lem:aps},
since the positive traces agree.

Write $C(v)=\sum v_j C_j$ and $L_iP=-\cl_i P C(Ae_i)$. These
self-adjoint involutions commute since interchanging two factors
changes the Clifford sign on both sides. As
$C(Ae_1)\cdots C(Ae_n)=-\Omega_0$, we have
\[
 L_1\cdots L_n\Psi
   =\Omega\Psi\big(C(Ae_1)\cdots C(Ae_n)\big)^{-1}
   =-\Omega\Psi\Omega_0^{-1}=-\Psi .
\]
Each simultaneous eigenspace occurring in $\Psi$ therefore has
at least one negative sign. Hence
$\sum_i s_i=\sum_i\ip{\zeta\theta(e_i)}{Ae_i}
=\zeta\sum_i\ip{\Psi}{L_i\Psi}\leq(n-2)\rho$.
Since $s_i^2\leq\rho s_i$, we have $\sum_i(\rho^2-s_i^2)\geq2\rho^2$.
Reversing the direction of the smallest singular value costs
$4\rho\min_i s_i\leq4\rho^2$, giving the factor three.
\end{proof}

On the ball $x$ is both the trace and the normal derivative
of the harmonic coordinate map. On a filling we allow a decaying
harmonic correction on $E$ and match the normal derivatives.

\begin{corollary}[Harmonic functions]\label{cor:harmonic}
Let $(M^n,h)$ be a smooth compact connected spin manifold,
$n=k+1\geq3$, with $R_h,H_h\geq0$ and an isometry
$x:\Sigma=\partial M\to\Sph^k$. Orient $\R^n$ so that $x$ preserves
the boundary orientations of $M$ and the unit ball.
Let $\mathcal N$ be the outward
Dirichlet-to-Neumann map of the Euclidean exterior for decaying
harmonic functions and $\|u\|_*^2=\int_\Sigma\ip{\mathcal N u}{u}$.
There is a unique harmonic map $F:M\to\R^n$ satisfying
$\bd F+\mathcal N(F-x)=x$ on $\Sigma$. For $\mathcal O_p$ the
orientation preserving isometries $T_pM\to\R^n$, we have
\begin{equation}\label{eq:harmonic-fill}
 \|F-x\|_*^2+\int_M\operatorname{dist}^2(dF_p,\{0\}\cup\mathcal O_p)\,dv_h
       \leq C\int_\Sigma(k-H)_+\,d\sigma
\end{equation}
with Hilbert--Schmidt distance and $C$ independent of $n,h$.
Let $\Psi$ solve $D_h\Psi=0$ on $M$, $\Pi_+(\Psi|_\Sigma)=\Phi$.
On $\{|\Psi|^2>1/2\}$ one can omit $\{0\}$ from the comparison set.
\end{corollary}
\begin{proof}
The trace equation $(\Lambda_{\rm in}+\mathcal N)F=x+\mathcal N x$
has a unique solution by ellipticity and $\mathcal N\geq n-2$,
as in Lemma~\ref{lem:weight}. Take $\rho=|\Psi|^2$ and the
coordinate spinors $Y_j$ of \eqref{aps:Y}. Compare $F$ with
$\mathcal U=(U_j)_j$, where $U_j=\ip{\Psi}{Y_j}$. For the cutoff
and errors of Proposition~\ref{trial:aff},
\[
 U_j-x_j=x_j\ip{\eta}{\Phi}+\ip{\Psi}{\delta_j}\quad\text{on }\Sigma,
 \qquad dU_j=\ip{\nabla\Psi}{Y_j}+\ip{\Psi}{D_j}+\zeta\theta_j .
\]

Lemma~\ref{lem:exterior-norm} bounds $\|\mathcal U-x\|_*$ by
$C(\|\eta\|_*+\sqrt{B_*})$. In the first product the extra factor
$|x-y||\eta(y)|$ costs at most $C\|\eta\|_\Sigma$, and in the
second we write $\Psi=\Phi+\eta$ before using the product
estimate. Since $\rho,K$ are bounded,
$\|d\mathcal U-\zeta\theta\|_2\leq C(\sqrt{E_0}+d_*)$.
Also $|\theta|\leq\sqrt n\rho$, $1-\zeta\leq|1-\rho|$, so
$\|(1-\zeta)\theta\|_2^2\leq n\|\rho\|_\infty\int_M\rho(1-\rho)^2
\leq CE_0/n$ by \eqref{trial:rho}. Thus both the trace error
and $\|d\mathcal U-\theta\|_2$ are bounded by $C\sqrt{E_0}$.

On $\Sigma$ replacing $\Psi$ by $\Phi$ gives $\theta(N)=x$.
Pairing with unit vectors gives $|\theta(N)-x|\leq(1+|\Psi|)|\eta|$.
Test with $Z=F-\mathcal U$ and use $\divg\theta_j=0$ to obtain
\[
 \|dZ\|_2^2+\|Z\|_*^2
 =\int_M\ip{\theta-d\mathcal U}{dZ}-(\mathcal U-x,Z)_*
       +\int_\Sigma\ip{x-\theta(N)}{Z}
 \leq C\sqrt{E_0}(\|dZ\|_2+\|Z\|_*),
\]
since $\sqrt{n-2}\|Z\|_\Sigma\leq\|Z\|_*$. Now Lemma~\ref{lem:orientation}
bounds $\int_M\operatorname{dist}^2(\zeta\theta,\rho\mathcal O)$
by $3\|\rho\|_\infty p_*^2$. Consequently
\[
 \|F-x\|_*^2+\int_M\operatorname{dist}^2(dF,\rho\mathcal O)
 +\int_M\operatorname{dist}^2(d\mathcal U,\rho\mathcal O)
 \leq C(E_0+p_*^2)\leq CE_0 .
\]
Replacing $\rho A$, $A\in\mathcal O$, by the nearer of $A$ and zero
costs $n\min\{\rho^2,(1-\rho)^2\}\leq2n\rho(1-\rho)^2$ in squared
distance. Integrate and use \eqref{trial:rho} and \eqref{trial:boundary}.
\end{proof}

\subsection{Volume and capacity of the sublevel sets}

The vector field $x/|x|^n$ has constant flux through concentric
spheres. We use $X$ and $s$ to make the same calculation on $M$.

\begin{corollary}[Volume and capacity between two levels]\label{cor:capacity}
Let $(M^n,h)$ be a smooth compact connected spin filling of the
unit sphere $\Sigma$, $k=n-1\geq2$, with $R_h,H_h\geq0$ and
$\delta=\int_\Sigma(k-H_h)_+\leq1$. Solve
$D_h\Psi=0$, $D_h\chi=-n\Psi$ with positive spectral parts
$\Phi,0$ on $\Sigma$, respectively. Put $\rho=|\Psi|^2$ and
$X=\ip{\cl(\cdot)\Psi}{\chi}$. Let $s$ minimize
$\int_M|ds/2-X|^2+\tfrac14\|s-1\|_*^2$ over $H^1(M)$, with
$\|\cdot\|_*^2$ the energy of the decaying exterior harmonic
extension. For $0<r_1<r_2<1$ put $B(s,r_i)=\{s<r_i^2\}$. Then
\begin{align}
 \left|\int_{B(s,r_1)}\rho\,dv_h-\frac{\omega}{n}r_1^n\right|
     &\leq C\sqrt\delta,\label{eq:volcap}\\
 \left|\operatorname{Cap}_h(r_1,r_2)-
       \frac{\omega}{\int_{r_1}^{r_2}t^{1-n}\,dt}\right|
     &\leq C\sqrt\delta .\label{eq:capac}
\end{align}
Here $\omega=|\Sph^{n-1}|$, $C$ depends only on $n,r_1,r_2$,
and the capacity is the infimum of $\int_M|du|^2$ over
$u\in H^1(M)$ which vanish on $\{s\leq r_1^2\}$ and equal one
on $\{s\geq r_2^2\}$, almost everywhere. There is no additional
condition on $\Sigma$.
\end{corollary}

\begin{proof}
The variational equation \eqref{lim:variation} applies to all
fillings of Theorem~\ref{maintrial}, giving $\Delta s=2n\rho$.
The regularity argument following \eqref{lim:variation} also applies
for every $n\geq3$. Indeed, the sum of the interior and exterior
Dirichlet-to-Neumann maps has principal symbol $2|\xi|_\sigma$,
so $s$ is smooth up to $\Sigma$. Put $J=ds/2-X$. Since $\varepsilon\leq1+1/n$, \eqref{trial:main},
\eqref{trial:boundary}, Proposition~\ref{trial:position} and
\eqref{eq:star} give
\[
 \|J\|_2+\|s-1\|_\Sigma+\|X_N-1\|_\Sigma
             +\|T\|_2+\|\gamma\|_\Sigma\leq C\sqrt\delta .
\]
Thus $n\int_M\rho=\int_\Sigma X_N=\omega+O(\sqrt\delta)$
and $\|X\|_2\leq\|\chi\|_\infty\|\sqrt\rho\|_2\leq C$.
Since $d(s-\wh s)/2=J-\ip{T}{\chi}$ and
$|\wh s-1|\leq(1+|\chi|)|\gamma|$ on $\Sigma$, \eqref{as:poin}
gives $\|\sqrt\rho(s-\wh s)\|_2\leq C\sqrt\delta$. Hence
\[
 \int_M\left|\rho s-X\cdot\tfrac12ds\right|
 \leq\|\sqrt\rho\|_2\|\sqrt\rho(s-\widehat s)\|_2+
      \int_M(\rho\widehat s-|X|^2)+\|X\|_2\|J\|_2
 \leq C\sqrt\delta
\]
by \eqref{as:perp}. This is the only interior error in the flux
calculation.

Indeed, put $Y=X/\max(s,r_1^2)^{n/2}$. Almost everywhere we have
\[
 \divg Y=\begin{cases}
    n\rho/r_1^n,&s\leq r_1^2,\\
    ns^{-1-n/2}(\rho s-X\cdot ds/2),&s>r_1^2 .
 \end{cases}
\]
Continuity gives no surface term. On a level set $ds$ and
$\nabla^2s$ vanish almost everywhere, by applying the same fact
about weak gradients to $s$ and its first derivatives. Thus
$\rho=\Delta s/(2n)$ also vanishes there almost everywhere.
The multiplier of $X$ is bounded and Lipschitz in $s$ and equals
one at $s=1$. Hence $\|Y_N-1\|_\Sigma\leq C\sqrt\delta$.
Integrating proves \eqref{eq:volcap}.

For the capacity, truncate a competitor to $0\leq u\leq1$.
Its trace is one on the relatively open subset of $\Sigma$
where $s>r_2^2$. The complement has area at most
$\|s-1\|_\Sigma^2/(1-r_2^2)^2\leq C\delta$. Since $u=0$
where $s\leq r_1^2$, integration by parts gives, uniformly in $u$,
\begin{equation}\label{eq:fluxcap}
 \int_{\{r_1^2<s<r_2^2\}}Y\cdot du
       =\int_\Sigma uY_N-\int_M u\divg Y=\omega+O(\sqrt\delta).
\end{equation}
Write $I=\int_{r_1}^{r_2}t^{1-n}\,dt$. On the intervening
set take $u_0=I^{-1}\int_{r_1}^{\sqrt s}t^{1-n}\,dt$, continued
by zero and one on the two sides. There $I\,du_0=s^{-n/2}\tfrac12ds=Y+s^{-n/2}J$. Since $\|Y\|_2\leq C$, using $u_0$ in \eqref{eq:fluxcap} gives
$\int_{r_1^2<s<r_2^2}|Y|^2=I\omega+O(\sqrt\delta)$ and hence
$\int_M|du_0|^2=\omega/I+O(\sqrt\delta)$. Conversely, integrate
$|du|^2\geq2Y\cdot du/I-|Y|^2/I^2$ over the same set and use
\eqref{eq:fluxcap}. This proves the opposite bound.
\end{proof}

We can recover ordinary volume off a set of small interior
boundary area. By \eqref{trial:rho},
$\int_{\rho\leq1/2}\rho+|\{1/4<\rho<1/2\}|\leq C\delta$.
Coarea and Cauchy--Schwarz bound the integral of the level areas
over $(1/4,1/2)$ by $|\{1/4<\rho<1/2\}|^{1/2}\|d\rho\|_2\leq C\delta$.
Choose a regular value $\tau$ there with level area at most $C\delta$.
Since $\int_{\rho>\tau}|1-\rho|\leq4\|\sqrt\rho\|_2
\|\sqrt\rho(1-\rho)\|_2\leq C\sqrt\delta$, \eqref{eq:volcap} holds
with $|B(s,r_1)\cap\{\rho>\tau\}|$ in place of the weighted volume.
We have no bound on the discarded volume.

\section{Quasi-local inequalities for a positive cosmological constant}\label{sec:gr}

The Hamiltonian constraint turns the scalar-curvature excess into
matter and extrinsic-curvature terms. The total mean curvature
comparison therefore gives a quasi-local inequality with a de Sitter
reference. When the average mean curvature is sufficiently close
to its Euclidean value, we can also choose the comparison curvature
so that the boundary integral in \eqref{unif:ineq} vanishes and the
retained interior term gives a quantitative energy estimate.

Let $(M,g,K)$ be smooth initial data on a compact connected oriented
three-manifold. With $\tau=\tr_g K$, the Einstein constraints are
\begin{equation}\label{gr:constraints}
 R[g]+\tau^2-|K|^2=2\Lambda+16\pi\mu,\qquad \divg(K-\tau g)=8\pi J .
\end{equation}
Here $\mu,J$ are the matter energy and momentum densities. Assume
$\mu\geq|J|_g$ and, for some $\beta\geq0$,
\begin{equation}\label{gr:trace}
          |\tau|\leq3\beta,\qquad \lambda=\Lambda/3-\beta^2>0 .
\end{equation}
With $\mathring K=K-\tau g/3$ we obtain
\begin{equation}\label{gr:excess}
 R[g]-6\lambda=16\pi\mu+|\mathring K|^2+\tfrac23(9\beta^2-\tau^2)\geq0 .
\end{equation}

The equality model is a constant-time slice of de Sitter space.
In the de Sitter metric $-dt^2+l^2\cosh^2(t/l)\,\sigma_3$ with
$l=\sqrt{3/\Lambda}$ and $\sigma_3$ unit round, a slice of constant
$t$ has $K=\tfrac12\mathcal L_{\partial_t}g=l^{-1}\tanh(t/l)g$.
Its sectional curvature $l^{-2}\cosh^{-2}(t/l)=\Lambda/3-\tau^2/9$
equals $\lambda$ precisely for $\tau=\pm3\beta$.

\begin{corollary}[A comparison with the de Sitter slice]\label{gr:rigidity}
Let $(M,g,K)$ be smooth initial data satisfying \eqref{gr:constraints}
on a compact connected oriented three-manifold with $\mu\geq|J|_g$,
$|\tr_g K|\leq3\beta$ and $\lambda=\Lambda/3-\beta^2>0$.
Let $\Sigma$ be a round boundary component of area $4\pi R^2$
with $H_g>0$, and assume $H_g\geq0$ on the remaining boundary.
If $R\sqrt\lambda\leq1/\sqrt{600}$, then
\[
        R\left(\sqrt{1-\lambda R^2}-R\overline H_g/2\right)\geq0 ,
        \qquad \overline H_g=|\Sigma|^{-1}\int_\Sigma H_g .
\]
If $H_g$ is constant on $\Sigma$ or $RH_g\geq1$ there, it suffices
that $R\sqrt\lambda\leq\sin r_3$, $r_3=\arccos(1-1/660)$.
Equality holds
precisely for the smaller ball of sectional curvature $\lambda$
with $K=\pm\beta g$ and $\mu=J=0$.
\end{corollary}

\begin{proof}
By \eqref{gr:excess}, Theorem~\ref{gr:by} applies. Equality gives
the round ball and forces all three terms in \eqref{gr:excess}
to vanish. Hence $\mu=J=0$, $\mathring K=0$ and
$\tau^2=9\beta^2$. Connectedness fixes the sign. The reference
spheres clearly give equality.
\end{proof}

Thus a deformation supported in the interior of a reference ball
and preserving \eqref{gr:trace} and the dominant energy condition
can only change coordinates. On the other
boundary components the condition concerns $H_g$ alone. It imposes
no sign on the individual null expansions for general $K$.

\subsection{The Hawking mass and weighted interior energy}

Put $P=\tr_\Sigma K$ and denote surface averages by an overline.
The squared Lorentzian norm of the mean curvature vector is
$H_g^2-P^2$. We use the Hawking mass with the cosmological term
subtracted,
\begin{equation}\label{gr:hawking}
 m_H^\Lambda(\Sigma)=\sqrt{\frac{|\Sigma|}{16\pi}}
 \left(1-\frac{1}{16\pi}\int_\Sigma(H_g^2-P^2)\,d\sigma_g
                   -\frac{\Lambda|\Sigma|}{12\pi}\right).
\end{equation}
See~\cite[Definition~6.1]{MTB} for the time-symmetric normalization.
On a reference sphere $H_g^2-P^2=4/R^2-4\Lambda/3$, giving zero
mass. Put $\kappa_\Sigma=R^{-2}-\overline H_g^{\,2}/4$ and
$\operatorname{Var}_\Sigma(H_g)=\overline{(H_g-\overline H_g)^2}$.
Using $\overline{H_g^2}=\overline H_g^{\,2}+
\operatorname{Var}_\Sigma(H_g)$ we obtain
\begin{equation}\label{gr:split}
 m_H^\Lambda(\Sigma)
 =\frac{R^3}{2}(\kappa_\Sigma-\lambda)
       +\frac{R^3}{8}\left(\overline{P^2}-4\beta^2-
                              \operatorname{Var}_\Sigma(H_g)\right).
\end{equation}
The variance enters because the Hawking mass involves the integral
of $H_g^2$ whereas Theorem~\ref{gr:by} estimates the integral of
$H_g$.

\begin{theorem}[Hawking mass with positive cosmological constant]\label{gr:density}
Let $(M,g,K)$ be smooth initial data on a compact connected
oriented three-manifold with $\mu\geq|J|_g$, $|\tau|=|\tr_g K|\leq3\beta$
and $\lambda=\Lambda/3-\beta^2>0$. Let $\Sigma$ be a round boundary
component of area $4\pi R^2$ with $H_g>0$, and assume $H_g\geq0$
on all other components. Write $P=\tr_\Sigma K$, use bars for
surface averages and put $r_3=\arccos(1-1/660)$.

\emph{(a)} Suppose $R\sqrt\lambda\leq1/\sqrt{600}$, or that $H_g$ is
constant and $R\sqrt\lambda\leq\sin r_3$. If
\begin{equation}\label{gr:variance}
      \overline{P^2}\geq4\beta^2+\operatorname{Var}_\Sigma(H_g),
\end{equation}
then $m_H^\Lambda(\Sigma)\geq0$, with equality precisely for the
smaller round ball of curvature $\lambda$ with $K=\pm\beta g$.

\emph{(b)} Suppose instead that $\partial M=\Sigma$ and
$RH_g\geq1$ pointwise and $R\overline H_g/2\geq\cos r_3$.
No separate restriction on the radius is needed. Set $G=R^{-2}g$,
$t=1-R\overline H_g/2$ and $\mathring K=K-\tau g/3$.
For the positive weight $w_t=F(s)V^2$ of Proposition~\ref{unif:comparison}
we have, without assuming \eqref{gr:variance},
\begin{equation}\label{gr:weightedmass}
\begin{aligned}
 m_H^\Lambda(\Sigma)\geq{}&
 \frac{R^3}{12}
 \frac{\displaystyle\int_M
 \left(16\pi\mu+|\mathring K|^2+\tfrac23(9\beta^2-\tau^2)\right)w_t\,dv_g}
      {\displaystyle\int_M w_t\,dv_g}\\
 &+\frac{R^3}{8}\left(\overline{P^2}-4\beta^2-
                                  \operatorname{Var}_\Sigma(H_g)\right).
\end{aligned}
\end{equation}
Equality holds precisely when $(M,g)$ is the smaller round ball
of sectional curvature $\kappa_\Sigma=R^{-2}-\overline H_g^{\,2}/4$.
If in addition
\eqref{gr:variance} holds, then
\begin{equation}\label{gr:min}
                m_H^\Lambda(\Sigma)\geq
                       \frac{4\pi R^3}{3}\min_M\mu .
\end{equation}
Equality holds precisely for small round balls with $K=\pm\beta g$
and constant matter density.
\end{theorem}

\begin{proof}
In the first assertion Theorem~\ref{gr:by} gives
$\kappa_\Sigma\geq\lambda$. For constant $H_g$ in the larger
range, either $RH_g\geq1$ or the inequality is strict already.
Thus both terms in \eqref{gr:split} are nonnegative, and vanishing
of the first gives the de Sitter data. Conversely, these data give
$H_g$ constant and $P^2=4\beta^2$.

For the second assertion $R_G=R^2R[g]\geq0$, $H_G=RH_g\geq1$
and $0\leq t\leq1/660$ by Corollary~\ref{gr:average}.
Divide \eqref{gr:scalaravg} by $R^2$ and subtract $6\lambda$ to obtain
\[
 6(\kappa_\Sigma-\lambda)\geq
       \frac{\int_M(R[g]-6\lambda)w_t\,dv_g}{\int_M w_t\,dv_g}.
\]
This also shows why a separate assumption on $R$ is unnecessary.
By \eqref{gr:excess} the right side is nonnegative, so
$R^2\lambda\leq1-(R\overline H_g/2)^2\leq\sin^2r_3$.
Using \eqref{gr:split} and \eqref{gr:excess} gives
\eqref{gr:weightedmass} with the equality case of
Corollary~\ref{gr:average}. Under \eqref{gr:variance},
discarding the nonnegative terms and replacing $\mu$ by its minimum
gives \eqref{gr:min}. Since the weight is positive, equality forces
$\mu$ constant, $\mathring K=0$ and $\tau^2=9\beta^2$ on the round
ball. Conversely $K=\pm\beta g$ on such a ball gives
$\mu=3(\kappa_\Sigma-\lambda)/(8\pi)$ and equality in \eqref{gr:min}.
\end{proof}

On a maximal vacuum slice with constant $H_g$ ($\beta=0$), \eqref{gr:min} gives zero
on the right, while \eqref{gr:weightedmass} retains the weighted
average of $|K|^2$ even if $K$ vanishes near $\Sigma$.
To see why the condition on $\overline{P^2}$ matters in general,
replace part of the slice $t=0$ in de Sitter space by a small
spacelike graph $t=f(x)$ supported in the interior and constant
positive on a smaller ball. There $\tau=3l^{-1}\tanh(f/l)>0$.
Now $\beta=\max_M|\tau|/3$ satisfies \eqref{gr:trace}, but the
unchanged boundary has $P=m_H^\Lambda=0$ although $\beta>0$.

Even when $K=0$, an upper bound on the average of $H_g$ alone
leaves the negative variance term in \eqref{gr:split} uncontrolled.

\subsection{Spherical boundary data and the inner horizon}

For the Schwarzschild--de Sitter spheres in the introduction,
$P=0$ and $R^2H_g^2/4=F(R)$. Thus \eqref{gr:hawking} gives
$m_H^\Lambda=R(1-F(R)-\Lambda R^2/3)/2=m$.
Now suppose we prescribe only the metric and the mean curvature
of this sphere. On a maximal filling we need not have
$\tr_\Sigma K=0$. Nevertheless, for $R\sqrt{\Lambda/3}\leq\sin r_3$,
Corollary~\ref{gr:rigidity} with $\beta=0$ gives
\[
 \sqrt{F(R)}=\frac{RH_g}{2}\leq\sqrt{1-\Lambda R^2/3}.
\]
Thus $m\geq0$ even in the presence of other minimal boundary
components. Equality gives the time-symmetric de Sitter ball. The sign $H_g>0$ matters.
At a cosmological horizon $H_g=0$, and McCormick~\cite[Remark~1.4
and Proposition~4.1]{McCormick} constructed fillings for negative
mass Schwarzschild--de Sitter horizon data.

For comparison with the asymptotically flat bound, suppose $K=0$,
$\lambda=\Lambda/3$ and the remaining boundary is a minimal
surface of area $4\pi r_h^2$. Even for
variable $H_g$, Theorem~\ref{gr:by} gives
$0<R\overline H_g/2<\sqrt{1-\Lambda R^2/3}$ in its range. Put
$m_0=R(1-R^2\overline H_g^{\,2}/4)/2$. Since $0<2m_0<R$, the sphere
of radius $R$ in spatial Schwarzschild of mass $m_0$ is star-shaped,
strictly convex and has normal Ricci curvature $-2m_0/R^3$. Its
mean curvature is $\overline H_g$ and the static potential is constant
on it. Thus the weighted mean curvature integrals in Lu and
Miao~\cite[Theorem~1.1]{LuMiao} agree. In the absence of other
closed minimal surfaces their theorem gives $m_0\geq r_h/2$.

For constant $H_g$, this bound and Theorem~\ref{gr:density}
give, respectively,
\begin{equation}\label{gr:horizon}
 m_H^\Lambda(\Sigma)=m_0-\frac{\Lambda R^3}{6}
          \geq\frac{r_h}{2}-\frac{\Lambda R^3}{6},
 \qquad m_H^\Lambda(\Sigma)>0 .
\end{equation}
The second conclusion holds without the assumption on other
closed minimal surfaces. It gives additional information when
$r_h\leq\Lambda R^3/3$. For the black hole horizon in the model,
$1-2m/r_h-\Lambda r_h^2/3=0$, so $m=r_h/2-\Lambda r_h^3/6$.
The improvement needed in the first bound to recover the model
value is therefore $\Lambda(R^3-r_h^3)/6$.

\appendix

\section{Constants in the uniform scalar comparison}\label{app:arithmetic}
\begin{proof}[Proof of Lemma~\ref{arithmetic}]
In dimension three keep the stated parameters. For $n\ge4$ put
$b_\Sigma'=\sqrt{n/4}\,b_\Sigma$. In the nonnegative terms of $\mathcal Q$ take
$n=4$ and $b_\Sigma=b_\Sigma'$ after making the following replacements:
\[
 \mu\ \mapsto\ (r_0\sqrt{\lambda_*})^{-1},\qquad
 \alpha\ \mapsto\ 1/3,\qquad
 K_b b_\Sigma\ \mapsto\sqrt{8/3+5+1.15}\ b_\Sigma' .
\]
These are upper bounds. Indeed $r_0^2=2/3$, $1/d_0\le8/7$,
$\sqrt n\,b_\Sigma=2b_\Sigma'$, and all other dimension factors after expanding
are nonincreasing functions of $n$. In particular, in $U_0$ one uses
$\zeta_0\sqrt n=1/(3\sqrt n)$.

In both cases the resulting expression is concave and homogeneous
of degree one in the five squared variables. Indeed, squaring
successive sums, starting at the innermost square root, introduces
only sums and geometric means of nonnegative concave functions.
Thus each tangent plane is a linear upper bound.

In the order $(e,a_\Sigma,b_\Sigma,u,p)$ take the points
$(1,2,38,12,11)$ and $(1,1,9,12,12)$ before squaring, using
$b_\Sigma'$ in the second case. The coefficients of the two
planes are bounded above, componentwise, by
\[
 (134,65,.24,.92,.95),\qquad (88,43,.59,.87,.92).
\]
To check the coefficients, differentiate from the inside out,
using $d(2\sqrt{AB})=\sqrt{B/A}\,dA+\sqrt{A/B}\,dB$.
Enclose $\sqrt x$ between $m/10^{12}$ and $(m+1)/10^{12}$,
where $m$ is the largest integer with $m^2\leq10^{24}x$.
Use the lower denominator for the upper bound and conversely.
\end{proof}

\section{Remainder estimates in the comparison for large dimensions}\label{app:lim}
For \eqref{as:leading} we need errors $o(e^2+A^2)$ uniformly as
$q\downarrow0$, before we know that $A\leq Ce$. Since
$w=\wh s-s$ and $dw=2(\wh J-J)$ with $\wh J_i=\ip{T_i}{\chi}$,
\eqref{as:T} and \eqref{as:J} give $\|\wh J\|_2+\|dw\|_2\leq Ce$.
We also have
\begin{equation}\label{as:w}
 \|w\|_*+\|s-1\|_*+\|z\|_*+
 \sqrt n\|X_N-1\|_\Sigma
      +n\big(\|\sqrt\rho w\|_2+\|\sqrt\rho z\|_2\big)\leq Ce.
\end{equation}
Indeed $\chi=\xi+\gamma$ in \eqref{aff:Ktrace} gives
$\|\wh s-1\|_*\leq C\|\gamma\|_*\leq Ce$. Now use
\eqref{as:J}, \eqref{cor:log} and Proposition~\ref{trial:position}
for the traces, then \eqref{as:poin} with
$\sqrt{n-2}\|\cdot\|_\Sigma\leq\|\cdot\|_*$ for $w,z$.

The trace bounds suffice for products. For a single factor we
need its mean. By \eqref{chi:energy},
\[
 k\int_\Sigma(X_N-1)=
 \tfrac12\int_\Sigma(k-H)\wh s-\|T\|_2^2-\|\gamma\|_*^2
 =O(e^2+eA/q).
\]
For $\wh s=1+(s-1)+w$ use $M_0\leq e^2$, \eqref{lim:extend}
and \eqref{log}, respectively. Indeed the decaying harmonic extension
of $w$ to $E$ is bounded with gradient norm $O(e)$. Multiplying by
the extension in \eqref{lim:extend} gives
$|\int_\Sigma(k-H)wQ(s)|\leq C\|Q'\|_\infty(e^2+eA/q)$
for $Q(1)=0$. By \eqref{as:robin}, \eqref{cor:log} and \eqref{V},
expanding $|\xi+\gamma|^2$, we have
\[
 \int_\Sigma(s-1)=0,\qquad \int_\Sigma z=\frac{2e^2}{n-2},\qquad
 \int_\Sigma w=2\int_\Sigma(X_N-1)+\|\gamma\|_\Sigma^2 .
\]

In $n\mathcal F$ the coefficient of $X_N$ is
$qDf+2ngF'/m+nH_3w-na^2 Bz/4=q+O(q(|s-1|+|z|+|w|))$.
The mean estimate and \eqref{as:w} thus allow us to replace
$X_N$ by one at cost $O((e^2+eA)/n)$. Since $f=R+z/2$ this leaves
\[
 q(D-1)R+\frac{2ngF'}m+
 \left(\tfrac q2(D-1)-\frac{na^2}4 B\right)z+nH_3w .
\]
The first two terms vanish at one, their linear part integrates
to zero and their second derivative is bounded. Taylor expansion
and \eqref{as:w} therefore reduce the integral, up to $O(e^2/n)$, to
$-q(1-t/2)\int_\Sigma z/(2c)+q^2\int_\Sigma w/(2nc)=O((e^2+eA)/n)$.
Finally $f=b+F-1+\alpha g$ and $F',\alpha g'=O(q)$ give
$\int_\Sigma(k-H)f=O(e^2+eA)$ by \eqref{lim:extend}, so replacing
$n/k$ by one here costs $O((e^2+eA)/n)$.

For the interior terms use $P-P_0=-P_0z/2$, $P_0\leq Cnq\rho$
and $na^2\leq2q$ in \eqref{as:u} and \eqref{as:w}. Thus
$n|\mathcal I|\leq Cnq\int_M\rho(u^2+z^2)\leq Cq(A^2+e^2)/n$.
In $n\mathcal L$ the coefficients of $u,z,w$ multiplying $L_0$
are bounded since $g,F,B$ are bounded in $C^2$ and
$nH_2''=ng''/(2m)+na^2B'/8$, $nH_3'=nt^2 B'/2$. Substituting
$ds=2X+2J$ gives $L_0=2\rho w+2X\cdot J-2D_\perp$.
Thus for $Q=u,z,w$, using $|X|\leq C\sqrt\rho$ and \eqref{as:perp},
\[
 \int_M|QL_0|\leq C\|\sqrt\rho Q\|_2
       (\|\sqrt\rho w\|_2+\|J\|_2)+C\int_M D_\perp
             \leq C(e^2+eA)/n .
\]

In $n\mathcal J$ the coefficients computed before \eqref{as:leading}
give contributions $O(qeA/n)$ and $O(q^2e^2/n^2)$ from
$J\cdot du$ and $D_\perp$ respectively. Since $nH_3=q^2B/(2n)$,
the product $J\cdot dw$ contributes $O(q^2e^2/n)$.
The same argument fails for $\wh J\cdot ds$. Integrate
$\wh J\cdot dG_1$ by parts as in Section~\ref{sec:linear},
using $\divg\wh J=|T|^2$ and the normal derivative from
Proposition~\ref{trial:position}. In the flux term
$\tfrac12\int_\Sigma(k-H)\wh sG_1$ write $\wh sG_1=sG_1+wG_1$.
Since $G_1(1)=0$ and $G_1'=B$ is bounded, \eqref{lim:extend}
and its product version above give $O(e^2+eA/q)$.
As before, Lemma~\ref{lem:exterior-norm} gives
$\|G_1\chi\|_*\leq C(\|s-1\|_*+\|\gamma\|_*)\leq Ce$.
Here differences of $\xi$ contribute at most $\|G_1\|_\Sigma$
since $|\xi(x)-\xi(y)|=|x-y|$.
By \eqref{lem:exterior} the rest of the flux and the interior term
are bounded by $\|\gamma\|_*\|G_1\chi\|_*+
k\|\eta\|_\Sigma\|G_1\chi\|_\Sigma+C\|T\|_2^2\leq Ce^2$.
Multiplication by $q^2/(2n)$ gives $O((e^2+eA)/n)$
uniformly as $q\downarrow0$, proving \eqref{as:leading}.

\section*{Declaration of generative AI and AI-assisted technologies in the manuscript preparation process}

ChatGPT (OpenAI) was used to assist with the preparation and revision
of the mathematical exposition and with checks of the calculations
and references. The authors take responsibility for the mathematical
content and the final text.


\begingroup
\small
\begin{thebibliography}{99}
\setlength{\itemsep}{.5pt}
\setlength{\parsep}{0pt}
\phantomsection
\addcontentsline{toc}{section}{Bibliography}

\bibitem{ABM}V.~Agostiniani, S.~Borghini and L.~Mazzieri,
\emph{Mass-type invariants in the presence of a cosmological constant},
\href{https://arxiv.org/abs/2603.01543}{\nolinkurl{arXiv:2603.01543}}.

\bibitem{AnderssonDahl}L.~Andersson and M.~Dahl,
\emph{Scalar curvature rigidity for asymptotically locally hyperbolic
manifolds}, Ann. Global Anal. Geom. \textbf{16} (1998),
no.~1, 1--27. \href{https://arxiv.org/abs/dg-ga/9707017}{\nolinkurl{arXiv:dg-ga/9707017}}.

\bibitem{AV}E.~Aranguren and R.~Vera, \emph{Rigidity and the
interpretation of mass with a positive cosmological constant},
\href{https://arxiv.org/abs/2607.04291}{\nolinkurl{arXiv:2607.04291}}.

\bibitem{ADM}R.~Arnowitt, S.~Deser, and C.~W.~Misner, \href{https://doi.org/10.1103/PhysRev.122.997}{\emph{Coordinate invariance
and energy expressions in general relativity}}, Phys. Rev.
\textbf{122} (1961), 997--1006.

\bibitem{ABK}A.~Ashtekar, B.~Bonga and A.~Kesavan,
\href{https://doi.org/10.1103/PhysRevD.92.044011}{\emph{Asymptotics
with a positive cosmological constant. II. Linear fields on de Sitter
space-time}}, Phys. Rev. D \textbf{92} (2015), 044011.

\bibitem{ALP}R.~Avalos, E.~Ling and A.~Piubello,
\emph{On energy and its positivity in spacetimes with an expanding
flat de Sitter background},
\href{https://arxiv.org/abs/2511.01713}{\nolinkurl{arXiv:2511.01713}}.

\bibitem{BB}C.~B\"ar and W.~Ballmann,
\href{https://doi.org/10.4310/SDG.2012.v17.n1.a1}{\emph{Boundary value problems for elliptic differential operators of first
order}}, Surv. Differ. Geom. \textbf{17} (2012), 1--78.

\bibitem{BVK}T.~B\"ackdahl and J.~A.~Valiente Kroon,
\emph{Approximate twistors and positive mass},
\href{https://arxiv.org/abs/1011.3712}{\nolinkurl{arXiv:1011.3712}}.

\bibitem{BarMean}C.~B\"ar, \emph{Upper bound for the total mean curvature of spin fill-ins},
\href{https://arxiv.org/abs/2601.06713v3}{\nolinkurl{arXiv:2601.06713v3}}.

\bibitem{BartnikQS}R.~Bartnik, \href{https://doi.org/10.4310/jdg/1214453422}{\emph{Quasi-spherical metrics and prescribed
scalar curvature}}, J. Differential Geom. \textbf{37}
(1993), 31--71.

\bibitem{BM}S.~Brendle and F.~C.~Marques,
\href{https://doi.org/10.4310/jdg/1321366355}{\emph{Scalar curvature rigidity of geodesic balls in $\mathbb S^n$}},
J. Differential Geom. \textbf{88} (2011), no.~3, 379--394.

\bibitem{BMN}S.~Brendle, F.~C.~Marques, and A.~Neves,
\href{https://doi.org/10.1007/s00222-010-0305-4}{\emph{Deformations of the hemisphere that increase scalar curvature}},
Invent. Math. \textbf{185} (2011), no.~1, 175--197.

\bibitem{BWPM}S.~Brendle and Y.~Wang,
\emph{A dimension descent scheme for the positive mass theorem in
arbitrary dimension}, \href{https://arxiv.org/abs/2604.08473v2}{\nolinkurl{arXiv:2604.08473v2}}.

\bibitem{BY}J.~D.~Brown and J.~W.~York, Jr., \href{https://doi.org/10.1103/PhysRevD.47.1407}{\emph{Quasilocal energy and conserved
charges derived from the gravitational action}}, Phys. Rev. D
\textbf{47} (1993), 1407--1419.

\bibitem{CHZ}S.~Cecchini, S.~Hirsch, and R.~Zeidler,
\emph{Rigidity of spin fill-ins with non-negative scalar curvature},
preprint, 2024, revised 2026.
\href{https://arxiv.org/abs/2404.17533v3}{\nolinkurl{arXiv:2404.17533v3}}.

\bibitem{CC}J.~Cheeger and T.~H.~Colding, \emph{Lower bounds on Ricci
curvature and the almost rigidity of warped products},
Ann. of Math. (2) \textbf{144} (1996), no.~1, 189--237.

\bibitem{Chow}T.-K.~A.~Chow, \emph{Total mean curvature and rigidity for
complete spin initial data sets},
\href{https://arxiv.org/abs/2612.19023}{\nolinkurl{arXiv:2612.19023}}.

\bibitem{ChruscielHerzlich}P.~T.~Chru\'sciel and M.~Herzlich,
\href{https://doi.org/10.2140/pjm.2003.212.231}{\emph{The mass of asymptotically hyperbolic Riemannian manifolds}},
Pacific J. Math. \textbf{212} (2003), no.~2, 231--264.

\bibitem{CM}T.~H.~Colding and W.~P.~Minicozzi II,
\emph{Gradient estimates for scalar curvature},
\href{https://arxiv.org/abs/2501.17947}{\nolinkurl{arXiv:2501.17947}}.

\bibitem{CMT}G.~Cox, P.~Miao, and L.-F.~Tam,
\href{https://doi.org/10.4310/AJM.2013.v17.n3.a4}{\emph{Remarks on a scalar curvature rigidity theorem of Brendle and
Marques}}, Asian J. Math. \textbf{17} (2013), no.~3, 457--470.

\bibitem{DS}C.~Dong and A.~Song, \href{https://doi.org/10.1007/s00222-024-01302-z}{\emph{Stability of Euclidean 3-space for the
positive mass theorem}}, Invent. Math. \textbf{239} (2025),
287--319.

\bibitem{FHH}G.~Frenck, B.~Hanke and S.~Hirsch, \emph{Surgery and total
mean curvature}, \href{https://arxiv.org/abs/2601.10617v2}{\nolinkurl{arXiv:2601.10617v2}}.

\bibitem{GW}L.~Gong and J.~Wei, \emph{Sharp local scalar-curvature rigidity of
spherical caps}, \href{https://arxiv.org/abs/2610.29579v2}{\nolinkurl{arXiv:2610.29579v2}}.

\bibitem{Gromov}M.~Gromov, \emph{Four lectures on scalar curvature}, 2021,
Section~3.12.2, pp.~162--163.
\href{https://cims.nyu.edu/~gromov/lectures\%20on\%20Curvature\%202025/Scalar-Jul-8-2021.pdf}{Lecture notes}.

\bibitem{HangWang}F.~Hang and X.~Wang, \emph{Rigidity and non-rigidity results on the
sphere}, Comm. Anal. Geom. \textbf{14} (2006),
no.~1, 91--106.

\bibitem{HangWangRicci}F.~Hang and X.~Wang, \emph{Rigidity theorems for compact manifolds with
boundary and positive Ricci curvature}, Journal of Geometric Analysis
\textbf{19} (2009), 628--642.
\href{https://arxiv.org/abs/0911.0380}{\nolinkurl{arXiv:0911.0380}}.

\bibitem{HMZ}O.~Hijazi, S.~Montiel, and X.~Zhang,
\href{https://doi.org/10.4310/MRL.2001.v8.n2.a8}{\emph{Dirac operator on embedded hypersurfaces}}, Math. Res. Lett. \textbf{8} (2001), no.~2, 195--208.

\bibitem{HMR}O.~Hijazi, S.~Montiel, and A.~Rold\'an,
\href{https://doi.org/10.1007/s00220-002-0725-0}{\emph{Eigenvalue boundary problems for the Dirac operator}},
Comm. Math. Phys. \textbf{231} (2002), no.~3,
375--390.

\bibitem{HuLiuShi}Y.~Hu, P.~Liu, and Y.~Shi, \href{https://doi.org/10.2140/pjm.2023.323.89}{\emph{Rigidity of 3D spherical caps via
$\mu$-bubbles}}, Pacific J. Math. \textbf{323} (2023),
no.~1, 89--114.

\bibitem{KT}D.~Kastor and J.~Traschen,
\href{https://doi.org/10.1088/0264-9381/19/23/302}{\emph{A positive
energy theorem for asymptotically de Sitter spacetimes}},
Classical Quantum Gravity \textbf{19} (2002), 5901--5920.

\bibitem{KWW}M.~Khuri, J.~Wang, and J.~Wang, \emph{Riemannian positive mass
theorem in all dimensions in the presence of low-codimension singularities},
\href{https://arxiv.org/abs/2606.23529}{\nolinkurl{arXiv:2606.23529}}.

\bibitem{LeeParker}J.~M.~Lee and T.~H.~Parker, \href{https://doi.org/10.1090/S0273-0979-1987-15514-5}{\emph{The Yamabe problem}},
Bull. Amer. Math. Soc. (N.S.) \textbf{17} (1987),
no.~1, 37--91.

\bibitem{LZ}Z.~Liang and X.~Zhang,
\href{https://doi.org/10.1063/1.3682242}{\emph{Spacelike hypersurfaces
with negative total energy in de Sitter spacetime}},
\href{https://arxiv.org/abs/1105.1213}{\nolinkurl{arXiv:1105.1213}}.

\bibitem{Lichnerowicz}A.~Lichnerowicz, \emph{Spineurs harmoniques}, Comptes Rendus de
l'Acad\'emie des Sciences de Paris \textbf{257} (1963), 7--9.

\bibitem{LP}E.~Ling and A.~Piubello,
\emph{A note on positivity and rigidity for an expanding quasi-local energy},
\href{https://arxiv.org/abs/2611.10880}{\nolinkurl{arXiv:2611.10880}}.

\bibitem{Llarull}M.~Llarull, \emph{Sharp estimates and the Dirac operator},
Math. Ann. \textbf{310} (1998), 55--71.

\bibitem{Lott}J.~Lott, \href{https://doi.org/10.1090/proc/15551}{\emph{Index theory for scalar curvature on manifolds with
boundary}}, Proc. Amer. Math. Soc.
\textbf{149} (2021), no.~10, 4451--4459.

\bibitem{LuMiao}S.~Lu and P.~Miao, \href{https://doi.org/10.4310/jdg/1573786973}{\emph{Minimal hypersurfaces and boundary
behavior of compact manifolds with nonnegative scalar curvature}},
J. Differential Geom. \textbf{113} (2019), no.~3, 519--566.
\href{https://arxiv.org/abs/1703.08164v2}{\nolinkurl{arXiv:1703.08164v2}}.

\bibitem{LXZ}M.~Luo, N.~Xie and X.~Zhang,
\href{https://doi.org/10.1016/j.nuclphysb.2009.09.017}{\emph{Positive
mass theorems for asymptotically de Sitter spacetimes}},
Nuclear Phys. B \textbf{825} (2010), 98--118.

\bibitem{McCormick}S.~McCormick, \emph{Fill-ins with scalar curvature lower
bounds and applications to positive mass theorems}, Ann. Global Anal. Geom. \textbf{65} (2024), Paper No.~26.
\href{https://arxiv.org/abs/2311.16924}{\nolinkurl{arXiv:2311.16924}}.

\bibitem{MEM}P.~L.~McGrath, R.~J.~Epp and R.~B.~Mann,
\href{https://doi.org/10.1088/0264-9381/29/21/215012}{\emph{Quasilocal
conservation laws: why we need them}},
Classical Quantum Gravity \textbf{29} (2012), 215012.

\bibitem{Miao}P.~Miao, \emph{Positive mass theorem on manifolds admitting corners
along a hypersurface}, Adv. Theor. Math. Phys. \textbf{6} (2002), no.~6, 1163--1182.
\href{https://arxiv.org/abs/math-ph/0212025}{\nolinkurl{arXiv:math-ph/0212025}}.

\bibitem{MinOo}M.~Min-Oo, \emph{Scalar curvature rigidity of certain symmetric spaces},
in \emph{Geometry, Topology, and Dynamics} (Montreal, PQ, 1995),
CRM Proc. Lecture Notes, vol.~15, American Mathematical Society,
Providence, RI, 1998, pp.~127--136.

\bibitem{MinOoAPS}M.~Min-Oo, \href{https://doi.org/10.3842/SIGMA.2020.095}{\emph{Covariant vs contravariant methods in differential
geometry}}, SIGMA \textbf{16} (2020), 095, 10 pp.

\bibitem{Mondal}
P.~Mondal, \emph{On a rigidity result in positive scalar curvature
geometry}, \href{https://arxiv.org/abs/2410.23406v4}{\nolinkurl{arXiv:2410.23406v4}}.
Withdrawn in \href{https://arxiv.org/abs/2410.23406}{version~5} (2025).

\bibitem{MYmass}P.~Mondal and S.-T.~Yau, \emph{Compact proof of the
positivity of quasi-local masses for a class of initial data},
\href{https://arxiv.org/abs/2609.17361}{\nolinkurl{arXiv:2609.17361}}.

\bibitem{MYsize}P.~Mondal and S.-T.~Yau, \emph{Rigidity of geodesic balls
in the sphere}, \href{https://arxiv.org/abs/2612.21885v1}{\nolinkurl{arXiv:2612.21885v1}}.

\bibitem{MTB}A.~Mondino and A.~Templeton-Browne, \href{https://doi.org/10.1112/jlms.12612}{\emph{Some rigidity results
for the Hawking mass and a lower bound for the Bartnik capacity}},
J. Lond. Math. Soc. \textbf{106} (2022),
no.~3, 1844--1896.
\href{https://arxiv.org/abs/2107.08110}{\nolinkurl{arXiv:2107.08110}}.

\bibitem{Oronzio}F.~Oronzio, \emph{Area, volume and capacity in non-compact
$3$-manifolds with non-negative scalar curvature},
\href{https://arxiv.org/abs/2504.04093}{\nolinkurl{arXiv:2504.04093}}.

\bibitem{PT}T.~Parker and C.~H.~Taubes, \emph{On Witten's proof of the positive
energy theorem}, Comm. Math. Phys. \textbf{84}
(1982), no.~2, 223--238.

\bibitem{Raulot}S.~Raulot, \emph{Dirac eigenvalues and spacetime mean
curvature estimates for DEC spin fill-ins}, \href{https://arxiv.org/abs/2609.08720}{\nolinkurl{arXiv:2609.08720}}.

\bibitem{SY1}R.~Schoen and S.-T.~Yau, \emph{On the proof of the positive mass
conjecture in general relativity}, Comm. Math. Phys. \textbf{65} (1979), no.~1, 45--76.

\bibitem{SY2}R.~Schoen and S.-T.~Yau, \emph{Proof of the positive mass theorem. II},
Comm. Math. Phys. \textbf{79} (1981), no.~2,
231--260.

\bibitem{SYblack}R.~Schoen and S.-T.~Yau,
\href{https://doi.org/10.1007/BF01216187}{\emph{The existence of a black hole
due to condensation of matter}}, Comm. Math. Phys. \textbf{90} (1983),
575--579.

\bibitem{SYsing}R.~Schoen and S.-T.~Yau, \emph{Positive scalar curvature and
minimal hypersurface singularities}, \href{https://arxiv.org/abs/1704.05490}{\nolinkurl{arXiv:1704.05490}}.

\bibitem{ST}Y.~Shi and L.-F.~Tam, \emph{Positive mass theorem and the boundary
behaviors of compact manifolds with nonnegative scalar curvature},
J. Differential Geom. \textbf{62} (2002), no.~1, 79--125.

\bibitem{SzTod}L.~B.~Szabados and P.~Tod,
\href{https://doi.org/10.1088/0264-9381/32/20/205011}{\emph{A positive
Bondi-type mass in asymptotically de Sitter spacetimes}},
Classical Quantum Gravity \textbf{32} (2015), 205011.

\bibitem{TanZhang}H.~Tan and Y.~Zhang, \emph{Scalar curvature deformation of
isoparametric tubes}, \href{https://arxiv.org/abs/2611.12173v1}{\nolinkurl{arXiv:2611.12173v1}}.

\bibitem{WZ}G.~Wang and Y.~Zhang, \emph{Stability of the Riemannian positive
mass theorem in all dimensions}, \href{https://arxiv.org/abs/2609.01540v2}{\nolinkurl{arXiv:2609.01540v2}}.

\bibitem{WW}W.~Wang and G.~Wei, \emph{Diffusion and reaction in the
quasi-spherical equation: mean curvature deformations for fill-ins},
\href{https://arxiv.org/abs/2609.13999}{\nolinkurl{arXiv:2609.13999}}.

\bibitem{ZWang}Z.~Wang, \emph{Unbounded total mean curvature with prescribed
boundary metric}, \href{https://arxiv.org/abs/2611.04762}{\nolinkurl{arXiv:2611.04762}}.

\bibitem{Wieland}W.~Wieland, \emph{Quasi-local gravitational angular momentum
and centre of mass from generalised Witten equations},
\href{https://arxiv.org/abs/1604.07428}{\nolinkurl{arXiv:1604.07428}}.

\bibitem{Witten}E.~Witten, \href{https://doi.org/10.1007/BF01208277}{\emph{A new proof of the positive energy theorem}},
Comm. Math. Phys. \textbf{80} (1981), no.~3,
381--402.

\bibitem{ZZ}Y.~Zhang and B.~Zhao, \emph{Scalar curvature rigidity of small
spherical caps with arbitrary fill-ins}, \href{https://arxiv.org/abs/2610.18413v1}{\nolinkurl{arXiv:2610.18413v1}}.
\end{thebibliography}
\endgroup
\end{document}